\documentclass[11pt]{amsart}
\usepackage[T1]{fontenc}
\usepackage{amsmath,amssymb,amsthm}
\usepackage[colorlinks=true,linkcolor=blue,citecolor=blue,urlcolor=blue]{hyperref}
\hypersetup{pdftitle={Monotonicity of entropy and density of hyperbolicity for real critical orders},
  pdfauthor={Daniel Smania},bookmarksdepth=2}
\newtheorem{theorem}{Theorem}[section]
\newtheorem{proposition}[theorem]{Proposition}
\newtheorem{lemma}[theorem]{Lemma}
\numberwithin{equation}{section}
\title[Entropy and hyperbolicity for real critical orders]
{Monotonicity of entropy and\\
density of hyperbolicity for $|x|^\ell+c$\\
with real critical order $\ell>1$}
\author{Daniel Smania}
\address{Departamento de Matem\'atica, Instituto de Ci\^encias Matem\'aticas
e de Computa\c{c}\~ao (ICMC), Universidade de S\~ao Paulo,
Avenida Trabalhador S\~ao-carlense, 400, Centro,
CEP~13566-590, S\~ao Carlos, SP, Brazil}
\email{\href{mailto:smania@icmc.usp.br}{smania@icmc.usp.br}}
\date{December 16, 2026}
\thanks{Supported in part by a Bolsa de Produtividade em Pesquisa
(grant~\mbox{311916/2023-6}) from the National Council for Scientific and
Technological Development~--~CNPq, Brazil.}
\thanks{\copyright~2026 Daniel Smania. All rights reserved. Lean code licensed under \href{https://www.apache.org/licenses/LICENSE-2.0}{Apache~2.0}}
\begin{document}
\raggedbottom
\begin{abstract}
For every real $\ell>1$ we prove, without using methods from
complex dynamics, that the topological entropy of $f_c(x)=|x|^\ell+c$
is nonincreasing in $c$ and that hyperbolic parameters are open and dense.
We prove positive transversality when the critical point is periodic.
When all cycles repel, we estimate how fast certain preimages of zero
approach the critical value. Both estimates follow from a single bound
on sums of inverse derivatives up to a first return. We differentiate
the sum and group terms by the smallest point in each orbit segment.
This reduces the problem to proving $(\log|g'|)'<0$ at certain points
on real inverse branches $g$. We do so by comparing each branch with
a periodic orbit. We give formal proofs in Lean~4 of all 70 numbered
results.
\end{abstract}
\maketitle
\vspace{-1.5\baselineskip}
\begingroup\linespread{0.95}\small
\section*{AI disclaimer}\label{sec:ai-disclaimer}
I used artificial intelligence extensively in the discovery of the mathematical arguments,
the writing of the manuscript and the construction of the Lean proofs. Apart from my
edits to this disclaimer and to the section on the use of AI, I did not write a single
line of this paper, including its proofs. I wrote no part of the Lean formalization.

My own contribution consisted primarily in formulating the mathematical questions, suggesting
approaches, critically examining intermediate arguments and directing the research.
I also took particular care to make the bibliography as comprehensive as possible,
covering both earlier results and work on related problems. I personally
checked the four formal statements in \texttt{Statements.lean} against Theorems~\ref{thm:entropy}--\ref{thm:speed}.
I take full responsibility for the contents of this paper and the accompanying
Lean repository at \url{https://github.com/SmaniaD/EntropyRealPowers}.

I have not read the entire analytic proof. I read only the argument that reduces
the two main results to Theorem~\ref{th:sign}, which I regard as the heart of the
proof. The methods used to prove this theorem are fairly elementary, but the induction
in Parts~\ref{part:sign}--\ref{part:last} is intricate and difficult for a human reader
to follow. I therefore had all 70 numbered results in this paper stated and proved in Lean.
We can only hope that someone will eventually find a more illuminating proof of Theorem~\ref{th:sign}.

This paper contains complete analytic proofs of both main results. I believe,
however, that human readers will find it most useful as a companion to the formal
proofs in the Lean repository. It describes the strategy of the proof and explains
how both results follow from Theorem~\ref{th:sign}. A \hyperref[sec:ai-disclosure]{detailed
account of the use of AI} begins on page~\pageref{sec:ai-disclosure}.
\par\endgroup
\clearpage

\pdfbookmark[1]{\contentsname}{contents}
\begingroup
\renewcommand{\tocsubsection}{\qquad\tocsection}
\tableofcontents
\endgroup
\clearpage

\addtocontents{toc}{\protect\setcounter{tocdepth}{2}}
\section{Two questions about preimages}\label{sec:intro}

Consider the family
\[
                  f_c(x)=|x|^\ell+c,\qquad x,c\in\mathbb R,
\]
where the real number $\ell>1$ will be fixed. We write $f_c^0$
for the identity and $f_c^j$ for the $j$-th iterate. The critical
point is $0$ and the critical value is $f_c(0)=c$. Suppose that
$x$ first reaches zero at time $j$. Can we follow this preimage
as we decrease $c$? What can prevent us from following it as
we increase $c$?

To give a simple example, take $j=1$ and $c<0$. The two points are
$\pm(-c)^{1/\ell}$. The positive one is always larger than the
critical value $c$. The negative one is larger than $c$ precisely
when $c<-1$. For such $c$ the negative point $-(-c)^{1/\ell}$
itself has two preimages. At $c=-1$ these two preimages
coincide at zero, and zero has period two. Note that
\[
 \left.\frac{d}{dc}\big(-(-c)^{1/\ell}-c\big)\right|_{c=-1}
 =\frac1\ell-1<0.
\]
We will prove that the derivative of the difference between a
preimage and the critical value has this sign at every such
collision. We will also estimate the derivative \emph{before}
a collision. Here we need an estimate independent of $j$.

\subsection{The two results}
Let $K_c$ be the set of points with bounded forward orbit. We put
\[
 \alpha=\frac1\ell,\qquad \delta=1-\alpha,\qquad
 a_*=2^{1/(\ell-1)},\qquad c_+=\delta\ell^{-1/(\ell-1)}.
\]
We will see that $0\in K_c$ precisely for $-a_*\le c\le c_+$.
We use natural logarithms and take the entropy of the empty set
to be zero. A \emph{lap} of an interval map is a maximal interval
of strict monotonicity.

\begin{theorem}[Monotonicity of entropy]\label{thm:entropy}
For every real $\ell>1$ and every $c_1<c_2$ we have
\[
 h_{\rm top}(f_{c_1}|_{K_{c_1}})\ge h_{\rm top}(f_{c_2}|_{K_{c_2}}).
\]
The entropy is $\log 2$ for $c\le-a_*$ and zero for $c\ge-1$.
On $[-a_*,c_+]$ the number $L_n(f_c|_{K_c})$ of laps of $f_c^n$ on $K_c$ is
nonincreasing in $c$ for every $n\ge1$.
\end{theorem}

A cycle of least period $q$ is attracting, neutral or repelling
according as the absolute value of its multiplier $(f_c^q)'(x)$
is less than, equal to or greater than one. The chain rule shows
that this number is independent of the point $x$ on the cycle.

\begin{theorem}[Density of hyperbolicity]\label{thm:density}
For every real $\ell>1$ the parameters for which the critical orbit
converges to an attracting cycle form a relatively open dense subset
of $[-a_*,c_+]$. Including the parameters for which the critical
orbit escapes to infinity, we obtain an open dense subset of
$\mathbb R$. For each of these parameters the map is uniformly
expanding on the set of bounded orbits outside the attracting
basin, with the whole of $K_c$ understood in the escape case.
\end{theorem}

The basin of a cycle $\mathcal O$ is the set of $x$ for which
$\operatorname{dist}(f_c^n(x),\mathcal O)\to0$. Uniform expansion on a set means
that there are $A>0$ and $\lambda>1$ such that $|(f_c^n)'(x)|\ge A\lambda^n$ for all
$x$ in the set and all $n\ge1$. We call the parameters in the open dense subset of
$\mathbb R$ in Theorem~\ref{thm:density} hyperbolic.

\subsection{What's new?}\label{sec:whats-new}

The critical order $\ell$ may be \emph{any real number greater
than one}. The same argument proves both theorems for even
integers, odd integers and noninteger exponents. We know of no
earlier proof of either theorem in this generality.

The conjecture that the entropy of $|x|^\ell+c$ is monotone in $c$
for each fixed noninteger $\ell>1$ goes back more than forty years.
In 2012 van Strien \cite[p.~14 of the preprint]{vSMilnor} wrote
that the conjecture had already been open for thirty years.
He stated it for the family $x\mapsto t-(1+t)|x|^\ell$.
The change of coordinates $y=-(1+t)^{1/(\ell-1)}x$ gives
$y\mapsto |y|^\ell+c$ with $c=-t(1+t)^{1/(\ell-1)}$.
As $t$ increases from $0$ to $1$, $c$ decreases from $0$ to $-a_*$.

In his 2010 survey van Strien \cite[Questions~4.11 and~10.6]{vSMillennium}
discussed this family in connection with both quasisymmetric rigidity
and monotonicity of entropy. In their 2014 ICM survey Shen and van Strien
\cite[Question~2.3, p.~706]{ShenvS} asked, in particular, whether two
topologically conjugate maps in this family with the same critical
order and no periodic attractors must coincide. They observed that
an affirmative answer to their rigidity question would imply both
monotonicity of entropy and density of hyperbolicity.

What seems most striking to us, even for $\ell=2$, is that
both proofs dispense entirely with complex dynamics. Complex
methods play a central role in the classical proofs for the
quadratic family. For monotonicity see Milnor and Thurston
\cite{MT} and Tsujii \cite{TsuNote,TsuMon}. For density see the independent
proofs of Lyubich \cite{Lyu} and of Graczyk and \'Swi\k{a}tek \cite{GS}.
We discuss earlier work in the \hyperref[sec:history]{historical
section} on page~\pageref{sec:history}.

Our methods are fairly elementary, although the induction
in the proof of Theorem~\ref{th:sign} is intricate. We include
the proofs of the facts about interval maps that we use.
When $1<\ell<2$ we take second and third derivatives only away
from the critical point.

The argument common to both proofs is \emph{infinitesimal}.
We follow a preimage $x(c)$ of zero and ask how its signed distance
$s(c)=x(c)-c$ from the critical value changes to first order in $c$.

At a collision, $s(c)=0$ and positive transversality
(Theorem~\ref{thm:transversal}) gives $s'(c)<0$. Since
$f_c(y)=x(c)$ is equivalent to $|y|^\ell=s(c)$, two preimages
merge and disappear as $c$ increases. This gives the monotonicity
of the lap counts and hence of entropy.

For density we need a quantitative estimate \emph{before} a
collision. For certain preimages with $s(c)>0$,
Theorem~\ref{thm:speed} gives $-(s^\eta)'(c)\ge\eta/(2a_*^\ell)$,
where $\eta>0$ depends only on $\ell$. The bound is independent
of the return time. Integrating it in $c$ for arbitrarily small
initial values of $s$ rules out any open interval of nonhyperbolic
parameters in $(-a_*,-1)$.

How do we obtain these estimates in parameter space? By the
chain rule, $-s'(c)=1-x'(c)$ is a sum of inverse derivatives
along the orbit of $x(c)$. We differentiate this sum with respect
to the \emph{initial point}, keeping $c$ fixed. The key estimate
in phase space is Theorem~\ref{th:sign}. It gives $(f_c^m)''(x)>0$
at the initial point $x$ of certain orbit segments of length $m$.
This sign leads to the lower bound for first return sums
(Theorem~\ref{th:first}) used in both proofs.

In the words of Adrien Douady, as quoted by Mary Rees
\cite[Section~5]{Rees}, ``Sow the seeds in the dynamical plane
and reap the harvest in the parameter plane.'' Here both
spaces are real lines.

\subsection{Two derivatives with respect to the parameter}

Suppose that $0$ has least period $n$ for $f_{c_0}$. How do we
compare the motion of a preimage with that of the critical value?
Write $F(c,x)=f_c^{n-1}(x)$. We have $F(c_0,c_0)=0$ and
$\partial_x F(c_0,c_0)\ne0$ since $f_{c_0}^j(0)\ne0$ for $1\le j<n$.
By successive inversions with the same signs there is a local
branch $x(c)$ with $F(c,x(c))=0$ and $x(c_0)=c_0$.

The prime in $(f_c^j)'(x)$ denotes the spatial derivative.
To compute $x'(c_0)$ we differentiate in the parameter. Since
$f_c^n(0)=F(c,c)-F(c,x(c))$, we get
\[
 \left.\partial_c f_c^n(0)\right|_{c=c_0}
 =\partial_x F(c_0,c_0)\big(1-x'(c_0)\big).
\]
Indeed the terms $\partial_c F(c_0,c_0)$ cancel. It follows that
\begin{equation}\label{eq:collision}
 1-x'(c_0)=
 \frac{\left.\partial_c f_c^n(0)\right|_{c=c_0}}
      {(f_{c_0}^{n-1})'(c_0)}.
\end{equation}

\begin{theorem}[Positive transversality]\label{thm:transversal}
If $0$ has least period $n$ for $f_c$, then
\begin{equation}\label{eq:sum}
 Q(t):=\sum_{j=0}^{n-1}\frac{t^j}{(f_c^j)'(c)}>0
 \qquad(0\le t\le1).
\end{equation}
In particular
\begin{equation}\label{eq:transversal}
 \frac{\partial_c f_c^n(0)}{(f_c^{n-1})'(c)}=Q(1)>0 .
\end{equation}
\end{theorem}

To check the equality let $u_j=\partial_c f_c^j(0)$. We have
$u_1=1$ and $u_{j+1}=1+f_c'(f_c^j(0))u_j$. Thus
\[
 \frac{u_{j+1}}{(f_c^j)'(c)}
 -\frac{u_j}{(f_c^{j-1})'(c)}
 =\frac1{(f_c^j)'(c)}\qquad(1\le j<n).
\]
Summing from $j=1$ to $n-1$ gives the equality in
\eqref{eq:transversal}. The term $j=0$ in $Q(1)$ comes from $u_1=1$. For $c=0$ and
$c=-1$ the polynomials are $1$ and $1-\alpha t$, respectively.
Let us also look at period three,
where both contributions after the initial one are negative.
Writing $a=-c$, we have $a>1$ and
\[
                 0\ \longmapsto\ -a\ \longmapsto\
                 a^\ell-a=a^\alpha\ \longmapsto\ 0 .
\]
Indeed $[-a,0]$ is mapped into $[-a,0)$ if $0<a<1$, and
the cases $a\le0$ and $a=1$ cannot give period three.
Thus
\[
 Q(t)=1-\frac{\alpha a}{a^\ell}t
        -\frac{\alpha^2a^\alpha}{a^\ell}t^2
     =\frac{a(1-\alpha t)+a^\alpha(1-\alpha^2t^2)}{a^\ell}>0 .
\]
Here the critical relation itself gives the cancellation we
need. For a long orbit we will use the relations between
successive minima.

Suppose now that $-a_*<c<-1$. Put
\begin{equation}\label{eq:coordinates}
 a=-c,\qquad z=x-c,\qquad T(z)=T_c(z)=|z-a|^\ell,
 \qquad M=a^\ell .
\end{equation}
In this coordinate the critical point is $a$ and its image is zero.
We have $T(0)=M$, $a<M<2a$ and $T([0,M])=[0,M]$.

For a fixed $c$, consider pairs $(s,d)$ with $d$ a positive
integer and
\begin{equation}\label{eq:pre}
 0<s<M,\qquad T_c^d(s)=0,\qquad T_c^i(s)>s\quad(0<i<d).
\end{equation}
What does $s$ represent in the original coordinate? Since
$T_c(z)=f_c(c+z)-c$, for $x=c+s$ we have
\[
                f_c^i(x)=c+T_c^i(s).
\]
In particular $f_c^{d-1}(x)=0$, since $-c$ is the only
preimage of zero by $T_c$. An earlier visit to the critical
point would give $T_c^i(s)=0$ for some $0<i<d$. Thus $s=x-c$
is the distance from this preimage to the critical value.

For instance, if $d=1$, then $x=0$ and $s=-c$. If $d=2$,
the two preimages of zero by $f_c$ are $\pm(-c)^\alpha$.
Since $T_c(s)=-c$, the inequality $T_c(s)>s$ gives $c+s<0$.
Thus in this case
\[
             x=-(-c)^\alpha,\qquad s=-c-(-c)^\alpha.
\]
The same parameter already gives two different distances.

\medskip
\noindent\textit{Which function do we differentiate?}
Fix $c_0$ and a pair $(s_0,d)$ satisfying \eqref{eq:pre} at $c_0$.
We follow the preimage $x_0=c_0+s_0$ as $c$ varies near $c_0$.
Write $x(c)$ for its continuation. We have
\[
 x(c_0)=x_0,\qquad f_c^{d-1}(x(c))=0.
\]
We denote by $s(c)$ the distance from this preimage to the
moving critical value,
\[
                 s(c):=x(c)-c,\qquad s(c_0)=s_0.
\]
The choice of $(s_0,d)$ is understood in the notation $s(c)$.
We will estimate the derivative of $s(c)^\eta$ at $c_0$.

How do we construct this branch? The last step from $-c$ to zero
is critical. In particular $(T_{c_0}^d)'(s_0)=0$. We use instead
the equation $T_c^{d-1}(s(c))=-c$ and invert the preceding steps.
Fix the signs
$\sigma_i=\operatorname{sgn}(f_{c_0}^i(x_0))$ for $0\le i<d-1$.
They are nonzero since the first visit to zero occurs at time $d-1$.
Set $z_d(c)=0$ and compute the other points in decreasing order of $i$,
\begin{equation}\label{eq:back}
 \begin{aligned}
 z_{d-1}(c)&=-c,\\
 z_i(c)&=-c+\sigma_i z_{i+1}(c)^\alpha\qquad(0\le i<d-1).
 \end{aligned}
\end{equation}
Then $s(c)=z_0(c)$ and $x(c)=c+z_0(c)$. Indeed, at $c_0$ the
recursion recovers $z_i(c_0)=T_{c_0}^i(s_0)$. All arguments of
the powers in \eqref{eq:back} are positive there. Hence the
$z_i(c)$ are real analytic near $c_0$. They satisfy
$T_c(z_i(c))=z_{i+1}(c)$, and the strict inequalities in
\eqref{eq:pre} persist by continuity. Any continuous continuation
of $x_0$ solving $f_c^{d-1}(x(c))=0$ has the same signs near
$c_0$, so \eqref{eq:back} also proves local uniqueness.

\begin{theorem}[Speed of preimages]\label{thm:speed}
Fix $-a_*<c_0<-1$ and suppose every periodic orbit of $f_{c_0}$
is repelling. There are pairs $(s_0,d)$ satisfying \eqref{eq:pre}
at $c_0$ with $s_0$ arbitrarily close to zero.

For every such pair, let $x(c)$ be the unique local analytic
solution of $f_c^{d-1}(x(c))=0$ with $x(c_0)=c_0+s_0$.
Then the distance $s(c)=x(c)-c$ satisfies
\begin{equation}\label{eq:speed}
 -\left.\frac{d}{dc}\big(s(c)^\eta\big)\right|_{c=c_0}
 \ge \frac{\eta}{2a_*^\ell},
 \qquad \eta=\frac12\min\{\alpha,\delta\}.
\end{equation}
\end{theorem}

Since $s'(c)=x'(c)-1$, the left hand side of \eqref{eq:speed} is
\[
              \eta s_0^{\eta-1}\big(1-x'(c_0)\big).
\]
The term $1$ comes from the motion of the critical value.
For instance, when $d=2$ we have
$-s'(c)=1-\alpha(-c)^{\alpha-1}$.

Repulsion is assumed only at $c_0$. The bound is independent
of the chosen preimage and of $d$. If the same branch continues
and the estimate holds at every parameter of $[c_0,c_1]$, then
\[
 0<s(c_1)^\eta\le s_0^\eta-\frac{\eta}{2a_*^\ell}(c_1-c_0).
\]
For sufficiently small $s_0$ this is impossible. This is how
we will prove density.

\subsection{Where the two questions meet}
For $0\le i<d-1$ the inverse step has derivative
$\alpha\sigma_i z_{i+1}(c)^{\alpha-1}=1/T_c'(z_i(c))$ with
respect to its input. Thus \eqref{eq:back} gives, with signs fixed,
\[
 z_{d-1}'(c)=-1,\qquad
 z_i'(c)=-1+\frac{z_{i+1}'(c)}{T_c'(z_i(c))}.
\]
Since $s(c)=z_0(c)$, successive substitution yields
\begin{equation}\label{eq:velocitysum}
 -s'(c)=\sum_{j=0}^{d-1}\frac{1}{(T_c^j)'(s(c))}.
\end{equation}
Each summand is the product of the first $j$ inverse derivatives
by the chain rule. The empty product is $1$ and the longest
product stops just before the critical step from $-c$ to zero.
Since $(T_c^j)'(0)=(f_c^j)'(c)$, the sum in \eqref{eq:sum} at
$t=1$ has the same form, starting at $0$ instead of $s(c)$.

Now fix $c$, vary $s\in(0,M]$ and stop at the first $d\ge1$
with $T^d(s)\le s$, if there is one. Where $d$ is locally
constant we differentiate the sum in the \emph{space} variable
$s$. Its derivative is a combination of return sums starting at
larger points. What are the signs of the coefficients?

\subsection{The main steps of the proof}

Let $m\ge1$ and let $g$ be the local inverse of $T^m$ taking
$y>0$ to $x\in[0,y]$. Suppose $T^i(x)>y$ for $0<i<m$.
Assume that every periodic orbit of $T$ with positive minimum
is repelling. Theorem~\ref{th:sign} gives
\[
                         \frac{g''(y)}{g'(y)}<0 .
\]
We need this sign only at $y$. In Part~\ref{part:sums} we use it
in the identity of Proposition~\ref{lem:rising} to obtain a lower
bound independent of the return time, Theorem~\ref{th:first}.
For density we apply the bound at preimages of zero. At a
periodic critical point we pass to a limit of finite sums.

To prove the sign, we increase $y$ until it meets an intermediate
point. At this first meeting we have a shorter segment followed by a
periodic orbit. If one turn reverses orientation we must compare two
terms of opposite signs. This is why we need a quantitative estimate
at the minimum of a periodic orbit, Theorem~\ref{th:cycle}.
Sections~\ref{sec:meeting} and~\ref{sec:induction} explain how to
prove the two assertions together by induction on the length.
We close the induction in Section~\ref{sec:end}.

\medskip
\noindent\begin{minipage}{\linewidth}\small
\textsc{Main implications.}
The first three lines assume the sign through length $m$
and the cycle estimate through period $m-1$.
\par\smallskip
\centering
\begin{tabular}{@{}ll@{}}
\multicolumn{1}{@{}l}{\emph{We use}} & \emph{To obtain}\\ \hline
\ref{le:meeting}, \ref{le:partner}--\ref{le:onevisit}
 & \ref{pr:allcomparison} on a cycle with a known estimate\\
\ref{pr:allcomparison}, Parts~\ref{part:cycles} and~\ref{part:last}
 & \ref{pr:cyclestep}, the cycle estimate at period $m$\\
\ref{le:meeting}, \ref{pr:allcomparison}, \ref{pr:cyclestep}
 & \ref{le:signstep}, the sign at length $m+1$\\ \hline
\ref{pr:witness}, \ref{lem:expansion}
 & \ref{lem:scale}, then \ref{prop:weight} for the successive minima\\
\ref{pr:expansion}, \ref{lem:null}, \ref{lem:exception},
 \ref{lem:rising}, \ref{prop:weight}
 & \ref{th:first}, the lower bound at a first return\\
\ref{th:first}, \ref{lem:rising}, \ref{th:sign}, \ref{lem:attract}
 & \ref{thm:transversal}, then \ref{thm:entropy} by \ref{pr:words} and \ref{pr:laps}\\
\ref{th:first}, \ref{le:accumulation}
 & \ref{thm:speed}, then \ref{thm:density} by \ref{lem:attract},
   \ref{lem:neutral} and \ref{pr:expansion}
\end{tabular}
\end{minipage}\par

\addtocontents{toc}{\protect\setcounter{tocdepth}{1}}
\section*{Historical background}\label{sec:history}

We explain why the sign of the sum in \eqref{eq:transversal}
determines the direction of a bifurcation and why the nonvanishing
of the corresponding infinite sum matters in the study of typical
parameters.

\subsection*{The sign needed for monotonicity}
The signs of $f_c^j(0)$, $j\ge1$, including zeros, form the
\emph{kneading sequence}.
Milnor and Thurston related the kneading invariant to entropy.
In \cite[Section~13]{MT} they proved monotonicity of the kneading
invariant and of the number of laps of each iterate in the real
quadratic family. They credit the first proof to Douady, Hubbard
and Sullivan. Douady and Hubbard
\cite[Expos\'e~VI, Section~5, Corollary~2]{DH} proved that when
$0$ is periodic for $x^2+c$, the period and the relative order of
the successive images of $0$ determine the real parameter $c$.
See also Douady \cite{Douady} and Sullivan's proof in de Melo and
van Strien \cite[Theorem~VI.4.2]{dMvS}.

Tsujii \cite{TsuNote,TsuMon} reduced monotonicity to a question
about derivatives. Suppose that $0$ has least period $n$.
The sign of $(f_c^{n-1})'(c)$ tells us whether $f_c^n$ has a
minimum or a maximum at $0$. Indeed the first iterate has a
minimum and the next $n-1$ iterates preserve or reverse the order
near the critical value according to this sign. Tsujii proved for
$\ell=2$ that $\partial_c f_c^n(0)$ has the same sign. Thus, as
$c$ increases, a minimum passes through zero upwards and a maximum
passes through zero downwards. In both cases two nearby solutions
of $f_c^n(x)=0$ disappear. This is the content of the inequality
$Q(1)>0$ in \eqref{eq:transversal}. For instance, at $c=-1$ the
parameter derivative is $1-\ell<0$ and the spatial derivative
is $-\ell<0$.

Tsujii \cite{TsuNote} expressed the quotient at $t=1$ as a
determinant. We give the calculation for $Q(t)$ in our notation.
Suppose $n\ge2$ and put $x_i=f_c^i(0)$ for $1\le i\le n$.
Given $y=(y_1,\ldots,y_{n-1})$ near $(x_1,\ldots,x_{n-1})$,
put $y_n=0$. Use $y_1$ as critical value and take the preimage of
each $y_{i+1}$ on the branch containing $x_i$. This gives
\[
 \Phi_i(y)=\operatorname{sgn}(x_i)(y_{i+1}-y_1)^\alpha,
 \qquad 1\le i<n .
\]
The point $(x_1,\ldots,x_{n-1})$ is fixed by $\Phi$. Since
$|\Phi_i(y)|^\ell+y_1=y_{i+1}$, the derivative $D\Phi$ there
satisfies
\[
 (D\Phi\,h)_i=\frac{h_{i+1}-h_1}{f_c'(x_i)},\qquad h_n=0.
\]
In $I-tD\Phi$, add $t/f_c'(x_i)$ times row $i+1$ to row $i$,
successively for $i=n-2,\ldots,1$. This eliminates the term in
$h_{i+1}$ at each step. The first row now gives
\[
 \left(1+\sum_{j=1}^{n-1}
   \frac{t^j}{f_c'(x_1)\cdots f_c'(x_j)}\right)h_1=Q(t)h_1 .
\]
The submatrix obtained by deleting the first row and column is
the identity. Thus $\det(I-tD\Phi)=Q(t)$. A zero in $(0,1]$
would give an eigenvalue $1/t\ge1$. Tsujii
\cite[Lemma~2]{TsuNote} excluded such eigenvalues for $\ell=2$.
Thus in this case $Q(t)$ keeps the sign of $Q(0)=1$ on $[0,1]$.

By lifting holomorphic motions of finite orbits, Levin, Shen and
van Strien \cite[Corollary~2.7 and Theorem~A.1]{LSV} obtained
$Q(1)>0$ for even integer orders. For each integer $L\ge1$ they
also proved it for all sufficiently large real orders if the critical
cycle visits $(-\infty,0)$ at most $L$ times per period.

Benedicks and Rodrigues \cite[Theorem~4.2]{BR} state that entropy
is monotone in the parameter for every real critical order greater
than one, but the proof seems to be incomplete.

Here we prove $Q(1)>0$ using real inverse branches.
In Section~\ref{sec:entropy} we use this sign to compare the numbers
of laps, and then the formula of Misiurewicz and Szlenk \cite{MS}
to compare the entropies.

Consider polynomial self-maps of $[-1,1]$ taking endpoints to
endpoints, with all critical points real, simple and in $(-1,1)$.
Fix the degree and the orientation of the leftmost branch. Milnor
asked whether the maps of a given entropy form a connected set.
Milnor and Tresser \cite{MTr} used a result of Heckman \cite{Heckman}
to prove connectedness in the cubic case. Bruin and van Strien
\cite[Main Theorem]{BvS} proved it in every degree. Kozlovski
\cite[Theorems~A and~B]{KozEntropy} gave a more general proof.

\subsection*{Simple zeros of critical relations}
A short calculation explains what arithmetic gives in the polynomial
case. For $z\mapsto z^d+c$, $d\ge2$ an integer, write $P_j(c)$ for
the $j$-th image of $0$. Then $P_0=0$, $P_1(c)=c$ and
\[
 P_{j+1}=P_j^d+c,\qquad P_{j+1}'=dP_j^{d-1}P_j'+1 .
\]
Each $P_j$, $j\ge1$, is monic with integer coefficients. If $P_n(c)=0$,
then $c$ is an algebraic integer and $P_n'(c)=1+d b$ for some
algebraic integer $b$. This cannot vanish, since $-1/d$ is not
an algebraic integer. For this argument of Gleason see Buff,
Epstein and Koch \cite[Lemma~14]{BEK}.

Suppose instead that the first repetition is $P_N(c)=P_m(c)$
with $N>m\ge1$. The predecessors are distinct and have the same
$d$-th power. Thus neither is zero and $m\ge2$. In the product
\[
 P_N-P_m=\prod_{\omega^d=1}(P_{N-1}-\omega P_{m-1})
\]
exactly one factor vanishes at $c$, and for this factor $\omega\ne1$.
Douady and Hubbard \cite[Chapter~V, Section~2, Lemma~1]{DHP}
proved simplicity in degree two. The general statement appears
in the appendix by Epstein and Poonen \cite[Theorem~2]{Epstein}.
Buff \cite[Lemma~4]{Buff} corrected the proof by showing that
each factor with $\omega\ne1$ has only simple zeros.

For every rational $\ell>1$, Li, Lu and Wang \cite[Theorem~1.1]{LLW}
proved by arithmetic methods that $\partial_c f_c^n(0)\ne0$ at
every first return. This gives $Q(1)\ne0$. To decide on which side
the two preimages exist we still need its sign.

For the correspondence $(w-c)^q=z^p$, $p>q\ge1$ integers, choose
one image $w$ of $z$ at each step. At a Misiurewicz parameter
\cite[Definition~1.2]{Siqueira}, zero has a unique bounded forward
orbit and it is strictly preperiodic. It lands on a repelling cycle.
Continuing the same branches gives a preperiodic point which
coincides with the critical value at this parameter. Transversality
means that their velocities differ.
Siqueira \cite[Theorem~3.1]{Siqueira} proved this for $(p,q)=(4,2)$,
where the two choices are $c\pm z^2$. Mandap
\cite[Theorem~1.1]{Mandap} proved it for coprime
$p>q\ge2$. Morales and Siqueira \cite[Theorem~C]{MorSiq} proved
it for $p\ne2q$ and also for $p=2q$ when $4\nmid q$ or $q$ is a
power of two. In \eqref{eq:collision} we make the same comparison
of velocities for a branch landing on the critical point.

Epstein \cite{EpsteinTrans} studied transversality in deformation
spaces of holomorphic maps. Buff and Epstein
\cite[Theorem~1]{BE} used quadratic differentials to prove
transversality at postcritically finite maps with simple critical
points and no critical point in the postcritical set, excluding
flexible Latt\`es maps. They used this result to describe the
support of the bifurcation measure.
Levin, Shen and van Strien \cite[Theorem~3.2]{LSVRat} showed how
to choose independent critical relations for rational maps other
than flexible Latt\`es maps, allowing prescribed critical
multiplicities.

\subsection*{From Jakobson's theorem to Tsujii's condition}
Jakobson \cite{Jak} proved that for a set of parameters of positive
Lebesgue measure the map $x\mapsto a x(1-x)$ admits an absolutely
continuous invariant probability measure. See also Benedicks and
Carleson \cite{BC} and Tsujii \cite{TsuBCJ}. How can we compare
motion in parameter space with expansion along the critical orbit?

Let
$F_\tau$ be a $C^1$ family of maps with critical point fixed at $0$,
write $f=F_0$, $c=f(0)$, and put
$v(x)=\left.\partial_\tau F_\tau(x)\right|_{\tau=0}$.
As long as $(f^m)'(c)\ne0$, the calculation following
\eqref{eq:transversal} gives
\[
 \frac{\left.\partial_\tau F_\tau^{m+1}(0)\right|_{\tau=0}}
      {(f^m)'(c)}
 =\sum_{j=0}^{m}\frac{v(f^j(0))}{(f^j)'(c)} .
\]
Indeed, at step $j+1$ the chain rule adds $v(f^j(0))$ in
place of $1$. For $F_\tau=f_{c+\tau}$ we have $v=1$, and at a
first return of time $n$ we stop at $m=n-1$.

Suppose now that the critical orbit is bounded and satisfies the
\emph{summability condition}
\[
                 \sum_{j=0}^{\infty}\frac{1}{|(f^j)'(c)|}<\infty .
\]
Since $v$ is bounded on the orbit, the normalized parameter
derivatives converge to the absolutely convergent sum
\[
                   J(f,v)=\sum_{j=0}^{\infty}
                      \frac{v(f^j(0))}{(f^j)'(c)} .
\]
In generalizing Jakobson's theorem, Tsujii \cite{TsuLyap} used
$J(f,v)\ne0$ together with expansion and recurrence assumptions.
See Avila and Moreira \cite[equation~(5.1)]{AM} for the unimodal
case. Under this transversality condition the absolute value of
the quotient lies between
$|J(f,v)|/2$ and $2|J(f,v)|$ for all sufficiently large $m$.
Thus the parameter and spatial derivatives are comparable in
absolute value, uniformly in $m$.

In the regular one-parameter families of interval maps considered
by Gao and Shen \cite[Main Theorem]{GaoShen}, the initial map has
no attracting or neutral cycles. If summability and transversality
hold at every critical point, the initial parameter is a Lebesgue
density point of parameters satisfying the Collet--Eckmann
condition and strong polynomial recurrence. The latter means that
for each $\beta>1$ there is $C_\beta>0$ such that
$|f^j(x)-y|\ge C_\beta j^{-\beta}$ for all critical points $x,y$
of the map in question and all $j\ge1$.

For example, when $\ell=2$ and $c=-2$ the critical orbit is
$0\mapsto-2\mapsto2\mapsto2$. Since $(f_{-2}^j)'(-2)=-4^j$
for $j\ge1$, we get
\[
                    J(f_{-2},1)=1-\sum_{j=1}^\infty 4^{-j}
                                =\frac23 .
\]
To see the meaning of $2/3$, continue the fixed point $2$ as
$b(c)$. Differentiating $b(c)^2+c=b(c)$ gives $b'(-2)=-1/3$.
As in \eqref{eq:collision}, compare $c$ with the preimage $-b(c)$
which coincides with it at $c=-2$. We get
\[
          \left.\frac{d}{dc}\big(c-(-b(c))\big)\right|_{c=-2}
                       =1+b'(-2)=\frac23 .
\]

What takes the place of $-b(c)$ when the critical orbit is infinite?
Colli and Pinheiro \cite[p.~260 and Section~5]{CP} study $C^3$
families of $S$-unimodal maps with a quadratic critical point.
At the Misiurewicz bifurcation the critical point is nonrecurrent.
They assume that $f$ is nonrenormalizable and has no periodic
attractor. The critical value $c=f(0)$ then belongs to an expanding
set. Let $w(\tau)$ be the hyperbolic continuation of this point,
with $w(0)=c$. In our notation their formula for its velocity gives
\[
 w'(0)=-\sum_{j=1}^\infty\frac{v(f^j(0))}{(f^j)'(c)},\qquad
 \left.\frac{d}{d\tau}\big(F_\tau(0)-w(\tau)\big)\right|_{\tau=0}
 =J(f,v).
\]
Thus their transversality hypothesis is precisely $J(f,v)\ne0$.

The critical value then crosses nearby continuations with relative
speed bounded away from zero. Together with bounded distortion this
gives an exhaustion of a parameter interval up to a set of measure
zero \cite[Lemma~5.3]{CP}. At each step, in each remaining interval,
the critical orbit returns to a small neighborhood of the critical
point for at least a fixed proportion of the parameters. On the
resulting intervals Colli and Pinheiro verify the starting conditions
for Colli's control of parameter distortion in generalized
renormalization \cite{Colli} and extend his argument to $C^3$
families \cite[Theorem~2.5 and Appendix~A]{CP}. For almost every
nearby parameter the map is renormalizable or admits an absolutely
continuous invariant probability measure \cite[Theorem~1.1]{CP}.

Tsujii \cite[Theorem~1]{TsuCE} proved $J(f_c,1)>0$ at real
quadratic Collet--Eckmann parameters. His family $x\mapsto a-x^2$
becomes ours under $x\mapsto-x$, $a=-c$. The two changes of sign
cancel in the parameter derivative. The
Collet--Eckmann estimate $|(f_c^j)'(c)|\ge A\lambda^j$ for
$j\ge1$, with $A>0$ and $\lambda>1$, implies summability by
comparison with a geometric series.

For $f(z)=z^2+c$, $c\in\mathbb C$, with bounded critical orbit,
Levin \cite[Corollary~1(b)]{Levin} and, independently, Avila
\cite[Corollary~A.4]{Avila} proved that summability alone implies
$J(f,1)\ne0$. For polynomials with fixed critical multiplicities,
Levin \cite[Theorem~2]{LevinWeak} used the critical values as local
coordinates. The limits of the normalized derivatives in these
coordinates form a matrix with independent rows, one for each
summable critical point with bounded orbit.

\subsection*{Infinitesimal conjugacies}
Why should the sum vanish when we move inside a topological class?
Suppose that $F_\tau\circ h_\tau=h_\tau\circ f$, where
$h_0$ is the identity, $h_\tau(0)=0$ and
$\xi(x)=\left.\partial_\tau h_\tau(x)\right|_{\tau=0}$ exists
and is bounded on the critical orbit. Differentiation on this
orbit gives the twisted cohomological equation
\[
                 v(x)=\xi(f(x))-f'(x)\xi(x).
\]
At $0$ this gives $v(0)=\xi(c)$. For $1\le j\le m$ with
$(f^m)'(c)\ne0$ we have
\[
 \frac{v(f^j(0))}{(f^j)'(c)}
   =\frac{\xi(f^{j+1}(0))}{(f^j)'(c)}
    -\frac{\xi(f^j(0))}{(f^{j-1})'(c)} .
\]
On summing, the first negative term cancels $v(0)$ and we get
\[
 \sum_{j=0}^m\frac{v(f^j(0))}{(f^j)'(c)}
       =\frac{\xi(f^{m+1}(0))}{(f^m)'(c)} .
\]
At a first return of time $n$ take $m=n-1$. The right hand side
vanishes because $\xi(0)=0$. Under summability we let $m\to\infty$.
Since $\xi$ is bounded and $|(f^m)'(c)|\to\infty$, we get $J(f,v)=0$.

Ma\~n\'e \cite{ManeHerman} used infinitesimal conjugacies to
study the instability of Herman rings. For quadratic-like maps,
a hybrid conjugacy is quasiconformal near the filled Julia set
and its complex dilatation vanishes almost everywhere on that set.
Lyubich \cite[Theorem~4.11]{LyuFCT} proved that the hybrid classes
with connected filled Julia set are complex analytic submanifolds
of codimension one in the space of quadratic-like germs and that
the quadratic family is transverse to them.

For $f(z)=z^2+c$ with bounded summable critical orbit, Avila
\cite[Theorem~A.3]{Avila} identified the tangent space to the
hybrid class with the kernel of $v\mapsto J(f,v)$ on infinitesimal
perturbations of the germ. Thus the velocity $v=1$ of the
quadratic family satisfies $J(f,1)\ne0$.
For real analytic unimodal maps with a quadratic critical point,
see Avila, Lyubich and de Melo \cite[Theorem~A]{ALM} for the
codimension of real hybrid classes and Avila and Moreira
\cite[Lemma~5.5]{AM} for the description of the tangent space
under summability.

For a $C^1$ family of piecewise expanding $C^1$ unimodal maps,
Baladi and Smania \cite[Theorem~1]{BS} proved that a deformation
preserving the topological class satisfies $J(f_t,\partial_t f_t)=0$
for all small $t$. At a periodic turning point one stops the sum
just before the first return. The converse holds if the initial
map is stably $\varepsilon$-expansive. This means that for every
nearby map each nondegenerate interval has an iterate of length
greater than the same $\varepsilon>0$.

For a transverse $C^2$ family of mixing piecewise expanding $C^4$
unimodal maps, de Lima and Smania \cite[Theorem~1.1]{dLS} studied
the average of a Lipschitz observable with respect to the absolutely
continuous invariant probability measure. If its asymptotic variance
is positive at every parameter, the normalized difference quotients
of the average satisfy a central limit theorem with respect to
Lebesgue measure in parameter space.

For the $C^3$ unimodal maps of \cite[Theorem~2.4]{BSsmooth} with
negative Schwarzian derivative and a quadratic critical point,
assume Collet--Eckmann growth and Benedicks--Carleson recurrence.
Baladi and Smania proved that if $v=X\circ f$ with $X$ Lipschitz
and $J(f,v)=0$, the twisted cohomological equation has a continuous
solution vanishing at the critical point.

How regular can $\xi$ be? For a $C^{2+\varepsilon}$ expanding
circle map and $v$ of class $C^{1+\varepsilon}$, de Lima and
Smania \cite[Proposition~1.1]{dLSW} proved that the bounded
solution satisfies the Zygmund estimate, uniformly in $x$ and $|h|\le1$,
\[
 |\xi(x+h)+\xi(x-h)-2\xi(x)|\le C|h|.
\]
Grotta-Ragazzo and Smania \cite{GRS1} studied the regularity of
Birkhoff sums as distributions. For piecewise expanding interval
maps they wrote continuous infinitesimal conjugacies as primitives
of such distributions up to a Lipschitz function
\cite[Theorem~7.1]{GRS2}. Assuming a Lasota--Yorke inequality
with uniform constants in a neighborhood of the map, they proved
that the topological classes in their piecewise $C^k$ spaces,
$k\ge3$, are Banach manifolds of finite codimension
\cite[Theorem~10.2]{GRS2}.
See also Smania's survey~\cite{SmSurvey}.

\subsection*{Density of hyperbolicity}
Fatou \cite[p.~73]{Fatou} observed that expansion of an iterate on
the Julia set persists under small changes of the coefficients.
He suggested that this property should hold for general rational
maps. Smale \cite[Problem~11]{Smale} asked
whether every smooth interval map can be approximated in the
$C^r$ topology, $r>1$, by hyperbolic maps.

For the real quadratic family, Lyubich \cite{Lyu} and Graczyk and \'Swi\k{a}tek
\cite{GS} proved density independently.
Sullivan proposed reducing the density question to rigidity.
If an interval of parameters contains no attracting cycle, the
critical point cannot be periodic there. By continuity each
$f_c^j(0)$, $j\ge1$, has constant sign on this interval.
Thus one has to exclude an interval of nonhyperbolic parameters
with the same kneading sequence. See Sullivan \cite{Sullivan} for
complex bounds in renormalization with bounded combinatorics and
\cite[Section~1.1]{KSS} for the history of this approach.
For $z^d+c$ of arbitrary integer degree $d\ge2$ with connected
Julia set, Avila, Kahn, Lyubich and Shen \cite{AKLS} proved
combinatorial rigidity for at most finitely renormalizable maps
with all cycles repelling.

Kozlovski \cite{Koz} proved $C^k$ density for unimodal maps and
Shen \cite{Shen} proved $C^2$ density for interval maps.
Kozlovski, Shen and van Strien \cite[Rigidity Theorem]{KSSrig}
considered real polynomials of the same degree with connected
Julia sets, only real simple critical points and no neutral cycles.
They proved that a topological conjugacy on the real line implies
the existence of a quasiconformal conjugacy on the plane.
In \cite[Theorems~1 and~2]{KSS} they proved density for $C^k$
interval maps and showed that any real polynomial can be approximated
by polynomials of the same degree which are hyperbolic on the real
line. Such an approximation allows other coefficients to vary.
For instance, for $x^4+c$ we want to keep the critical point at
$0$ of order four and vary only the constant term.

What happens at almost every parameter? Lyubich \cite{LyuRS}
proved that the infinitely renormalizable real quadratic parameters
form a null set. Together with the earlier work of Lyubich, Martens
and Nowicki on the finitely renormalizable case, this gives the
following dichotomy. For almost every $c\in[-2,1/4]$ there is either
an attracting cycle or an absolutely continuous invariant probability
measure. For each even degree $d\ge2$,
Avila, Lyubich and Shen \cite[Theorem~1.1]{ALS} proved that for
almost every real $c$ with bounded critical orbit, $x^d+c$ has
an attracting cycle, satisfies the Collet--Eckmann condition or
is infinitely renormalizable.

In our family, suppose we can follow a preimage on $[c_0,c_1]$
and \eqref{eq:speed} holds throughout this interval. Integration
gives $c_1-c_0\le 2a_*^\ell s(c_0)^\eta/\eta$, independently of
the time the preimage takes to reach $0$. In
Section~\ref{sec:density} we let $s(c_0)$ tend to zero without
assuming summability along the critical orbit.

\clearpage
\part{From preimages to the two theorems}\label{part:applications}

\section{Counting the preimages}\label{sec:entropy}

We will deduce Theorem~\ref{thm:entropy} from
Theorem~\ref{thm:transversal}. The point is that the $j$-th preimages
of zero which do not reach zero earlier can be distinguished by
their signs up to time $j-1$. We will prove that every such list of
signs persists when we decrease $c$ in $[-a_*,c_+]$.

\subsection{The interval of bounded orbits}
The maximum of $x-x^\ell$ on $[0,\infty)$ is $c_+$, attained
at $\ell^{-1/(\ell-1)}$. For $c>c_+$ every orbit escapes. Indeed
$f_c(x)-x\ge c-c_+>0$ on the whole line.
For $c\le c_+$ let $b$ be the largest nonnegative solution of
$b-b^\ell=c$. Points with $|x|>b$ escape to
infinity. Indeed $f_c(x)>|x|$ there and a finite limit of
the increasing positive tail would be a fixed point above $b$.
Since $a_*-a_*^\ell=-a_*$ and $x-x^\ell$ decreases to the right
of its maximum, for $-a_*\le c\le c_+$ we have $b\le a_*$ and
\[
 c=b-b^\ell\ge-b,\qquad f_c([-b,b])=[c,b].
\]
Consequently $K_c=[-b,b]$. At $c=-a_*$, both laps are onto
$[-a_*,a_*]$, so the iterate of order $n$ has $2^n$ laps.
For $c<-a_*$ we have $b>a_*$ and $c<-b$, so the critical
orbit escapes and $K_c$ is the compact set of points which stay
in $[-b,b]$ forever. In particular we have verified the claim
about the parameter interval in Section~\ref{sec:intro}.

\subsection{Which of the preimages can disappear?}

For $m\ge1$ we say that a list of signs
$(\sigma_1,\ldots,\sigma_m)$ is \emph{realized at $c$} if
there is a point $x$ such that
\[
 f_c^m(x)=0,\qquad
 \operatorname{sgn}(f_c^{m-i}(x))=\sigma_i\in\{-1,1\}
 \quad (1\le i\le m).
\]
Thus the first visit to zero is at time $m$. We read the signs
backwards, starting at the point just before zero.

\begin{proposition}[Persistence of a list of signs]\label{pr:words}
Assume \eqref{eq:transversal} at every first return of the critical
point. If $-a_*\le c_1<c_2\le c_+$, each list of signs realized
at $c_2$ is realized at $c_1$.
\end{proposition}

\begin{proof}
We can recover the point from the list. Starting at $y_0=0$, write
\begin{equation}\label{eq:preimage}
 y_{i+1}=\sigma_{i+1}(y_i-c)^\alpha,\qquad
 y_i>c,\quad 0\le i<m,\quad \sigma_{i+1}\in\{-1,1\}.
\end{equation}
For a fixed list these inequalities define an open set of
parameters. They ensure that $y_1,\ldots,y_m$ are nonzero.
Since $f_c(y_{i+1})=y_i$, the only possible point realizing
the list is $x=y_m$. Conversely, whenever the recursion is
defined, $y_m$ realizes the list. For $-a_*\le c\le c_+$ it
lies in $(-b,b)$ since its orbit stays bounded and both
endpoints map to the positive fixed point $b$.

Suppose that the list is realized at $c_2$ and fails to be
realized at $c_1$. Let $c_*\in[c_1,c_2)$ be the left endpoint
of the component of its domain containing $c_2$. Taking limits
from the right in \eqref{eq:preimage}, one step at a time,
defines $y_i(c_*)$ with $y_i(c_*)\ge c_*$ for $i<m$. At least
one equality holds, since strict inequalities persist locally.
Let $j<m$ be the first index such that $y_j(c_*)=c_*$. Then
$y_j(c)$ is differentiable near $c_*$ and
$f_c^j(y_j(c))=0$. At $c_*$ the first return time of zero is
$j+1$, since the remaining points $y_{j-1},\ldots,y_1$
are nonzero. This includes $j=0$, when the returning point
is already fixed. By \eqref{eq:collision} with $x(c)=y_j(c)$ we obtain
\[
 \left.\frac{d}{dc}(c-y_j(c))\right|_{c=c_*}
   =Q(1)>0 .
\]
But $c-y_j(c)<0$ immediately to the right of $c_*$.
This is a contradiction.
\end{proof}

The turning points of $f_c^n$ are exactly the points whose
first visit to zero is at one of the times $0,\ldots,n-1$.
Indeed, before this visit the map is locally strictly monotone.
At the visit the next step gives a strict extremum. Each
remaining iterate is strictly monotone on a sufficiently short
one-sided interval at the image of this extremum, so the
extremum persists. Away from these points all derivatives in the
product are nonzero. Thus $L_n$ is one plus the sum of the
numbers of first visits at the indicated times, counting zero
itself at time zero. More precisely, put
\[
 N_j(c)=\#\{x\in K_c:f_c^j(x)=0,\ f_c^i(x)\ne0\ (0\le i<j)\}.
\]
Then
\begin{equation}\label{eq:lapcount}
 L_n(f_c|_{K_c})=1+\sum_{j=0}^{n-1}N_j(c),\qquad N_0(c)=1 .
\end{equation}
Thus Proposition~\ref{pr:words} proves the assertion about laps.

\subsection{A finite comparison with separated sets}

We include the part of the formula of Misiurewicz and Szlenk
\cite{MS} that we need. For a continuous self-map $f$ of a
nonempty compact subset $I$ of the line we use the following definition
of entropy.
For $n\ge1$ let
\[
 d_n(x,y)=\max_{0\le j<n}|f^j(x)-f^j(y)|
\]
and let $N_n(f,\varepsilon)$ be the largest cardinality of a subset
of $I$ with pairwise $d_n$-distances at least $\varepsilon>0$.
Here and below we call such sets $(n,\varepsilon)$-separated.
The notation $N_n(f,\varepsilon)$ counts separated points,
whereas $N_j(c)$ in \eqref{eq:lapcount} counts first visits.
The maximum is finite by compactness of the image of $I$ under
$x\mapsto(x,f(x),\ldots,f^{n-1}(x))$. We use the definition
\[
 h_{\rm top}(f)=\sup_{\varepsilon>0}
 \limsup_{n\to\infty}\frac{\log N_n(f,\varepsilon)}{n}.
\]

Suppose now that the compact set is a nondegenerate interval $I$
and $f$ is piecewise strictly monotone with finitely many laps.
Write $L_n(f)$ for the number of laps of $f^n$ on $I$.
There are finitely many at every time. Indeed a subdivision
for $f^{n+1}$ is obtained by cutting each lap of $f^n$ at the
preimages by $f^n$ of the interior endpoints of the laps of $f$.

\begin{proposition}[Entropy and laps]\label{pr:laps}
For all $n\ge1$ and $\varepsilon>0$,
\begin{equation}\label{eq:lapupper}
 N_n(f,\varepsilon)\le L_n(f)(1+n|I|/\varepsilon).
\end{equation}
For each integer $q\ge1$ there is $\varepsilon_q>0$ such that for
all $n\ge1$,
\begin{equation}\label{eq:laplower}
 L_n(f)\le 2^{\lceil n/q\rceil} N_n(f,\varepsilon_q).
\end{equation}
Consequently $h_{\rm top}(f)=\limsup_n n^{-1}\log L_n(f)$.
\end{proposition}
\begin{proof}
On a lap of $f^n$ each $f^j$ with $0\le j<n$ is injective, since
an equality of two images would persist until time $n$. Thus each
of these maps is strictly monotone there. If $x_1<\cdots<x_r$ are
points of a separated set in this lap, then
\[
 (r-1)\varepsilon
 \le\sum_{j=0}^{n-1}\sum_{i=1}^{r-1}|f^j(x_{i+1})-f^j(x_i)|
 =\sum_{j=0}^{n-1}|f^j(x_r)-f^j(x_1)|\le n|I|.
\]
Summing the upper bound on $r$ gives \eqref{eq:lapupper}.

To count laps inside a ball for $d_n$, fix $q$ and choose
$2\varepsilon_q$ smaller than the length of every lap of $f^q$.
An interval of length at most $2\varepsilon_q$ can meet at most
two such laps. Choose a separated set of maximum cardinality at
this scale. Its open $d_n$-balls of radius $\varepsilon_q$ cover
$I$, since otherwise we could add another point.

Choose one point in the interior of each lap of $f^n$ and assign
it to a ball containing it. For the points assigned to one ball
record a lap of $f^q$ containing $f^{jq}(x)$ at each time
$jq<n$, $j\ge0$. At a shared endpoint choose either lap.
At any one of these times the images of all the assigned points
are within $\varepsilon_q$ of the image of the center. Hence there
are at most two choices per time.

If $x<x'$ have the same record, then $f^q$ is strictly monotone
on $[x,x']$. Its image is the interval between the two images.
The next entry of the record puts that whole interval in a lap of
$f^q$. Continuing in this way, $f^{q\lceil n/q\rceil}$ is strictly
monotone on $[x,x']$. It follows by injectivity that $f^n$ is
strictly monotone there as well. This is impossible for points
chosen in the interiors of different laps. Counting the records
gives \eqref{eq:laplower}.

Taking logarithms, dividing by $n$ and taking upper limits gives
\[
 h_{\rm top}(f)\le \limsup_n \frac{\log L_n(f)}n
 \le h_{\rm top}(f)+\frac{\log 2}{q}.
\]
Here $q$ is fixed while $n$ tends to infinity. Letting $q$ tend to
infinity proves the assertion.
\end{proof}

\begin{proof}[Proof of Theorem~\ref{thm:entropy}]
On $[-a_*,c_+]$ apply Proposition~\ref{pr:laps} to
\eqref{eq:lapcount} and use Proposition~\ref{pr:words} and
Theorem~\ref{thm:transversal}. In particular the entropy at
$-a_*$ is $\log 2$. We check the two constant parts of the
entropy function.
For $-1\le c<0$ the interval $[c,0]$ is invariant and $f_c$ is
decreasing on it. For $0\le c\le c_+$ the image $[c,b]$ lies
in the increasing branch. In the first case the only possible
successive inverse choices in \eqref{eq:preimage}, except at
the very last step, are the positive ones. Indeed $(-c)^\alpha
\ge -c$, so starting with $y_i\ge0$ a negative choice gives
$y_{i+1}\le c$. Both choices at the last step are possible.
Thus $L_n=2n$ for $-1\le c<0$. For $0\le c\le c_+$ we have
$L_n=2$, since the first image is in the increasing branch.
So in either case the entropy is zero. We have already
seen that $K_c$ is empty for $c>c_+$.

For $c<-a_*$ the two inverse branches on $[-b,b]$ have images
in $[-b,b]$ separated by a gap of length $2(-b-c)^\alpha$.
Here we use the signs of $x,f_c(x),\ldots,f_c^{n-1}(x)$ for
$x\in K_c$. Every list of $n$ signs occurs, by taking successive
inverse images of $b$ in the prescribed reverse order. Two
different lists give points whose images at the first differing
time lie on opposite sides of the gap. Thus we have $2^n$
separated points at any scale smaller than the gap. Conversely,
among points with the same list, each of $f_c^j$, $0\le j<n$,
is monotone. Order the points of an $(n,\varepsilon)$-separated
set having this list. Each pair of neighbors contributes at least
$\varepsilon$ to the sum of the distances over all $n$ iterates.
At each time the distances between neighbors add up to at most
$2b$ by monotonicity. Hence there are at most
$1+2bn/\varepsilon$ points per list. The two bounds give
entropy $\log 2$.
\end{proof}

Note also that the same entropy is obtained on the invariant interval
spanned by the first two images of zero for $-a_*\le c\le0$.
For $-a_*\le c<-1$, put $d=f_c(c)$ and $I=[c,d]$. We have
$0<d\le-c$, so $I$ is invariant. On $[d,b]$ the map is
increasing. The set of points of $[c,b]$ with any given first
entry time into $I$ is an interval, possibly with one endpoint
deleted. Up to entry the iterate is monotone, since the points
stay in $[d,b]$. The same holds for the points which have not
entered by time $n$. Indeed the points avoiding
$I$ for $k$ steps form a final interval ending at $b$, by induction
using the increasing branch. The difference of two consecutive
such intervals gives the prescribed entry time.
Write $L_j(I)$ for the lap numbers on $I$ and $L_0(I)=1$.
After the first step into $[c,b]$, there are $n-1$ steps left.
On the interval of points entering $I$ after another $k$ steps,
$0\le k\le n-1$, the remaining map contributes at most
$L_{n-1-k}(I)$ laps. The points still outside $I$ contribute
at most one lap. Allowing for the two initial branches gives
\[
 L_n(I)\le L_n\le 2\left(1+\sum_{j=0}^{n-1}L_j(I)\right).
\]
These bounds give equal exponential growth rates. For instance,
if the entropy on $I$ is $h_I$, then for each $\epsilon>0$
the sum is at most $C_\epsilon n\exp(n(h_I+\epsilon))$ by
Proposition~\ref{pr:laps}. For $-1\le c\le0$ the interval $[c,f_c(c)]$
is invariant and lies in one lap, which also gives equality
of entropies.

\section{Intervals without an attracting cycle}\label{sec:density}

We will deduce density in Theorem~\ref{thm:density} from the
speed estimate in Theorem~\ref{thm:speed}. We need to know which
parameters in an interval without an attracting critical orbit
have only repelling cycles. We will also use the answer at a
periodic critical point, where we need repulsion of every other
cycle.

\subsection{The Schwarzian derivative and the critical orbit}
For a $C^3$ function $g$ with nonvanishing derivative put
\[
 N_g=\frac{g''}{g'},\qquad Sg=N_g'-\frac12 N_g^2
     =\frac{g'''}{g'}-\frac32\left(\frac{g''}{g'}\right)^2 .
\]
We recall two calculations we will use several times. Since
$N_{g\circ u}=(N_g\circ u)u'+N_u$, differentiation gives
\begin{equation}\label{eq:schwarz}
 S(g\circ u)=(Sg\circ u)(u')^2+Su .
\end{equation}
Indeed the mixed term cancels $(N_g\circ u)u''$. Moreover
if $V=|g'|^{-1/2}$, then $V'/V=-N_g/2$ and
\begin{equation}\label{eq:convexity}
                         V''=-\tfrac12 V Sg.
\end{equation}
For our map $N_{f_c}=(\ell-1)/x$, so
$Sf_c(x)=(1-\ell^2)/(2x^2)<0$ for $x\ne0$.

We use Singer's argument \cite{Singer}. For a $C^3$ interval map
with negative Schwarzian derivative, the immediate basin of an
attracting cycle contains a critical point or an endpoint of the
interval. Here the immediate basin is the union of the components
of the basin which meet the cycle. A neutral cycle attracts points
from at least one side. See \cite[Theorem~II.6.1]{dMvS}.
For $f_c$ on the whole line, escape at infinity bounds the
intervals of attraction. We use the Schwarzian derivative only
on branches which avoid zero.

\begin{lemma}[Attraction of the critical point]\label{lem:attract}
If $f_c$ has an attracting or neutral periodic orbit, the critical
orbit converges to it.
\end{lemma}
\begin{proof}
Take a point $p$ of the cycle, of least period $n$, and put
$F=f_c^{2n}$. We look for a point $x$ with $F^k(x)\to p$ and
$F'(x)=0$. Indeed the chain rule would give $f_c^j(x)=0$ for
some $0\le j<2n$. For each $0\le i<2n$ we would then have
\[
 f_c^{2nk+i}(0)=f_c^{i+j}(F^k(x))\longrightarrow f_c^{i+j}(p),
\]
which proves the assertion.

Suppose first that the cycle is attracting. A small open interval
about $p$ is mapped into itself by $F$ with $|F'|$ bounded by a
constant less than one. The union of its iterated preimages
is the basin of $p$ for $F$ and is open. Let $(l,r)$ be the
component containing $p$. It is bounded by escape at infinity.
Its image is connected, contains $p$ and lies in the basin, so
$F((l,r))\subset(l,r)$. If $F'$ vanishes in $(l,r)$ we are done.

Otherwise $F$ is strictly increasing there, since $F'(p)>0$.
By continuity its endpoints map into $[l,r]$ and neither endpoint
can map to the interior, since the basin is open. Thus both endpoints
are fixed. Since the points of the interval converge to $p$, we have
$F(x)>x$ for $l<x<p$ and $F(x)<x$ for $p<x<r$. Hence
$F'(l),F'(r)\ge1$. On $(l,r)$ we have $SF<0$ by composition, since
$Sf_c(x)=(1-\ell^2)/(2x^2)<0$ for $x\ne0$. Consequently
$D=1/\sqrt{F'}$ satisfies $D''=-D\,SF/2>0$. Its endpoint values are
at most one whereas $D(p)>1$, contradicting convexity.

If the cycle is neutral, $F'(p)=1$ and the orbit avoids zero.
The map $F$ is analytic near $p$ and $SF(p)<0$. Write
\[
 F(p+h)-(p+h)=\tfrac12 F''(p)h^2+\tfrac16 F'''(p)h^3+O(h^4).
\]
If $F''(p)\ne0$, choose $h$ of sign opposite to $F''(p)$.
If $F''(p)=0$, then $F'''(p)=SF(p)<0$ and either sign will do.
In both cases, for sufficiently small such $h\ne0$, the difference
has sign opposite to $h$ and $0<F'(p+h)<1$, by the Taylor
expansion of $F'$ as well. Thus $F(p+h)$ lies strictly between
$p+h$ and $p$. Iteration gives a monotone sequence with limit
$p$, the only nearby fixed point. Reflect the coordinate if
necessary so this is the left side.
Let $(l,p)$ be the maximal interval on this side all of whose
points converge to $p$ under $F$. The endpoint $l$ is finite by
escape. If there is a critical point of $F$ in this interval,
we conclude as before. Otherwise $F$ is increasing there and
$x<F(x)<p$ throughout, since the inequalities hold near $p$ and
there is no other fixed point in $(l,p)$. By maximality $F(l)=l$,
for if $F(l)>l$ a neighborhood of $l$ would map into $(l,p)$.
It follows that $F'(l)\ge1$. Strict convexity of $1/\sqrt{F'}$
on $(l,p)$ now contradicts $F'<1$ near $p$ on this side.
\end{proof}

\subsection{Can a neutral cycle persist?}

For a fixed period we will show that an accumulation of neutral
parameters would force an interval of them. The difficulty is
that two solutions of $(f_c^{2n})'(x)=1$ may come together.
We will separate them using a power series in one variable.
We first recall the implicit function fact we need.

\begin{lemma}[A scalar analytic implicit function]\label{lem:analytic}
Suppose $F$ is given by a convergent real power series near
$(0,0)$, with $F(0,0)=0$ and $F_x(0,0)\ne0$, where $x$ is the
second variable. The nearby solutions are the graph of a
convergent power series in the first variable.
\end{lemma}
\begin{proof}
Write $x=G(t,x)=x-F(t,x)/F_x(0,0)$. The series
$\sum b_{ij}t^ix^j$ of $G$ has $b_{00}=b_{01}=0$. We explain
why successive substitution starting with zero converges even
as a series. Choose $r>0$ small and then $s>0$ small so that
\[
 \sum_{i,j\ge0,\,j\ge1} j|b_{ij}|s^ir^{j-1}<1/2,\qquad
 \sum_i |b_{i0}|s^i<r/2.
\]
This is possible by absolute convergence on smaller rectangles,
first at $s=0$ and then by continuity. For series in $t$ use the
norm $\|\sum a_it^i\|_s=\sum |a_i|s^i$. It is submultiplicative
by the product formula. The space of finite norm is complete,
since multiplying the coefficients by $s^i$ identifies it with
the absolutely summable sequences. On the ball of radius $r$,
$\|u^j-v^j\|_s\le j r^{j-1}\|u-v\|_s$ by factorization. Thus
$G(t,\cdot)$ maps this ball to itself and contracts distances
by at least a factor of two. Consecutive differences have summable
norms, so the limit solves the equation. The same bounds on numbers
for $|t|\le s$ give uniqueness in $|x|\le r$.
\end{proof}

\begin{lemma}[Local finiteness at fixed period]\label{lem:neutral}
For each $n\ge1$ the parameters with a neutral cycle of period $n$
form a locally finite set in $\mathbb R$. In particular the set of
parameters with a neutral cycle is countable.
\end{lemma}
\begin{proof}
We treat both signs of the multiplier at once. Let $\mathcal N_n$
be the projection to the parameter line of the solutions of
\begin{equation}\label{eq:multiple}
 F(c,x)=0,\qquad F_x(c,x)=0,\qquad
 F(c,x)=f_c^{2n}(x)-x.
\end{equation}
A neutral point of period $n$ has multiplier $1$ or $-1$, so
the derivative of the iterate of order $2n$ there is one.
Thus $\mathcal N_n$ contains every parameter in the assertion.
It may contain parameters with a different least period.
On any compact parameter interval, all periodic points are
uniformly bounded.
Indeed we can choose $R$ so that $|x|^\ell+c>|x|+1$ for
$|x|>R$ throughout that interval. Hence $\mathcal N_n$ is closed
by continuity of $F$ and $F_x$.

At a solution $(c_0,x_0)$ the derivative of the iterate is one,
so the orbit avoids zero. In a neighborhood of the pair the signs of
all the inputs are fixed and $F$ is real analytic in $(c,x)$.
The zero of $F(c_0,\cdot)$ at $x_0$ has order two or three.
Indeed, if $F_{xx}(c_0,x_0)=0$, then
\[
 F_{xxx}(c_0,x_0)=S(f_{c_0}^{2n})(x_0)<0
\]
by the composition formula and $(f_{c_0}^{2n})'(x_0)=1$.

Suppose distinct parameters of $\mathcal N_n$ tend to $c_0$.
By the uniform bound we can take a subsequence for which the
corresponding points converge to some $x_0$ satisfying
\eqref{eq:multiple}. We will show that $c_0$ is then an interior
point of $\mathcal N_n$. We use the fact that an analytic function
of one real variable with zeros accumulating at an interior point
vanishes in a neighborhood of that point. Indeed a first nonzero
coefficient in its Taylor series would give an isolated zero or a
nonzero value.

If $F_{xx}\ne0$ at the limit, Lemma~\ref{lem:analytic} applied
to $F_x$ gives the analytic solution $x=r(c)$ of $F_x=0$ near
the limit. Hence $F(c,r(c))$ vanishes throughout a neighborhood.

Suppose $F_{xx}=0$ at the limit. Since $F_{xxx}<0$,
we can solve $F_{xx}=0$, writing the solution as $r(c)$. Expanding in $u$ gives
\[
 \begin{gathered}
 F_x(c,r(c)+u)=A(c)-u^2 B(c,u),\\
 A(c_0)=0,\qquad B(c_0,0)=-F_{xxx}(c_0,x_0)/2>0 .
 \end{gathered}
\]
Here $A(c)=F_x(c,r(c))$. The coefficient of $u$ vanishes
since $F_{xx}(c,r(c))=0$. Thus we can divide
$A(c)-F_x(c,r(c)+u)$ by $u^2$ to obtain the analytic function
$B(c,u)$. Near $(c_0,0)$ it is positive and
$u\mapsto u\sqrt{B(c,u)}$ has positive derivative.
There is no solution of $F_x=0$ here when $A(c)<0$.
For $A(c)\ge0$ the equation becomes
\[
                   u\sqrt{B(c,u)}=\pm\sqrt{A(c)}.
\]
If $A$ vanishes identically we again have $x=r(c)$ and argue
as above.

Otherwise, passing to a subsequence on one side of $c_0$, write
$c=c_0+\epsilon v$, $\epsilon\in\{-1,1\}$, with $v>0$ on that
subsequence. Since $A$ is nonnegative there we can write
\[
 A(c_0+\epsilon v)=v^k D(v),\qquad k\ge1,\quad D(0)>0
\]
with $D$ analytic. We claim that $k$ is even. If it were odd, put
$v=t^2$ and solve
\[
 u(t)\sqrt{B(c_0+\epsilon t^2,u(t))}=t^k\sqrt{D(t^2)}
\]
by Lemma~\ref{lem:analytic}, since the derivative of the left
side in $u$ at the origin is $\sqrt{B(c_0,0)}>0$. Both square
roots are analytic near the positive values of their arguments.
For each $v$ of the subsequence the two choices $t=\pm\sqrt v$
give the two signs of $\sqrt{A(c)}$, since $k$ is odd. One of
them therefore gives the prescribed zero of $F$. The analytic
function $F(c_0+\epsilon t^2,r(c_0+\epsilon t^2)+u(t))$ vanishes
on a sequence tending to zero and hence for all small $t$.
For any such $t\ne0$, taking $t$ and $-t$ now gives two distinct
zeros of $F$ at the same parameter. Between them
$|u\sqrt{B(c,u)}|<\sqrt{A(c)}$ by strict monotonicity. Thus
$F_x>0$ there, which is impossible.

For even $k$ the two equations $u\sqrt{B(c,u)}=\pm v^{k/2}\sqrt{D(v)}$
give analytic solutions on \emph{both} sides of $v=0$. One of them
gives $F=0$ on a subsequence, hence on a neighborhood. This
proves the claim about $\mathcal N_n$ in all cases.

We have proved that every accumulation point of $\mathcal N_n$
is an interior point. The interior is therefore also closed.
It cannot be all of $\mathbb R$, since $c>c_+$ gives no periodic
point. By connectedness it is empty, and $\mathcal N_n$ has no
finite accumulation point. This proves local finiteness. Each
$\mathcal N_n$ is countable by exhaustion by compact intervals.
\end{proof}

\subsection{Density}
\begin{proof}[Proof of the density and openness assertions of Theorem~\ref{thm:density}]
Suppose that an open interval $J\subset(-a_*,-1)$ contains no
hyperbolic parameter. Then $0$ is never periodic for $T_c$ on $J$,
since such a cycle would have multiplier zero. By
Lemma~\ref{lem:attract} no cycle is attracting. Thus every
cycle is repelling except possibly at the countably many
parameters of Lemma~\ref{lem:neutral}.

Choose $c_0<c_1$ in $J$ so that every cycle at $c_0$ is repelling.
By Theorem~\ref{thm:speed} choose a pair $(s_0,d)$ satisfying
\eqref{eq:pre} at $c_0$ with
\[
 s_0^\eta<\frac{\eta}{2a_*^\ell}(c_1-c_0).
\]
We claim that the branch $s(c)$ defined by \eqref{eq:back}
with these fixed signs continues throughout $[c_0,c_1]$.
Continue to the right as long as the strict inequalities in
\eqref{eq:pre} hold. At the supremum of this interval in
$[c_0,c_1]$ all the $z_i(c)$ have limits, by backward induction
in \eqref{eq:back} and continuity of $u^\alpha$ on $[0,\infty)$.
Write $s,z_i,T,M$ for the corresponding values there. We still
have $T(z_i)=z_{i+1}$ and $z_d=0$. If $z_i=0$ for some $i<d$,
then $T^{d-i}(0)=0$.
If $s=M$, then $T^{d+1}(0)=0$. If $z_i=s$ for $0<i<d$,
the orbit of $s$ is periodic and contains $0$. Each possibility
contradicts the choice of $J$. Thus \eqref{eq:pre} persists
and \eqref{eq:back} continues the branch analytically.

At every parameter $c$ of this interval with only repelling
cycles, apply Theorem~\ref{thm:speed} to $(s(c),d)$ at $c$.
By uniqueness the local continuation is the same branch.
Thus \eqref{eq:speed} holds on a dense subset and hence
everywhere by continuity. Integration gives
\[
 0<s(c_1)^\eta\le s_0^\eta-\frac{\eta}{2a_*^\ell}(c_1-c_0)<0.
\]
This proves density in $(-a_*,-1)$.

For $-1<c<0$ the map is strictly decreasing on the invariant interval
$[c,0]$. The even iterates of $0$ decrease to a fixed point of $f_c^2$.
Indeed $f_c^2$ is strictly increasing there and $f_c^2(0)<0$.
The iterates are distinct, so the multiplier of $f_c^2$ at the
limit is at most one. A derivative greater than one would increase
the distance to the limit near that point. Outside the countable
set of neutral parameters the limit thus belongs to an attracting
cycle. At $-1$ and $0$ the critical point is periodic. For
$0<c<c_+$ the iterates of $0$ increase to the smaller positive
fixed point, which lies below $\ell^{-1/(\ell-1)}$ and has derivative less than
one. This proves density on the closed parameter interval.

The parameters with escaping critical orbit form the open
set $\mathbb R\setminus[-a_*,c_+]$ by Section~\ref{sec:entropy}.

Finally a point of an attracting cycle has a closed interval
neighborhood on which the period iterate is a strict contraction
into the interior of the interval. This property
and entry of the critical orbit into the neighborhood in a fixed
finite time persist under small changes of $c$, since the family
depends continuously on $c$ in $C^1$ on compact intervals.
For each nearby parameter the contraction has an attracting
fixed point in that interval. Its orbit under the original map
therefore attracts the critical orbit. This proves openness.
\end{proof}

\section{Expansion away from the critical point}\label{sec:small}

We prove uniform expansion along finite orbit segments which stay
in a compact set away from the critical point and the nonrepelling
cycles. This gives the expansion in Theorem~\ref{thm:density} and
allows us to sum inverse derivatives even when a first return time
is infinite.

For a $C^2$ interval map, Ma\~n\'e's theorem \cite{Mane}
gives uniform expansion on a compact forward invariant set which
contains no critical point and whose periodic points are all
repelling. For maps with negative Schwarzian derivative this
conclusion goes back to Misiurewicz \cite{Mis}. See also
\cite[Theorems~III.3.2 and~III.5.1]{dMvS}. We give the argument
in the latter setting with smoothness assumed only on an open
set containing the inputs of the orbit segment. This allows us
to treat $1<\ell<2$, when $f_c$ is not $C^2$ at zero.

Let $f\colon\mathbb R\to\mathbb R$ be continuous and $U$ open.
Assume that $f$ is $C^2$ on $U$, that $f'$ never vanishes there,
and that every periodic orbit entirely contained in $U$ is repelling.
Thus if $f^p(x)=x$, $p\ge1$, and $f^j(x)\in U$ for $0\le j<p$,
then $|(f^p)'(x)|>1$, also when $p$ is a multiple of the least period.

\begin{lemma}[Lengths of intervals]\label{le:small}
Let $L$ be a compact subset of $U$. Given $\tau>0$, there is an
integer $N\ge1$ such that every closed interval $J$ with
$f^i(J)\subset L$ for $0\le i<N$ has length less than $\tau$.
\end{lemma}
\begin{proof}
We first rule out a nondegenerate closed interval $J$ which
stays in $L$ for all forward times. We need some room to enlarge
an image of $J$ without leaving $U$, so we take a compact set
$B$ with
$L\subset\operatorname{int} B\subset B\subset U$. Choose $\rho>0$
so that every point at distance at most $\rho$ from $L$ belongs
to $B$. Consider the compact forward invariant set
\[
 Y=\bigcap_{j\ge0} f^{-j}(B).
\]
For $i\ge0$ let $C_i$ be the connected component of $Y$ containing
$f^i(J)$. These components are nondegenerate compact intervals,
since the derivative never vanishes along the iterates of $J$.
By connectedness $f(C_i)\subset C_{i+1}$.

If $C_i=C_{i+p}$ for some $p\ge1$, then $f^p$ maps $C_i$ into
itself and is strictly monotone there. Hence $F=f^{2p}$ is an
increasing self-map of $C_i$. Each of its fixed points has
derivative greater than one. In particular $F$ cannot fix the
whole interval. Choose a point that is not fixed. Its iterates
increase strictly or decrease strictly to a fixed point $z$.
But $F'(z)>1$ implies $|F(y)-z|>|y-z|$ for $y\ne z$ sufficiently
close to $z$, a contradiction.

The intervals $C_i$ are therefore pairwise disjoint. Since $B$
is bounded, $\sum_{i\ge0}|C_i|<\infty$. We will use a short tail
of this series to enlarge a component, contradicting its maximality.
Put
\[
 D=\max_{x\in B}|f''(x)/f'(x)|,\qquad
 S_n=\sum_{i\ge n}|C_i|.
\]
Fix $n$ so large that $4S_n<\rho$ and $\exp(4DS_n)<2$.
Let $W$ be the interval with the same midpoint as $C_n$ and twice
its length. We claim that for every $k\ge0$,
\begin{equation}\label{eq:enlarge}
 f^k(W)\subset B,\qquad |f^k(W)|\le4|C_{n+k}|.
\end{equation}
The length bound implies containment, since $f^k(W)$ contains
$f^{n+k}(J)\subset L$ and has length less than $\rho$. At $k=0$
the length bound holds by construction.

Suppose the claim holds through time $k-1$. For $x,y\in W$,
the chain rule and the derivative bound for $\log|f'|$ give
\[
 \left|\log\frac{|(f^k)'(x)|}{|(f^k)'(y)|}\right|
 \le D\sum_{i=0}^{k-1}|f^i(W)|\le4DS_n.
\]
All earlier image intervals lie in $B$, so $f^k$ is strictly
monotone on $W$. By the mean value theorem on $W$ and $C_n$,
\[
 \frac{|f^k(W)|}{|f^k(C_n)|}
 \le \exp(4DS_n)\frac{|W|}{|C_n|}<4 .
\]
Since $f^k(C_n)\subset C_{n+k}$, this proves \eqref{eq:enlarge}.
It follows that $W\subset Y$, which contradicts the definition
of $C_n$ as a component of $Y$.

Finally, if the conclusion for finite times failed, there would
be intervals $[u_j,v_j]$ of lengths at least $\tau$ staying in $L$
for their first $j$ positions. By compactness take a subsequence
with $u_j\to u$ and $v_j\to v$. We have $v-u\ge\tau$. Every
point of $(u,v)$ belongs to all sufficiently late intervals and
thus stays in $L$ forever. Taking a nondegenerate closed subinterval
of $(u,v)$ contradicts the first part of the proof.
\end{proof}

\subsection{A lower bound on the derivative}
The following proof uses the convexity argument for maps with
negative Schwarzian derivative in de Melo and van Strien
\cite[proof of Theorem~III.3.3]{dMvS}. We keep the assumptions of
this section and suppose in addition that $f$ is $C^3$ on $U$
and $Sf<0$ there.

\begin{proposition}[Expansion on finite orbit segments]\label{pr:expansion}
For every compact set $K\subset U$ there are $A>0$ and $\lambda>1$
such that for $n\ge1$,
\begin{equation}\label{eq:expansion}
 |(f^n)'(x)|\ge A\lambda^n
 \quad\text{whenever}\quad f^i(x)\in K\quad(0\le i<n).
\end{equation}
No condition is imposed on $f^n(x)$.
\end{proposition}
\begin{proof}
We will find $m$ such that $|(f^m)'(x)|>2$ if the first $m$
inputs lie in $K$. Otherwise convexity gives an interval on
one side of $x$ where $|(f^m)'|\le2$. We will estimate the
length of its image in two ways.

For nonempty $K$ choose $r>0$ so that its closed $r$-neighborhood
$L$ lies in $U$. Put $b=\min\{1,\min_{y\in L}|f'(y)|\}>0$.
Apply Lemma~\ref{le:small} with $\tau=r$ to get $N$, then with
$\tau=rb^N/2$ to get $m$, increasing $m$ if necessary so that
$m\ge N$.

Suppose $f^i(x)\in K$ for $0\le i<m$ and $|(f^m)'(x)|\le2$.
Let $I$ be the component of $\bigcap_{i=0}^{m-1} f^{-i}(L)$
containing $x$.
It contains $x$ in its interior since all $m$ inputs lie in
$\operatorname{int} L$. The function $V=|(f^m)'|^{-1/2}$ is
convex on $I$. Indeed, by \eqref{eq:schwarz} and \eqref{eq:convexity},
\[
 S(f^m)=\sum_{i=0}^{m-1}(Sf\circ f^i)((f^i)')^2<0,
 \qquad V''=-\tfrac12 V S(f^m)>0 .
\]
If $V'(x)\ge0$ take the part of $I$ from $x$ to the right endpoint.
Otherwise take the part from the left endpoint to $x$. Denote
this interval by $J$ and its endpoint other than $x$ by $y$.
The tangent at $x$ gives $V\ge V(x)$ on $J$, so that
$|(f^m)'|\le |(f^m)'(x)|\le2$ there. All $m$ input intervals
of $I$ lie in $L$. Thus $|J|\le|I|<rb^N/2$ by our choice of $m$,
and the mean value theorem gives
\[
 |f^m(J)|\le 2|J|<rb^N .
\]

For some $0\le k<m$ we have $f^k(y)\in\partial L$, since otherwise
continuity would let us extend $I$ past $y$. As $f^k(x)\in K$,
this gives $|f^k(J)|\ge r$. If $m-k\ge N$, the first $N$ inputs
from the interval $f^k(J)$ lie in $L$, contrary to the choice of
$N$. Thus $m-k<N$. Each remaining step
multiplies lengths by a factor at least $b$. Thus
\[
 |f^m(J)|\ge b^{m-k}|f^k(J)|\ge b^N r ,
\]
a contradiction.

Write $n=jm+i$ with $0\le i<m$. Applying the claim to each full
block gives $|(f^n)'(x)|\ge 2^j b^i$. Taking $\lambda=2^{1/m}$
and $A=(b/\lambda)^{m-1}$ proves \eqref{eq:expansion}.
\end{proof}

\begin{proof}[Proof of the expansion assertion of Theorem~\ref{thm:density}]
If $0$ is attracted to a cycle $\mathcal O$, its basin
$\mathcal B$ is open, being a union of preimages of an
attracting neighborhood. Put
\[
 U=\mathbb R\setminus(\{0\}\cup\mathcal O),\qquad
 K=K_c\setminus\mathcal B.
\]
If $0$ escapes put $U=\mathbb R\setminus\{0\}$ and $K=K_c$.
In both cases $K\subset U$ is compact and forward invariant.
Indeed, if $f_c(x)$ belongs to an attracting basin then so does
$x$. A nonrepelling cycle in $U$ would attract the critical
orbit by Lemma~\ref{lem:attract}. This is impossible, since
the critical orbit either escapes or converges to the cycle
$\mathcal O$ removed from $U$. As $Sf_c<0$ on $U$, we can
apply Proposition~\ref{pr:expansion} to all $x\in K$ and $n\ge1$.
\end{proof}

\clearpage
\part{Sums of inverse derivatives}\label{part:sums}

\section{How a spatial derivative enters the problem}\label{sec:calculus}

In this section we formulate the inequality for first returns
which gives both Theorem~\ref{thm:transversal} and
Theorem~\ref{thm:speed}. We derive the formula for the coefficients
which occur on differentiating the sum. This will specify exactly
which inverse branches have to be studied.

Throughout this part fix $1<a<a_*$ and use \eqref{eq:coordinates}.
We work with $T(z)=|z-a|^\ell$ on the real line. The interval
$[0,M]$ is invariant, but a local inverse may take values
outside it. The minimum of a cycle is the smallest of its
points in this coordinate. We make just one dynamical assumption,
\begin{equation}\label{eq:repel}
 \text{every cycle of $T$ with positive minimum is repelling.}
\end{equation}
This holds if all cycles are repelling. It also holds if $0$ is
periodic. Indeed a cycle containing $0$ contains its only preimage
$a$ and is attracting. By Lemma~\ref{lem:attract} applied in
the original coordinate there can be no other nonrepelling cycle.
We can therefore work under \eqref{eq:repel} in both applications.

\subsection{The first return sum}

Let $z_i=T^i(z_0)$. By the segment from $z_i$ to $z_j$ we
mean the ordered list $z_i,\ldots,z_j$ of length $j-i$ in
iterations. Its intermediate points have indices $i<h<j$.
If $z_{i+1},\ldots,z_j>0$, none of the inputs
$z_i,\ldots,z_{j-1}$ equals $a$. We can therefore follow this
segment backwards by local inverses. Write
\begin{equation}\label{eq:P}
 P_{ij}=\frac{1}{(T^{j-i})'(z_i)}
 =\prod_{h=i+1}^j\big(\operatorname{sgn}(z_{h-1}-a)\,\alpha z_h^{-\delta}\big),
 \qquad P_{ii}=1.
\end{equation}
Indeed each factor is the derivative at $z_h$ of the chosen
inverse $v\mapsto a\pm v^\alpha$. Thus $P_{ij}$ is a signed
derivative. For $i<j$ put
\[
 C_{ij}(t)=\sum_{h=i}^{j-1} t^{h-i} P_{ih},\qquad 0\le t\le1 .
\]
The sum stops at $j-1$. It requires $z_h>0$ only for $i<h<j$
and still makes sense when $z_j=0$. We often suppress the
dependence of $P_{ij}$ and $C_{ij}(t)$ on the initial point.

For $z_0=s\in(0,M]$ let
\[
 d(s)=\min\{j\ge1:T^j(s)\le s\},
\]
with $d(s)=\infty$ if the set is empty. This is the first
return time to $[0,s]$. At a finite return write $d=d(s)$
and $y=T^d(s)$. We call the return \emph{strict} if $y<s$.
If $y=s$, the point $s$ is the minimum of a cycle of least
period $d$. We call $C_{0d}(t)$ the first return sum.

In addition to this sum we will need the product $P_{ij}z_j$.
There is a difficulty at the last step if $z_j=0$. For
$z_j>0$, multiplying the last factor in \eqref{eq:P} by $z_j$
gives $\alpha\operatorname{sgn}(z_{j-1}-a)z_j^\alpha
=\alpha(z_{j-1}-a)$. Thus whenever $i<j$ and $z_h>0$ for
$i<h<j$ we use the convention
\begin{equation}\label{eq:Py}
             P_{ij}z_j:=\alpha P_{i,j-1}(z_{j-1}-a).
\end{equation}
The right side is defined and vanishes when $z_j=0$. In that
case the entire expression $P_{ij}z_j$ denotes the right side
of \eqref{eq:Py}. We assign no value to $P_{ij}$ alone.

\begin{theorem}[A lower bound independent of the return time]\label{th:first}
Assume \eqref{eq:repel}. If $0<s\le M$ and $d=d(s)<\infty$, then
\begin{equation}\label{eq:lower}
 0<s-t^d P_{0d}y\le 2a_*^\ell s^\eta C_{0d}(t)
 \quad(0\le t\le1),\qquad \eta=\tfrac12\min\{\alpha,\delta\}.
\end{equation}
\end{theorem}

For the branch in Theorem~\ref{thm:speed}, take $T=T_{c_0}$,
$s=s_0$ and $t=1$. Since $y=0$, \eqref{eq:velocitysum} and
\eqref{eq:lower} give $-s'(c_0)\ge s_0^{1-\eta}/(2a_*^\ell)$.
For every finite first return, \eqref{eq:lower} gives $C_{0d}(t)>0$.
To use the latter assertion at a periodic critical point we must
still pass from $s>0$ to $s=0$. A priori the lower bound may
tend to zero. We will see why the finite sum is nonincreasing
in $s$ near zero.

\subsection{The inverse of a segment}

We need to estimate how the inverse derivative varies along
the segment. For $i<j$ and $z_{i+1},\ldots,z_j>0$ put
\begin{equation}\label{eq:K}
 K_{ij}=\sum_{h=i+1}^{j}\frac{P_{hj}}{z_h},\qquad H_{ij}=z_j K_{ij}.
\end{equation}
Let $g$ denote the local inverse of $T^{j-i}$ taking $y=z_j$ to
$z_i$. We distinguish two differentiations. First keep the signs
of the inverse steps fixed and vary the terminal point $y$.
Each $z_h$ is then a function of $y$, with $dz_h/dy=P_{hj}$.
In particular $K_{ij}$ is the sum of $d\log z_h/dy$ over
$i<h\le j$, and $H_{ij}$ is the same sum with respect to
$\log y$. By \eqref{eq:P},
\[
 \log |g'(y)|=(j-i)\log\alpha-\delta\sum_{h=i+1}^j\log z_h .
\]
Next vary the initial point $z_i$ and follow it forwards. Now
$y=T^{j-i}(z_i)$ and $dy/dz_i=1/P_{ij}$. Differentiating the
last display in $y$ and then using the chain rule gives
\begin{align}
 g'(y)&=P_{ij},\qquad
 -\frac{g''(y)}{g'(y)}=\delta K_{ij},\label{eq:curv}\\
 \frac{dP_{ij}}{dz_i}&=g''(y)\frac{dy}{dz_i}=-\delta K_{ij},\qquad
 \frac{d(P_{ij}z_j)}{dz_i}=1-\delta H_{ij}.\label{eq:diff}
\end{align}
The formula for $d(P_{ij}z_j)/dz_i$ also holds at $z_j=0$
if we set $H_{ij}=1$ there. Indeed $z_{j-1}=a$ at this point,
so differentiation of \eqref{eq:Py} gives
\[
 \left.\frac{d(P_{ij}z_j)}{dz_i}\right|_{z_{j-1}=a}
 =\alpha P_{i,j-1}(T^{j-i-1})'(z_i)=\alpha=1-\delta .
\]
The derivative of $P_{i,j-1}$ contributes zero because its
factor $z_{j-1}-a$ vanishes. This choice of $H_{ij}$ also gives
continuity. In fact
\[
 H_{ij}=1+\sum_{h=i+1}^{j-1}\frac{P_{hj}z_j}{z_h}\longrightarrow1
\]
as we approach such a segment, by \eqref{eq:Py} and positivity
of the intermediate points at the limit.

If $i<k<j$, splitting \eqref{eq:P} and \eqref{eq:K} at $z_k$
gives
\begin{equation}\label{eq:split}
 P_{ij}=P_{ik}P_{kj},\qquad
 H_{ij}=H_{kj}+\frac{P_{kj}z_j}{z_k}H_{ik}.
\end{equation}
Only the second identity is used when $z_j=0$.

\begin{theorem}[Sign on an inverse branch]\label{th:sign}
Assume \eqref{eq:repel}. Let $m\ge1$, $z_i=T^i(z_0)$ and
\begin{equation}\label{eq:goal}
  0\le z_0\le y=z_m,\qquad y>0,\qquad z_i>y\quad(0<i<m).
\end{equation}
Let $g$ be the local inverse of $T^m$ with $g(y)=z_0$. Then
\[
 K_{0m}>0,\qquad
 \frac{d}{dy}\log|g'(y)|<0,\qquad (T^m)''(z_0)>0 .
\]
\end{theorem}

These three conclusions are equivalent. The first equivalence is
\eqref{eq:curv}, and differentiating $T^m\circ g=\mathrm{id}$
twice gives
\[
       -\frac{g''(y)}{g'(y)}
       =\frac{(T^m)''(z_0)}{((T^m)'(z_0))^2}.
\]
Thus the question is also one about convexity of an iterate
at a specified point. We will need a slightly stronger statement
when an inverse is continued past the point where its value is
zero. Here it is useful to keep a second orbit segment.

\begin{proposition}[Continuation using a second segment]\label{pr:witness}
Assume \eqref{eq:repel}. Let $m\ge1$ and $z_i=T^i(z_0)$.
Suppose $z_0\le y=z_m$, $y>0$ and $z_i>y$ for $0<i<m$,
allowing $z_0<0$. Suppose there is
a second segment $w_i=T^i(w_0)$ such that
\begin{equation}\label{eq:witness}
 \begin{gathered}
 0\le w_0\le y,\qquad w_m\le y,\qquad w_i>y\quad(0<i<m),\\
 \operatorname{sgn}(w_i-a)=\operatorname{sgn}(z_i-a)
                    \qquad(0\le i,\ i+1<m).
 \end{gathered}
\end{equation}
Then $H_{0m}>0$.
\end{proposition}

We call the second segment a \emph{witness}. It starts in
$[0,y]$ and returns to that interval after $m$ steps.
It follows the same choices of sides of $a$ for the first
$m-1$ steps. The last signs may differ, and $w_m$ may be zero.
When $z_0\ge0$ the segment itself is a witness. Since
$H_{0m}=yK_{0m}$, Proposition~\ref{pr:witness} implies
Theorem~\ref{th:sign}. We prove the proposition in
Parts~\ref{part:sign}--\ref{part:last} using only \eqref{eq:repel} and the calculus
of inverse branches above.

\subsection{Differentiation of the sum}

We want to differentiate $C_{0d}(t)$ using only logarithmic
derivatives covered by \eqref{eq:goal}. To see the difficulty,
consider a return with
\[
 z_4\le z_0<z_2<z_3<z_1 .
\]
The derivative involves $K_{03}$, to which \eqref{eq:goal}
does not apply since $z_2<z_3$. Splitting at $z_2$ gives
$K_{03}=K_{23}+P_{23}K_{02}$. Consequently
\begin{align*}
 -\frac1\delta\frac{d}{dz_0}C_{04}(t)
 &=tK_{01}+t^2K_{02}+t^3K_{03}\\
 &=tK_{01}+t^2K_{02}(1+tP_{23})+t^3K_{23}.
\end{align*}
Now all three logarithmic derivatives satisfy \eqref{eq:goal}.
The new factor $1+tP_{23}=C_{24}(t)$ is the sum up to the
first return to $[0,z_2]$ starting at $z_2>z_0$. This is the
reason for proving positivity in decreasing order of the
initial point. The same calculation works for any return time.

\begin{proposition}[Decomposition at the minimum]\label{lem:rising}
Let $n\ge1$, $z_0=s>0$ and $z_i>s$ for $0<i<n$.
For $1\le i<n$ look to the left of $i$ for the last point
strictly below $z_i$, and to the right for the first point
at or below $z_i$. Stop the search on the right at $n$.
More precisely, let
\[
 \begin{aligned}
 l(i)&=\max\{j:0\le j<i,\ z_j<z_i\},\\
 p(i)&=\min\big(\{j:i<j<n,\ z_j\le z_i\}\cup\{n\}\big).
 \end{aligned}
\]
The set defining $l(i)$ contains $0$. The different conventions
for equality on the two sides allow for repeated values.
Then, keeping $n$ and $t$ fixed and varying $s$ with $z_j=T^j(s)$,
\begin{equation}\label{eq:record}
 -\frac1\delta\frac{d}{ds}C_{0n}(t)
 =\sum_{i=1}^{n-1} t^i K_{l(i),i}\,C_{i,p(i)}(t).
\end{equation}
When $n=d(s)$, $p(i)-i$ is exactly the first return time from
$z_i$ to $[0,z_i]$.
\end{proposition}

\begin{proof}
By \eqref{eq:diff} we have
\[
 -\frac1\delta\frac{d}{ds}C_{0n}(t)
 =\sum_{j=1}^{n-1}t^j K_{0j}
 =\sum_{1\le h\le j<n}t^j\frac{P_{hj}}{z_h}.
\]
For each pair $(h,j)$ choose the \emph{last} position $i$ of the
minimum among $z_h,\ldots,z_j$. Thus
\[
 l(i)<h\le i\le j<p(i).
\]
Conversely these inequalities specify exactly the pairs assigned
to $i$. Indeed they allow an earlier occurrence of the minimum
and exclude a later one. Use $P_{hj}=P_{hi}P_{ij}$ to write the
sum over this rectangle of pairs as
\[
 t^i\left(\sum_{h=l(i)+1}^{i}\frac{P_{hi}}{z_h}\right)
    \left(\sum_{j=i}^{p(i)-1} t^{j-i}P_{ij}\right).
\]
This proves \eqref{eq:record}. At a finite return $z_n\le s<z_i$,
so that the last assertion holds even when $p(i)=n$.
\end{proof}

For a finite first return the intermediate points are distinct.
Indeed $z_i=z_j$ with $0<i<j<d$ gives
$z_{d-j+i}=z_d\le s$, a contradiction. Thus each segment from
$z_{l(i)}$ to $z_i$ satisfies \eqref{eq:goal}, and
$K_{l(i),i}>0$ by Theorem~\ref{th:sign}. Thus the coefficients
of the later return sums in \eqref{eq:record} are nonnegative.
The restriction to \emph{first} returns is important here. For
a general $n$ the identity still holds, but an earlier occurrence
of the minimum could prevent this application of the sign theorem.

\section{Expansion and the smallest intermediate point}\label{sec:scale}

Here we prove the first inequality of \eqref{eq:lower} and a
quantitative form of the sign estimate. The latter answers a
question that arises in proving the second inequality. What can
we say about the orbit if $H_{0m}$ is positive but very small?

\subsection{Expansion in logarithmic coordinates}

\begin{proposition}[Expansion at the first return]\label{lem:expansion}
Under \eqref{eq:repel}, at a finite first return $|P_{0d}y|<s$.
More generally, if $i<j$, $0<z_j\le z_i$ and $z_h>z_j$ for
$i<h<j$, then $|P_{ij}|z_j<z_i$, also when $z_i>M$.
\end{proposition}
\begin{proof}
We will regard $s-|P_{0d}y|$ as a function of $s$ for each
fixed length $d$. We first check its sign at the endpoints of
the intervals of strict return, then exclude an interior minimum.

At $y=s$ the claim follows from repulsion, and at $y=0$ from
\eqref{eq:Py}. Put $P=P_{0d}$ for $y>0$ and $H=H_{0d}$. With
$d$ fixed, take a connected component of
\[
 \{s\in(0,M):0<T^d(s)<s,\ T^i(s)>s\ (0<i<d)\}.
\]
If its closure contains zero then
$T^d(0)=0$. In this case $s-|P|y$ tends to zero by
\eqref{eq:Py} when $d$ is the least period. In fact $d$ has
to be the least period $n$. Otherwise $d>n$ and
$T^n(s)=o(s)$, since the orbit contains $a$, contrary to the
first return condition near zero.
At a positive boundary point we have $z_i\ge s$ for $0<i<d$.
If $z_i=s$ for any such $i$, then $y=z_{d-i}\ge s$, hence
$y=s$. Whenever $y=s$, even if the orbit makes several turns,
$|P|<1$ by \eqref{eq:repel}. When $y=0$ at a positive endpoint, the limit
of $s-|P|y$ is $s$ by \eqref{eq:Py}. The endpoint $M$ can occur only
for $d=1$, when $M-|P|y=M-\alpha(M-a)>0$. Thus $s-|P|y$
is nonnegative at both endpoints, and strictly positive at
each positive endpoint.

On the component, $y=T^d(s)$ has nonzero derivative and inverse
$g$ with $g'(y)=P$. Each inverse step $v\mapsto a\pm v^\alpha$
has Schwarzian derivative $(1-\alpha^2)/(2v^2)>0$, so $Sg>0$
by \eqref{eq:schwarz}. Differentiating $H=-yg''/(\delta g')$ gives
\[
 y\frac{dH}{dy}
 =H-\frac{y^2}{\delta}\left(Sg+\frac12(g''/g')^2\right)
 <H-\frac{\delta}{2}H^2 .
\]
By \eqref{eq:diff} the derivative of $s-|P|y$ is $\delta H$
when $P>0$ and $2-\delta H$ when $P<0$. At either stationary
value, $H=0$ or $H=2/\delta$, we have $dH/dy<0$. Since
$dy/ds=1/P$, in both cases
\[
             \frac{d^2}{ds^2}(s-|P|y)=\frac{\delta}{|P|}\frac{dH}{dy}<0
\]
at a stationary point. Thus an interior minimum is impossible
and $s-|P|y>0$ throughout the component.

For the general assertion consider the ratios
$|P_{hk}|z_k/z_h$. By \eqref{eq:split} the ratios for two
consecutive segments multiply to the ratio for their union.
As long as $z_h>M$, take one step at a time, using
\[
 \frac{T(z_h)}{z_hT'(z_h)}=\alpha\frac{z_h-a}{z_h}<1 .
\]
Once in $[0,M]$, start at the current index $h<j$ and take
the first $k>h$ with $z_k\le z_h$. Such a $k$ exists with
$k\le j$ since $z_j\le z_h$. Each resulting segment is a first
return, so its ratio is less than one. The indices increase
strictly until we reach $j$. Multiplication proves the assertion.
\end{proof}

For $y>0$ the derivative of $u\mapsto\log T^d(e^u)$ at
$u=\log s$ has modulus $s/(|P_{0d}|y)>1$. In particular, for
all finite returns
\begin{equation}\label{eq:positiveL}
              0<L_t(s):=s-t^d P_{0d}y<2s
              \qquad(0\le t\le1).
\end{equation}

This already explains the sign in Theorem~\ref{th:sign} for
length two. Indeed for $z_1>y=z_2>0$ we have
\[
 H_{02}=1+\frac{P_{12}y}{z_1}>0
 \qquad\text{since}\qquad |P_{12}|y<z_1 .
\]
At length $m$ the same argument bounds each of the $m-1$ terms
added to one in $H_{0m}$ by one in absolute value. Several of
these terms can be negative. We must understand how their
sizes are related.

\subsection{How far can we move the terminal point?}

\begin{proposition}[The smallest intermediate point]\label{lem:scale}
Let $z_0=x\in[0,M]$, $z_m=y\ge0$, and
$z_i>\max\{x,y\}$ for $0<i<m$. For $m\ge2$ put
$b=\min_{0<i<m}z_i$. Then
\begin{equation}\label{eq:scale}
 H_{0m}\ \ge\ 1-\left(\frac{y}{b}\right)^{\alpha/2}.
\end{equation}
For $m=1$ we have $H_{01}=1$.
\end{proposition}
\begin{proof}
The idea is to move the terminal point from $y$ to $\sqrt{by}$.
If $H$ is nonnegative there, the Schwarzian derivative will
give the claimed lower bound at $y$. The geometric mean occurs
because the intermediate points move more slowly in logarithmic
coordinates than the terminal point.

The case $m=1$ follows from the definition. At $y=0$ use
\eqref{eq:Py}. For $m\ge2$ and $y>0$ keep the signs
$\sigma_i=\operatorname{sgn}(z_i-a)$ for $0\le i<m$ and set
\[
 z_m(v)=v,\qquad z_i(v)=a+\sigma_i z_{i+1}(v)^\alpha
 \quad(i=m-1,\ldots,0).
\]
Thus $z_i(y)=z_i$. Put $g(v)=z_0(v)$ and write $H(v)$
for $H_{0m}$ computed on this segment. Throughout this
continuation the parameter $a$ is fixed.

We first explain how to use the sign at a larger terminal value.
On any interval $[y,r]$ of continuation with positive intermediate
points, put $G(u)=g(u^\ell)$. The first inverse step from the
terminal point is now $a\pm u$. Thus $SG\ge0$ by composition.
For $k=G''/(2G')$ we obtain
\[
 k'=k^2+SG/2\ge0,\qquad
 H(v)=1-\frac{2\alpha}{\delta}v^\alpha k(v^\alpha).
\]
The second identity follows by differentiating
$g'(v)=\alpha v^{-\delta}G'(v^\alpha)$ and using \eqref{eq:curv}.
Comparing $k(y^\alpha)$ with $k(r^\alpha)$ gives
\begin{equation}\label{eq:transfer-scale}
 H(y)\ge 1-(y/r)^\alpha+(y/r)^\alpha H(r).
\end{equation}

How far can we increase $v$ before an intermediate point meets
it? While $z_i(v)>v$ for all $0<i<m$, apply
Proposition~\ref{lem:expansion} to each segment from $z_i(v)$ to $v$.
We obtain
\[
 \left|\frac{d\log z_i(v)}{d\log v}\right|
 =\frac{v|P_{im}(v)|}{z_i(v)}<1 .
\]
Integrating from $\log y$ to $\log v$ gives
\[
 \log\frac{z_i(v)}{z_i(y)}\ge-\log\frac{v}{y},
 \qquad z_i(v)\ge z_i(y)\frac{y}{v}\ge\frac{by}{v}.
\]
In particular for $y\le v<\sqrt{by}$ all intermediate points
stay strictly above $v$. Indeed the estimate excludes a first
equality there, and the inverse steps $a\pm z^\alpha$ continue
at every finite endpoint where their arguments stay positive.
The same lower bound holds at $v=\sqrt{by}$ by continuity.

Fix $y<v<\sqrt{by}$. We show that $H(v)>0$. Notice the
use here of the two endpoints in the hypotheses of the proposition.

If $g(v)\le v$, we need a witness. When $x\le v$ we use the
original segment. If $x>v$, choose $r\in[y,v]$ with $g(r)=r$,
by continuity. The segment at $r$ is a witness, since its
intermediate points are at least $by/r>v$. In both cases
Proposition~\ref{pr:witness} gives $H(v)>0$, even if $g(v)<0$.

If $g(v)>v$, continue until $g(r)=r$ with $r>v$. We check
that we can do this. At any zero of $g(u)-u$ in $[y,v]$
the derivative is $g'(u)-1<0$, since $u$ is periodic with
positive minimum and $|g'(u)|<1$. Each zero would therefore
be a crossing from positive to negative values. As $g(v)>v$,
there can be no such zero, and $g(u)>u$ throughout $[y,v]$.
Starting at $y$ the intermediate
points exceed $g(y)=x$. While $g(u)>u$, a first equality
$z_i(u)=g(u)$, $0<i<m$, is impossible. It would imply
$u=z_{m-i}(u)\ge g(u)$. So all inverse arguments stay at least
$y$, and $u<z_{m-1}(u)\le a+u^\alpha$ bounds $u$ from above.
At the supremum of this continuation all points have limits
by the inverse recursion. Unless $g(r)=r$ there, the strict
inequalities just proved would allow us to continue further.
We obtain a segment from $r$ to itself with all intermediate
points at least $r$. It makes $j=m/n$ turns around the cycle
of $r$, where $n$ is its least period. Write $P_C,H_C$ for
$P_{0n},H_{0n}$ at this point. Each additional turn changes
the value $H$ accumulated so far to $H_C+P_CH$ by
\eqref{eq:split}. Consequently
\[
 H(r)=H_C\frac{1-P_C^j}{1-P_C}>0
\]
by \eqref{eq:split}, Theorem~\ref{th:sign} at the minimum and
$|P_C|<1$. Thus \eqref{eq:transfer-scale} applied between $v$ and $r$
gives $H(v)>0$.

Now use \eqref{eq:transfer-scale} between $y$ and $v$ and let
$v$ increase to $\sqrt{by}$. We obtain
$H(y)\ge1-(y/\sqrt{by})^\alpha$, as claimed.
\end{proof}

\section{Successive minima before the return}\label{sec:records}

We prove the finite inequality that gives the exponent $\eta$ in
Theorem~\ref{th:first}. Suppose $d=d(s)<\infty$ and $z_d<s$.
Use $l(i),p(i)$ of Proposition~\ref{lem:rising} with $n=d$.
Write
\[
     q_i=\frac{P_{i,p(i)}z_{p(i)}}{z_i}\qquad(0<i<d).
\]
Thus $q_i$ is the inverse derivative in logarithmic coordinates
for the first return from $z_i$ when $z_{p(i)}>0$. By
Proposition~\ref{lem:expansion}, $|q_i|<1$. If $z_{p(i)}=0$
we have $q_i=0$ by \eqref{eq:Py}.

\begin{proposition}[An inequality for the successive minima]\label{prop:weight}
For every $0<\eta\le\alpha/2$,
\begin{equation}\label{eq:weight}
 H_{0d}+\sum_{i=1}^{d-1}
 \left(\frac{s}{z_i}\right)^\eta (1-q_i)H_{l(i),i}\ \ge\ 1 .
\end{equation}
\end{proposition}

When we differentiate the quotient $C_{0d}(t)/L_t(s)$ in $s$,
the first term of \eqref{eq:weight} will come from $L_t'(s)$
and the sum from $dC_{0d}(t)/ds$. It is important to use both.
For instance, if $d>1$ and $H_{0d}<1$, then
\eqref{eq:scale} gives
\[
    \frac{z_d}{\min_{0<i<d} z_i}\ge(1-H_{0d})^{2/\alpha}.
\]
Thus, when $H_{0d}$ is small, the smallest intermediate point
is close to $z_d$ in relative terms. We will keep the term
of the sum corresponding to this point.

\begin{proof}
All the terms of the sum are positive by Theorem~\ref{th:sign}.
Keep just the indices $i$ for which $l(i)=0$. These are the
successive strict minima of $z_1,\ldots,z_{d-1}$, read from left
to right. For instance, in the example
\[
                 z_4<s<z_2<z_3<z_1
\]
we keep $1$ and $2$. Note that
\[
 H_{04}=H_{24}+q_2H_{02},\qquad H_{02}=H_{12}+q_1H_{01}
\]
by \eqref{eq:split}. These are the identities which will cancel
the terms involving $q_2$ and $q_1$.

We give an induction which also applies to each initial segment
ending at one of these minima. Take $1\le m\le d$ and $r>0$
such that
\[
 z_0\le r,\qquad z_m\le r,\qquad z_h>r\quad(0<h<m).
\]
Let $\mathcal I_m$ consist of $1\le i<m$ with $z_i<z_h$ for
$1\le h<i$. For $i\in\mathcal I_m$, the next smaller point
is at the next index of $\mathcal I_m$ or at $m$ itself. Thus
$p(i)\le m$, and the numbers $q_i$ computed on the original
segment are unchanged. Put
\[
 W_m(r)=H_{0m}+\sum_{i\in\mathcal I_m}
                    (r/z_i)^\eta(1-q_i)H_{0i}.
\]
We will show $W_m(r)\ge1$. This holds for $m=1$ since $H_{01}=1$.

For $m>1$ let $z_i=b$ be the smallest of $z_1,\ldots,z_{m-1}$.
Then $i$ is the last index of $\mathcal I_m$ and $p(i)=m$.
The earlier indices form exactly $\mathcal I_i$. For each
such index $h$ we have $(r/z_h)^\eta=(r/b)^\eta(b/z_h)^\eta$.
Thus, with $w=(r/b)^\eta$, their total contribution is
$w(W_i(b)-H_{0i})$. Separating the term at $i$ and using
$H_{0m}=H_{im}+q_iH_{0i}$ gives
\begin{align*}
 W_m(r)&=H_{0m}+w(1-q_i)H_{0i}
                  +w\big(W_i(b)-H_{0i}\big)\\
       &=(1-w)H_{0m}+w H_{im}+w W_i(b).
\end{align*}
We claim that both $H_{0m}$ and $H_{im}$ are at least $1-w$.
The smallest intermediate point of the first segment is $b$.
In the second segment all intermediate points exceed its
initial point $b$ and its terminal point $z_m\le r<b$.
Thus \eqref{eq:scale} gives the claim since
\[
        (z_m/b)^{\alpha/2}\le(r/b)^{\alpha/2}\le(r/b)^\eta=w,
\]
with $H_{im}=1$ if $m=i+1$. The initial segment ending at $b$
satisfies the hypotheses with $r$ replaced by $b$. By induction
\[
 W_m(r)\ge (1-w)(1-w)+w(1-w)+w=1.
\]
Taking $m=d$ and $r=s$ proves \eqref{eq:weight}.
\end{proof}

\section{The quotient of first return sums}\label{sec:quotient}

We prove Theorem~\ref{th:first}. A difficulty is that the first
return sum need not vary continuously with the initial point $s$.
Suppose, for instance, that $s$ has first return $T^d(s)=s$
and a nearby orbit makes two turns before returning. In the
limit the sum is multiplied by $1+t^dP_{0d}$. The denominator
for two turns is then
\[
 s-t^{2d}P_{0d}^2s=(1+t^dP_{0d})(s-t^dP_{0d}s).
\]
We are led to consider $s^\eta C_{0d}(t)/L_t(s)$. Division
cancels the common factor. Multiplication by $s^\eta$ will
give the ratios $s^\eta/z_i^\eta$ in \eqref{eq:weight}
when we compare the quotient at $s$ and at $z_i$.

We will show that this function takes its smallest value at
$M$. The difficulty is that we can differentiate it directly
only at strict returns. We first show how to choose a level
whose preimages all have strict returns.

\subsection{The points with no strict return}

Fix $0<e<M$ and put $m=e^\alpha$. We will use
\begin{align*}
 E_e&=\{s\in[e,M]:T^j(s)\ge s\text{ for all }j\ge1\},\\
 X_e&=\{s\in[0,M]:T^j(s)\ge e\text{ for all }j\ge0\}.
\end{align*}
Thus $E_e$ consists of the points with no \emph{strict}
return. It includes a periodic point when that point is the
minimum of its cycle. A point in $X_e$ need only avoid $[0,e)$.
Both sets are closed, $E_e\subset X_e$, and $T(X_e)\subset X_e$.
By Proposition~\ref{pr:expansion}, taking reciprocals of the
bounds there, we obtain $A\ge1$ and $0<\lambda<1$ such that
\begin{equation}\label{eq:away}
 |(T^k)'(x)|^{-1}\le A\lambda^k
 \quad\text{if }x\in[0,M],\quad
 |T^i(x)-a|\ge m/2\quad(0\le i<k).
\end{equation}
Indeed $T$ is $C^3$ with nonzero derivative and
$ST(z)=(1-\ell^2)/(2(z-a)^2)<0$ on $\mathbb R\setminus\{a\}$,
all cycles there have positive minimum and so are repelling
by \eqref{eq:repel}, and the specified inputs belong
to a compact subset of this open set. In particular no smoothness
at $a$ beyond $C^1$ is required.

For $e\le s\le M$ and $0\le i\le j<d(s)$ we have
$|z_h-a|=z_{h+1}^\alpha\ge m$ for $i\le h<j$.
When $d<\infty$ the last input may be close to $a$. For this
step we use \eqref{eq:Py} and $|z_{d-1}-a|\le a$, which give
$|P_{id}y|\le\alpha a |P_{i,d-1}|$. Increasing $A$ by a
factor of at most $\max\{1,\alpha a/\lambda\}$, we obtain
\begin{equation}\label{eq:decay}
 |P_{ij}|\le A\lambda^{j-i},\qquad
 |P_{id}y|\le A\lambda^{d-i}\quad(i<d<\infty).
\end{equation}
For points of $X_e$ the first bound holds for every $i\le j$.
These constants may depend on $e,c,\ell$.

For an interval $I\subset[0,M]$ write $I_i=T^i(I)$. Suppose
$I_i$ stays at distance at least $m/2$ from $a$ for $0\le i<k$.
The mean value theorem for $T^{k-i}$ on $I_i$ and \eqref{eq:away}
give $|I_i|\le A\lambda^{k-i}|I_k|$. Thus for $x,x'\in I$,
\begin{equation}\label{eq:distortion}
 \left|\log\frac{|(T^k)'(x)|}{|(T^k)'(x')|}\right|
 \le \frac{2(\ell-1)}{m}\sum_{i=0}^{k-1}|I_i|
 \le \frac{2(\ell-1)AM}{m(1-\lambda)}=:\log D .
\end{equation}
Here $|(\log|T'|)'(z)|=(\ell-1)/|z-a|$.

We say that a compact subset of the line has length zero if for
every $\epsilon>0$ it has a finite cover by intervals of total
length less than $\epsilon$. Such a set contains no nondegenerate
interval, by additivity of lengths of adjacent intervals. A
Lipschitz function on such a set has image of length zero, by
taking the interval spanned by the image of each piece of a cover.

\begin{lemma}[Orbits avoiding a neighborhood of zero]\label{lem:null}
The set $X_e$, and therefore the set $E_e$, has length zero.
\end{lemma}
\begin{proof}
Every point of $X_e$ stays at distance at least $m$ from $a$.
Thus $X_e$ contains no nondegenerate interval, since the images
of such an interval would grow without bound by \eqref{eq:away}.
There exists $\gamma>0$ such that every interval of length
at least $m/2$ in $[0,M]$ contains an interval of length
$\gamma$ disjoint from $X_e$. Indeed partition $[0,M]$ into
finitely many equal intervals of length less than $m/4$.
Each contains an open gap in $X_e$. Take $\gamma$ smaller
than the lengths of the chosen gaps and note that every interval
of length $m/2$ contains a full member of the partition.

Let $I\subset[0,M]$ be any nondegenerate closed interval meeting
$X_e$. Stop at the first $k$ with $|I_k|\ge m/2$. Indeed as long as
the length is less than $m/2$, the presence of a point of $X_e$
ensures that the interval stays at distance at least $m/2$ from
$a$. Thus \eqref{eq:away} gives such a finite $k$. The map
$T^k$ is strictly monotone on $I$. The preimage $J\subset I$
of a gap of length $\gamma$ in $I_k$ misses $X_e$ by forward
invariance. Using the mean value theorem on $I$ and $J$ and
then \eqref{eq:distortion}, we obtain
\[
       \frac{|J|}{|I|}\ge\frac{|T^k(J)|}{D|T^k(I)|}
                           \ge\frac{\gamma}{DM}.
\]

Choose an integer $N>2DM/\gamma$. Of the $N$ equal closed
subintervals of $I$, at least one lies in the gap just obtained.
Starting with $[0,M]$, subdivide the intervals meeting $X_e$ and
keep only those children that still meet it. After $n$ subdivisions
the total length is at most $M(1-1/N)^n$, as required.
\end{proof}

\subsection{Continuity at changes of return time}

Fix $0<t<1$ and $\eta=\tfrac12\min\{\alpha,\delta\}$. For finite $d=d(s)$ define
\[
 L_t(s)=s-t^d P_{0d}y,\qquad
 \rho_t(s)=\frac{C_{0d}(t)}{L_t(s)},\qquad
 F_t(s)=s^\eta\rho_t(s).
\]
By \eqref{eq:positiveL}, $0<L_t(s)<2s$. For $d(s)=\infty$
put
\[
 \rho_t(s)=\frac1s\sum_{j=0}^\infty t^j P_{0j},
 \qquad F_t(s)=s^\eta\rho_t(s).
\]
On $[e,M]$ the series wherever used converges absolutely,
with tails bounded uniformly by \eqref{eq:decay}.

\begin{lemma}[Continuity and exceptional values]\label{lem:exception}
The function $F_t$ is continuous on $[e,M]$ and $F_t(E_e)$
has length zero.
\end{lemma}
\begin{proof}
Outside $E_e$ the first return is strict. Indeed an equality
at the first return would make the orbit periodic with minimum
$s$. Thus $d$ is locally constant there and we can use
\eqref{eq:Py}. On $E_e$ the series formula holds even
at a periodic point. If the period is $q$, splitting the series
into turns gives $C_{0q}(t)/(1-t^qP_{0q})$ before division by $s$.
Indeed $|P_{0q}|<1$, so this is a convergent geometric series.
It agrees with the quotient because $y=s$.

Consider a sequence $s_\nu\to s\in E_e$ in $[e,M]$.
If $d(s_\nu)\to\infty$, each fixed initial part of the sum
converges since all the orbit points of $s$ are at least $e$.
The tail starting at index $k$ has modulus at most
$A\lambda^k/(1-\lambda)$, uniformly in $\nu$, by \eqref{eq:decay}.
For a finite return the same estimate gives
$|L_t(s_\nu)-s_\nu|\le A\lambda^{d(s_\nu)}$. For an infinite
return the denominator is already $s_\nu$. Thus the limit
is the series value for $F_t(s)$.

If $d(s_\nu)=d<\infty$ on a subsequence, then $T^d(s)\le s$
by continuity and $T^d(s)\ge s$ since $s\in E_e$. Hence
$d=kq$ for the least period $q$ of $s$. At the limit, writing
$u=t^qP_{0q}$ and computing all terms on the orbit of $s$, we get
\[
 \frac{C_{0d}(t)}{s-t^dP_{0d}s}
 =\frac{C_{0q}(t)(1+u+\cdots+u^{k-1})}{s(1-u^k)}
 =\frac{C_{0q}(t)}{s(1-u)}.
\]
Here $|u|<1$, so the cancellation is legitimate. After
multiplication by $s^\eta$ we again obtain $F_t(s)$. Every
subsequence has a further subsequence of one of these two
types, proving continuity.

To see that $F_t$ is Lipschitz on $E_e$, let $I$ join two distinct
points of $E_e$ and take the first $k\ge0$ when their images lie on
opposite sides of $a$. Before this time the two endpoint images
are on the same side at distance at least $m$ from $a$.
Consequently $T^i(I)$ is the interval between the two images
for $0\le i\le k$, and $k$ is finite by \eqref{eq:away}.
Each $z_h$ for $h\le k$ on $I$ is between its two endpoint
values and hence is at least $e$. For $j<k$ we have on $I$,
by \eqref{eq:diff} and \eqref{eq:away},
\[
 |P_{0j}'|\le\delta\sum_{h=1}^j\frac{|P_{hj}|}{z_h}
 \le\frac{\delta A}{e(1-\lambda)} .
\]
The mean value theorem and $\sum_{j<k}t^j\le 1/(1-t)$ bound
the difference of the two sums through index $k-1$ by
$\delta A|I|/(e(1-\lambda)(1-t))$. For the tails, observe that
$|T^k(I)|\ge2m$ because the endpoint images are now on
opposite sides of $a$. At some point of $I$ the modulus of
$(T^k)'$ is at least $2m/|I|$. By \eqref{eq:distortion}, at
either endpoint we therefore have
\[
 |P_{0k}|\le\frac{D|I|}{2m},\qquad
 \sum_{j\ge k}t^j |P_{0j}|\le\frac{A}{1-\lambda}|P_{0k}|.
\]
For the second inequality use $P_{0j}=P_{0k}P_{kj}$ and
\eqref{eq:decay} on $X_e$. These bounds include $k=0$.
Multiplication of the bounded series by $s^{\eta-1}$ preserves
the Lipschitz estimate on $E_e$. Now use Lemma~\ref{lem:null}.
\end{proof}

\subsection{A lower bound independent of the return time}

\begin{proof}[Proof of Theorem~\ref{th:first}]
We show that $F_t(s)\ge F_t(M)$ on $[e,M]$. If this fails,
we choose a level below $F_t(M)$ and take the last point at
which $F_t$ attains this level. At every intermediate point
of the return the value of $F_t$ will then be larger. This
comparison will give the sign of the derivative. Since $d(M)=1$,
\begin{equation}\label{eq:anchor}
 F_t(M)=\frac{M^\eta}{L_t(M)}
 \ge\frac{M^{\eta-1}}{2}\ge\frac{1}{2a_*^\ell}.
\end{equation}
Here $1<M<a_*^\ell$ and $L_t(M)<2M$. Suppose $F_t(b)<F_t(M)$
for some $b\in[e,M)$. By Lemma~\ref{lem:exception} the set
$F_t(E_e)$ contains no interval. We can therefore choose
\[
 \max\{0,F_t(b)\}<v<F_t(M),\qquad v\notin F_t(E_e).
\]
The set $\{u\in[b,M]:F_t(u)=v\}$ is nonempty by the intermediate
value theorem and compact by continuity. Let $s$ be its largest
point. Then $b<s<M$ and $s\notin E_e$, so the return is strict.
If $F_t(u)<v$ for some $u>s$, the intermediate value theorem
on $[u,M]$ would give a later point at level $v$. Hence
\[
 F_t(u)>F_t(s)>0\quad(s<u\le M),\qquad F_t'(s)\ge0.
\]

We will derive $F_t'(s)<0$. At this point $s$ the return time
$d$ is locally constant, so Proposition~\ref{lem:rising} applies
to the derivative in the numerator.

For $0<i<d$ we have $s<z_i\le M$, hence $F_t(z_i)>F_t(s)$.
The first return from $z_i$ takes $p(i)-i$ steps, so the
denominator at $z_i$ is $L_t(z_i)=z_i(1-t^{p(i)-i}q_i)$.
Consequently
\[
 C_{i,p(i)}(t)=z_i^{1-\eta}
      (1-t^{p(i)-i}q_i)F_t(z_i).
\]
All factors are positive. Moreover
\[
 t^i(1-t^{p(i)-i}q_i)
 =t^i-t^{p(i)}+t^{p(i)}(1-q_i)\ge t^d(1-q_i).
\]
Insert these estimates in \eqref{eq:record}. Since
$K_{l(i),i}>0$ by Theorem~\ref{th:sign}, we may replace $F_t(z_i)$
by the smaller $F_t(s)$ to obtain a lower bound. Using
$z_iK_{l(i),i}=H_{l(i),i}$ gives
\[
 -\frac{s^\eta}{F_t(s)}\frac{d}{ds}C_{0d}(t)
 \ge \delta t^d\sum_{i=1}^{d-1}
       \left(\frac{s}{z_i}\right)^\eta(1-q_i)H_{l(i),i}.
\]
By \eqref{eq:diff}, $L_t'(s)=1-t^d+\delta t^d H_{0d}$,
including a return to zero. Differentiate
$L_t F_t=s^\eta C_{0d}(t)$ and combine the two estimates.
The terms with coefficient $-\delta t^d$ are precisely the
left side of \eqref{eq:weight}. Since $\eta\le\alpha/2$,
Proposition~\ref{prop:weight} applies, and $L_t(s)<2s$ gives
\begin{align*}
 \frac{L_t(s) F_t'(s)}{F_t(s)}
 &=\eta\frac{L_t(s)}s-L_t'(s)
       +\frac{s^\eta}{F_t(s)}\frac{d}{ds}C_{0d}(t)\\
 &\le 2\eta-(1-t^d)-\delta t^d\\
 &\le -(1-\delta)(1-t^d)<0 ,
\end{align*}
where the last line uses $2\eta\le\delta$. This explains the
choice of $\eta$ as the smaller of $\alpha/2$ and $\delta/2$.
Since $L_t(s)$ and $F_t(s)$ are positive, we have contradicted
$F_t'(s)\ge0$.
It follows from \eqref{eq:anchor}, since $e>0$ was arbitrary, that
\[
 C_{0d}(t)\ge\frac{L_t(s)}{2a_*^\ell s^\eta}
\]
at every finite first return. Both sides are polynomials in $t$
for this fixed return. Letting $t$ tend to either endpoint proves
\eqref{eq:lower}.
\end{proof}

\subsection{The two parameter derivatives}

\begin{proof}[Proof of Theorem~\ref{thm:transversal}]
The cases $c=0$ and $c=-1$ were checked in Section~\ref{sec:intro}.
For $c>0$ the image lies to the right of zero. For $-1<c<0$ the
interval $[c,0]$ maps into $[c,0)$. For $c\le-a_*$ the critical
orbit escapes or arrives at the positive fixed point $a_*$. Thus
it remains to consider $-a_*<c<-1$. In the coordinate
\eqref{eq:coordinates}, zero has the same least period $n$ as the
critical point. We have checked \eqref{eq:repel}.

Fix $0\le t\le1$. The lower bound in \eqref{eq:lower} alone
could tend to zero as $s\downarrow0$. To keep a \emph{strict}
inequality at zero we compare all small $s$ with one fixed $s_0$.
Indeed $T^j(0)>0$ for $0<j<n$, so $T^j(s)>s$ for all these
indices when $s>0$ is small. Also $T^n(s)=o(s)$ since $T^n(0)=0$
and $(T^n)'(0)=0$. Thus $d(s)=n$ throughout some $(0,s_0]$.

For each $i$ in \eqref{eq:record}, $C_{i,p(i)}(t)>0$ by
Theorem~\ref{th:first} applied at $z_i$, and $K_{l(i),i}>0$
by Theorem~\ref{th:sign}. Hence $dC_{0n}(t)/ds\le0$ there.
Theorem~\ref{th:first} at $s_0$ now gives
\[
 Q(t)=\lim_{s\downarrow0}C_{0n}(t)\ge C_{0n}(t)\big|_{s=s_0}>0 .
\]
We used continuity of the finite sum at $s=0$, since no denominator
vanishes there. This proves \eqref{eq:sum}.
\end{proof}

\begin{lemma}[Accumulation of preimages]\label{le:accumulation}
If every cycle is repelling, each interval $(0,b)$ with $b>0$
contains an $s$ such that $(s,d)$ satisfies \eqref{eq:pre}
for some $d\ge1$.
\end{lemma}
\begin{proof}
Repulsion gives $T^j(0)>0$ for every $j>0$, since a cycle
through zero would contain $a$ and have multiplier zero.
Suppose now that some $[0,b]\subset[0,M]$, $b>0$, contains
no preimage of zero of positive order. No forward image of
this interval can contain $a$, since $T(a)=0$. Thus every
iterate has nonzero derivative and is strictly monotone
there. If $T^j(x)\le x$
for some $0<x\le b$, $j\ge1$, then $T^j$ has a fixed point in
$(0,x]$ since $T^j(0)>0$. Thus $T^{2j}$ has a fixed point and
is increasing on $[0,b]$, as its derivative at that point is
positive. At its first fixed point in this interval its derivative
is at most one, since $T^{2j}(0)>0$ and the graph approaches
the diagonal from above. This contradicts repulsion.
Consequently $[b/2,b]\subset E_{b/2}$, contrary to
Lemma~\ref{lem:null}.

We can therefore take $x$ strictly between $0$ and $\min\{b,M\}$
with first visit to zero at time $n\ge1$. Choose $0\le i<n$
so that $s=T^i(x)$ is the minimum of the points before this
visit. It occurs only once, since a repetition would make zero
periodic. Thus $0<s\le x<b$ and $(s,n-i)$ satisfies \eqref{eq:pre}.
\end{proof}

\begin{proof}[Proof of Theorem~\ref{thm:speed}]
Existence follows from Lemma~\ref{le:accumulation} for $T=T_{c_0}$.
Fix a pair $(s_0,d)$ as in \eqref{eq:pre} at $c_0$ and follow
the branch $s(c)$ of \eqref{eq:back}. At $c_0$ the first return
of $s_0$ to $[0,s_0]$ occurs at time $d$, with $y=T_{c_0}^d(s_0)=0$.
Thus \eqref{eq:velocitysum} gives $-s'(c_0)=C_{0d}(1)$ for this
orbit segment. Using $s(c_0)=s_0$ and Theorem~\ref{th:first}, we get
\[
 -\left.\frac{d}{dc}\big(s(c)^\eta\big)\right|_{c=c_0}
   =\eta s_0^{\eta-1} C_{0d}(1)
   \ge\eta s_0^{\eta-1}\frac{s_0}{2a_*^\ell s_0^\eta}
   =\frac{\eta}{2a_*^\ell}.
\]
\end{proof}

Both arguments used the sign in Proposition~\ref{pr:witness}.
We turn to its proof.

\clearpage
\part{A branch and a periodic orbit}\label{part:sign}

\section{Increasing the terminal point}\label{sec:meeting}

We will reduce Proposition~\ref{pr:witness} to a comparison
at the minimum of a periodic orbit. The main idea is the following.
On one and the same inverse branch the function $K$ is strictly
decreasing. So, to prove that $K$ is positive at a point, we can
try to prove that it is nonnegative at a larger point. How should
we choose this point?

Let $y$ be the last point of a segment of length $m\ge2$ as in
Proposition~\ref{pr:witness}. Keep the signs and increase $y$
until an intermediate point coincides with $y$. At this instant
the orbit has the form
\[
 \underbrace{z_0,\ldots,z_i}_{A},
 \quad\underbrace{z_{i+1},\ldots,z_m}_{\text{one or more turns}},
 \qquad z_i=z_m .
\]
Here $i$ is the first intermediate visit to $z_m$. The part up
to $i$ and one turn of the periodic orbit are both shorter than
the original segment. To see why knowing the sign of $H$ on each piece may leave
the question open, suppose there is just one turn, with inverse
derivative $-p<0$. Since the two endpoints of the turn
coincide, \eqref{eq:split} reads
\[
                     H=H_{\rm turn}-pH_A .
\]
Thus we will need a lower bound on $H_{\rm turn}$ and an
upper bound on $H_A$.

We keep $T(z)=|z-a|^\ell$, $1<a<a_*$,
$\alpha=1/\ell$, $\delta=1-\alpha$, and assume \eqref{eq:repel}.
In the rest of the proof the only facts needed from the preceding
parts are \eqref{eq:schwarz}, \eqref{eq:convexity}, and the
definitions and identities \eqref{eq:P}, \eqref{eq:K}--\eqref{eq:split}.

\subsection{The two choices of the last sign}

For a segment of length $q\ge1$ ending at a positive point,
with positive intermediate points, write its \emph{word}
\[
 W=(\epsilon_0,\ldots,\epsilon_{q-1}),\qquad
 \epsilon_i=\operatorname{sgn}(z_i-a),\qquad |W|=q .
\]
We list the signs in forward order. To take the inverse we
read them from right to left. More precisely, given $y>0$ set
$z_q(y)=y$ and $z_i(y)=a+\epsilon_i z_{i+1}(y)^\alpha$ in
decreasing order of $i$. We require $z_i(y)>0$ for $0<i<q$.
On this domain the \emph{ordinary inverse} is $g_W(y)=z_0(y)$.

If $W=AE$, we call $A$ the prefix and $E$ the suffix of this
decomposition. We traverse $A$ first, so $g_{AE}=g_A\circ g_E$.
Write $P_W(y),K_W(y),H_W(y)$ for $P_{0q},K_{0q},H_{0q}$
on the segment just constructed. In particular
\[
 P_W(y)=g_W'(y),\qquad
 K_W(y)=-\frac{g_W''(y)}{\delta g_W'(y)},\qquad H_W(y)=yK_W(y).
\]
We often omit the argument when the terminal value is specified.
The word is positive or negative according to the sign of
$P_W$, equivalently the product of its signs.

A cycle $C$ of positive minimum is read from its minimum over
its least period. We also use $C$ for this word and $C^j$ for
$j$ consecutive copies. Unless an argument is given, the
quantities $P_C,K_C,H_C$ are evaluated at the minimum. In
particular $P_C$ is the reciprocal of the multiplier, so
$|P_C|<1$ by \eqref{eq:repel}.
For a segment ending at the minimum, followed by $j$ turns, we
obtain by splitting at each visit
\begin{equation}\label{eq:turns}
 H_{AC^j}=(1+P_C+\cdots+P_C^{j-1})H_C+P_C^j H_A .
\end{equation}
The formula for $C^j$ alone is the first term on the right.

Often we use a point $r>0$ as unit. A point with original
coordinate $rz$ then has coordinate $z$, the map is
$z\mapsto T(rz)/r$, and the inverse is $y\mapsto g_W(ry)/r$.
We keep the same letters in the new units. The derivative of
this inverse is $g_W'(ry)$ and its second derivative is
$r g_W''(ry)$. Thus $K$ is multiplied by $r$, whereas $P$ and
$H$ are unchanged at corresponding points. The letter $a$
still denotes the critical point in the original coordinate.

There is a useful way of joining the two choices at the last
step. Write the terminal point in the new units as $|u|^\ell$.
Keeping the earlier signs fixed, put
\begin{equation}\label{eq:signed}
 \begin{gathered}
 v_{q-1}=a+\epsilon_{q-1}r^\alpha u,\qquad
 v_i=a+\epsilon_i v_{i+1}^{\alpha}\quad(0\le i<q-1),\\
 G_W(u)=v_0/r.
 \end{gathered}
\end{equation}
Here the $v_i$ are in the original units. Thus
$T^q(rG_W(u))/r=|u|^\ell$. We require $v_i>0$ for
$0<i<q$ and allow $v_0$ to be negative. The domain, when
nonempty, is an open interval. Indeed $v_{q-1}$ is affine in $u$.
At each earlier step $v_i$ is strictly monotone on the interval
where the later positions are positive. Requiring $v_i>0$ for
$i>0$ therefore leaves an open interval. At a finite endpoint
each $v_i$ has a finite limit by \eqref{eq:signed}. Thus we can
continue as long as the intermediate positions stay away from zero.

Let $\overline W$ denote $W$ with just its last sign changed.
Then for $y>0$
\[
    g_W(y)=G_W(y^\alpha),\qquad
    g_{\overline W}(y)=G_W(-y^\alpha).
\]
In particular $G_{\overline W}(u)=G_W(-u)$. We call $G_W$
the \emph{signed inverse}. Whenever the two signs occur in its
domain, $0$ is an interior point and we can differentiate right
through $u=0$. At that argument the input of the last forward
step is $a$. For example, in the original units the word $(-,-)$ gives
\[
    G(u)=a-(a-u)^\alpha,\qquad -\infty<u<a .
\]
The two values at $u=\pm y^\alpha$ are the inverses for $(-,-)$
and $(-,+)$. Both intermediate positions have to be positive,
whereas the starting position may have either sign.

Write
\[
 \sigma=\frac{\delta}{2\alpha},\qquad
 \gamma=\frac1{\sigma},\qquad k_G=\frac{G''}{2G'} .
\]
If $G=G_W$ and $u=\pm y^\alpha$ with $y>0$, then
\begin{equation}\label{eq:jet}
 |P|=\frac{\alpha |G'(u)|}{|u|^{\ell-1}},\qquad
 H=1-\gamma u k_G(u).
\end{equation}
Here $P,H$ are evaluated at $y$ on $W$ for $u>0$ and on
$\overline W$ for $u<0$. Indeed $du/dy=\alpha u/y$, and hence
\[
 P=\frac{\alpha u}{y}G'(u),\qquad
 \frac{d}{dy}\log|P|=-\frac{\delta}{y}
                    +\frac{2\alpha u}{y}k_G(u).
\]
Use $y=|u|^\ell$ in the first equality and multiply the second
one by $-y/\delta$ to get \eqref{eq:jet}.

Each ordinary inverse step has Schwarzian derivative
$(1-\alpha^2)/(2y^2)>0$. In \eqref{eq:signed} the first step
from the right is affine in $u$. Thus $Sg_W>0$ and $SG_W\ge0$
by \eqref{eq:schwarz}. In particular, on each ordinary inverse,
\begin{equation}\label{eq:dec}
 \frac{dK}{dy}
 =-\frac{Sg_W+(g_W''/g_W')^2/2}{\delta}<0 .
\end{equation}
Note that this gives the variation of $K$, leaving its sign
to be determined at one end of the interval.

\subsection{Tangent and chord estimates}

\begin{lemma}[Estimates from a tangent and a chord]\label{le:tangent}
Let $G$ be $C^3$ on an interval with $G'\ne0$ and $SG\ge0$.
If $u,v$ are in the domain of $G$, put $D=1-(v-u)k_G(u)$.
Then $D>0$ and
\begin{align}
 |G'(v)|&\ge |G'(u)|/D^2,\label{eq:der}\\
 \frac{|G'(u)|}{D}&\le
 \frac{|G(v)-G(u)|}{|v-u|}
 \le\sqrt{|G'(u)G'(v)|}\qquad (v\ne u),\label{eq:chord}\\
 k_G(v)&\ge k_G(u)/D\qquad (v>u).\label{eq:k}
\end{align}
\end{lemma}
\begin{proof}
By \eqref{eq:convexity}, $U=1/\sqrt{|G'|}$ satisfies $U''=-U\,SG/2\le0$.
Its tangent at $u$ has value $D U(u)$ at $v$, which is at
least $U(v)>0$. This proves $D>0$ and \eqref{eq:der}.
For the chord estimate, the absolute slope is the integral of
$U((1-t)u+tv)^{-2}$ over $0\le t\le1$, since $G'$ has constant
sign. Concavity gives
\[
 (1-t)U(u)+tU(v)\le U((1-t)u+tv)\le (1-t)U(u)+tD U(u).
\]
Taking reciprocal squares reverses both inequalities. Integrate
using $\int_0^1((1-t)A+tB)^{-2}\,dt=1/(AB)$ for $A,B>0$
to obtain \eqref{eq:chord}.
For \eqref{eq:k} use $k_G'=k_G^2+SG/2\ge k_G^2$.
The function $h(v)=k_G(u)/D$ solves $h'=h^2$ with the same
initial value, so $(k_G-h)'\ge(k_G+h)(k_G-h)$ gives the claim
after multiplication by the integrating factor
$\exp(-\int_u^v(k_G+h))$.
\end{proof}

We will refer to the lower bounds in \eqref{eq:der} and
\eqref{eq:chord} as the tangent estimates. When both arguments
are in the same ordinary inverse we can use either that inverse
or its signed inverse. We specify the arguments of the tangent
in each application.

\subsection{The first meeting}

\begin{lemma}[First meeting]\label{le:meeting}
Suppose $z_0\le y=z_q$, $y>0$ and $z_i>y$ for $0<i<q$.
Let $W$ be the word of this segment. Continue its ordinary
inverse by increasing the terminal point $v$ from $y$.
For $q\ge2$ there is a \emph{first meeting}
\[
    t=\min\{v>y:z_i(v)=v\text{ for some }0<i<q\}.
\]
For $q=1$ set
$t=+\infty$. Throughout $y<v\le t$, $v$ finite, we have
$g_W(v)<v$. At a finite $t$ we have $W=AC^j$, where $A$ is
nonempty, $C$ is a cycle of minimum $t$ and $j\ge1$. Every
intermediate point of $A$ is strictly above $t$ at this meeting.
\end{lemma}

\begin{proof}
Before an equality the inverse steps have arguments at least $y$,
so the continuation cannot stop at a finite value without an
equality. In the original units $v<z_{q-1}(v)\le a+v^\alpha$
bounds $v$ for $q\ge2$. At any equality $g_W(v)=v$ with the
intermediate points at least $v$ the inverse derivative has
modulus less than one by repulsion, also for several turns.
Thus $g_W(v)-v$ has strictly negative derivative there. This
gives the strict inequality just after an initial equality
and prevents a first zero approached from below. At $t$ take
the first intermediate index $i$ with $z_i(t)=t$. The orbit
starting there returns to $t$ in $q-i$ steps and never goes
below $t$. Its least period divides $q-i$, giving the asserted
decomposition.
\end{proof}

We will often use the following elementary observation. If the
orbit of $t$ stays in $[t,\infty)$, no position in a continued
segment can pass through $t$ while its final value is less than
$t$. Otherwise the final value would be an iterate of $t$.
In particular, let $A$ be the prefix at the first meeting.
At the signed argument $t^\alpha$ its intermediate points are
above $t$ and its initial point is below $t$. As the argument
$u$ decreases through $(-t^\alpha,t^\alpha)$, the terminal value
$|u|^\ell$ is below $t$. Thus all these inequalities persist.
The intermediate points stay away from zero, so the inverse
recursion continues over the whole interval. At the opposite
endpoint we obtain weak inequalities by taking limits. The
same argument works with any lower bound on the first few
iterates of $t$ when only that number of steps is left.

\subsection{A first meeting in five steps}

Let us return to the critical orbit of period three from
Section~\ref{sec:intro}, taking $\ell=2$. Choose $7/4<a<2$
with $a^2-a=\sqrt a$. Such an $a$ exists since $a^2-a-\sqrt a$
changes sign at the endpoints. We have
$T(0)=a^2$, $T^2(0)=a$ and $T^3(0)=0$, so \eqref{eq:repel}
holds.

Write $a=1+r+r^2$, with $1/2<r<1$. Then the two points
$t=r^2$ and $(1+r)^2=a+r$ form a cycle $C$. To find a
segment arriving at $t$ from below, use the other preimage
$v=a-r=1+r^2$ of $t$ and put
\[
 u=a+\sqrt v,\qquad x=a-\sqrt u.
\]
Since $r<\sqrt v<\sqrt a$, we have
$(1+r)^2<u<a+\sqrt a=a^2$, hence $0<x<t$. The segment at
the meeting is
\[
 \underbrace{x\longmapsto u\longmapsto v\longmapsto t}_{A}
 \ \longmapsto\ (1+r)^2\ \longmapsto\ t .
\]
Indeed $P_C=-1/(4r(1+r))<0$. When the terminal point $y$
is slightly smaller than $t$, its preimage by the inverse of
$C$ is \emph{larger} than $t$. All other intermediate points
remain above $t$ and the initial point stays in $(0,y)$.
Thus as we increase $y$ back to $t$, the first equality occurs
at the third step.

Here the sign at the meeting can be checked directly. By
\eqref{eq:K},
\[
 H_C=1+\frac{r}{2(1+r)^2},\qquad
 H_A=1-\frac{r}{2v}-\frac{r}{4u\sqrt v}.
\]
Since $u,v>1$ and $r<1$, we have $0<H_A<1<H_C$. Therefore
$H_{AC}=H_C-|P_C|H_A>0$. In general we must compare
$H_C$ with $|P_C|H_A$ even when $H_A$ is larger than one.

\section{The two assertions in the induction}\label{sec:induction}

We give the comparison needed at a first meeting and explain why
we prove a second assertion about negative cycles. We will use
the following numbers, depending only on $\alpha$,
\begin{equation}\label{eq:threshold}
 D=\frac{1+\alpha}2,\qquad
 h_0=\max\left\{D,\frac{36(1+\alpha)}{63+16\alpha^2}\right\}
     =\frac{1+\alpha}{1+\min\{1,3/4+4\alpha^2/9\}} .
\end{equation}
Here $D\le h_0<1$ since $63+16\alpha^2-36(1+\alpha)
=7+(1-\alpha)(20-16\alpha)>0$. We explain the choice of the
second term in Section~\ref{sec:positive}. A \emph{landing}
at a periodic minimum $t>0$ will mean a segment of positive
length starting in $[0,t)$ and ending at $t$ with intermediate
points strictly above $t$. Its sign is that of its word.

\begin{theorem}[Estimate at the minimum of a negative cycle]\label{th:cycle}
Under \eqref{eq:repel}, every cycle $R$ of positive minimum
with $P_R<0$ satisfies
\begin{equation}\label{eq:fullbound}
             H_R\ge\min\{h_0,(1+\alpha)|P_R|\}.
\end{equation}
\end{theorem}

To understand the factor $1+\alpha$ take a first meeting $AC$
in units of its minimum. If $P_C=-p<0$, then
\[
 H_{AC}=H_C-pH_A .
\]
The natural upper bound for $H_A$ will be $1+\alpha$. This
explains the term $(1+\alpha)p$ in \eqref{eq:fullbound}. When
$p$ is large we will obtain a better estimate on $H_A$ from
the actual positions of the points of $C$.

Here is the order in which we prove the assertions. For an
integer $m\ge1$ suppose that
\begin{enumerate}
 \item[(i)] the sign in Proposition~\ref{pr:witness} holds for
       all segments of length at most $m$ with a witness,
 \item[(ii)] \eqref{eq:fullbound} holds for negative cycles
       of period strictly less than $m$.
\end{enumerate}
For $m=1$ the sign follows from $H_{01}=1$ and (ii) is empty.
First we prove \eqref{eq:fullbound} at period $m$. Then we
prove the sign at length $m+1$. For the first of these steps
one may use the sign at length $m$, and for the second one may
use the cycle estimate at period $m$. This distinction matters
when we change the last sign of a segment and get a cycle of
the same length.

\subsection{The comparison used in both steps}

The following proposition uses (i) and the estimate on the
particular cycle being considered. In its statement we take the
minimum of a negative cycle $C$ as unit and put
\[
       G=G_C,\qquad P_C=-p,\qquad Z=G(-1).
\]
Note that $G(1)=1$ and $G$ decreases. Its continuation to $-1$
is possible by the observation after Lemma~\ref{le:meeting},
since every intermediate point of $C$ is above one. Thus $Z>1$.

\begin{proposition}[Comparison at a negative cycle]\label{pr:allcomparison}
Assume (i). Suppose $C$ and $A$ have lengths at most $m$,
$C$ is a negative cycle of minimum one satisfying
\eqref{eq:fullbound}, and the word $A$ has the following two
realizations, both with intermediate points above one,
\[
 \begin{array}{rcl}
 g_A(1)&\xrightarrow{\ A\ }&1,\qquad g_A(1)<1,\\
 g_A(v)&\xrightarrow{\ A\ }&v,\qquad 1<v<Z,\quad 0\le g_A(v)<1.
 \end{array}
\]
Then
\begin{equation}\label{eq:comparison}
               H_A(1)\le1+\alpha,\qquad pH_A(1)\le H_C .
\end{equation}
In particular the first realization may start at a negative
point. Only the second is required to start in $[0,1)$.
\end{proposition}

We prove the proposition in Sections~\ref{sec:partner}--\ref{sec:extended}.
We first give the short deduction of the sign from the comparison,
to explain the condition involving $(1,Z)$.

\begin{lemma}[Passage to the next length]\label{le:signstep}
Assume (i) and \eqref{eq:fullbound} up to and including period
$m$. Then Proposition~\ref{pr:witness} holds at length $m+1$.
\end{lemma}
\begin{proof}
Apply Lemma~\ref{le:meeting} to the given segment, and take the
meeting point as unit. Write $W=AC^j$ there. By (i) the sign
holds on $C$ itself, since a cycle is its own witness. It suffices
to show $H_W(1)\ge0$. Indeed $K$ strictly decreases up to the
meeting by \eqref{eq:dec}, and our original terminal point is
strictly smaller than one.

Write $w_0,\ldots,w_{m+1}$ for the witness in these units.
Its terminal value is strictly less than one. Since its first
$|W|-1$ signs agree with those of $W$, choose $u$ with
$|u|=w_{m+1}^\alpha$ so that $G_W(u)=w_0$. We take $u>0$
for the same last sign, $u<0$ for the other sign and $u=0$
when $w_{m+1}=0$. We can join $u$ to $1$ in the domain of
$G_W$. Along this interval the intermediate points of $A$
stay above one and its initial point stays below one. Indeed
a crossing would give a terminal point on the orbit of one,
whereas each signed argument in $(-1,1)$ gives a terminal
value strictly below one.

If $P_C^j>0$, the signed inverse of the suffix $C^j$ is increasing.
Hence $w_{|A|}=G_{C^j}(u)<G_{C^j}(1)=1$. Together with
$0\le w_0<1$ and the intermediate inequalities just proved,
this makes the prefix of the witness a witness for $A$ at the
meeting. By (i), $H_A(1)>0$. Both terms of \eqref{eq:turns}
are then positive.

If $P_C^j<0$, then $C$ is negative and $j$ is odd. The prefix
of the witness now ends in $(1,Z)$. Indeed for $j=1$ this is
the image of $(-1,1)$ under $G$. For $j>1$ the last $j-1$ turns
have increasing signed inverse, so $v=G_{C^{j-1}}(u)<1$. Also
$v>0$ since this is an intermediate point of the witness. The
first turn still has its original signs. Consequently
$w_{|A|}=G(v^\alpha)\in(1,Z)$. Thus the two segments for $A$
in Proposition~\ref{pr:allcomparison} are available. By
\eqref{eq:turns},
\begin{align}
 H_W(1)
 &=\frac{H_C}{1+p}
       +p^j\left(\frac{H_C}{1+p}-H_A(1)\right)\nonumber\\
 &\ge \min\left\{\frac{H_C}{1+p},H_C-pH_A(1)\right\}\ge0 .
 \label{eq:comp}
\end{align}
The first inequality evaluates an affine function at the two
ends of $[0,p]$, which contains $p^j$. The second follows from
\eqref{eq:comparison}.
\end{proof}

\subsection{The other induction step}

\begin{proposition}[Passage to the next period]\label{pr:cyclestep}
Under (i) and (ii), \eqref{eq:fullbound} holds for negative
cycles of period $m$.
\end{proposition}

Here is the difficulty in proving Proposition~\ref{pr:cyclestep}.
If $R$ has period $m>1$, we can apply Lemma~\ref{le:meeting}
to $R$ itself, starting with equal endpoints. Write $R=AC^j$ at
the meeting. If the suffix is positive, the two terms in
\eqref{eq:turns} have the same sign. We will estimate them in
Section~\ref{sec:positive}. If the suffix is negative,
\eqref{eq:comp} controls the sign but permits an arbitrarily
small difference. We then have to compare the \emph{positions}
as well as the derivatives of the two inverses. This is the
purpose of Part~\ref{part:cycles}. We emphasize that in this
case $C$ is shorter than $R$, so its estimate is already available
by (ii).

We retain (i) throughout the comparison. Every time we apply it
at a cycle of period at most $m$, it also gives a positive $H$
for any number of turns around that cycle, since
$(1-P_C^j)/(1-P_C)>0$.

\section{Visits above the minimum of a negative cycle}\label{sec:partner}

To estimate $H_A$ in Proposition~\ref{pr:allcomparison}
we follow the visits of $A$ to an interval to the right of one.
The first two lemmas construct this interval for \emph{any}
negative cycle $C$ with positive minimum, using the minimum
as unit. We will introduce the prefix $A$ only after we have
described the two inverses of the period on this interval.

\subsection{The interval and its two endpoints}

Let $r$ be the original minimum of $C$. Put $G=G_C$, $q=|C|$
and $F(x)=T^q(rx)/r$. Thus in these units
$F(G(u))=|u|^\ell$. We will follow the two preimages of a
terminal point $y$, namely $G(y^\alpha)$ and $G(-y^\alpha)$.
Since $C$ is negative, the first decreases with $y$ and the
second increases. By \eqref{eq:jet},
\[
 G(1)=1,\qquad G'(1)=-p/\alpha,\qquad k=k_G(1)=\sigma(1-H_C).
\]

\begin{lemma}[The adjacent periodic minimum]\label{le:partner}
Starting with $t_0=1$, define $t_{i+1}=G(-t_i)^\alpha$.
This recursion is defined for every $i\ge0$, and $t_i$
increases to a finite limit $b>1$. For $\beta=b^\ell$ we have
\begin{equation}\label{eq:partner}
 G(-b)=\beta,\qquad F(\beta)=\beta,\qquad
 F([G(b),\beta])=[0,\beta].
\end{equation}
For every $x\in[G(b),\beta]$ its images at times
$1,\ldots,q-1$ are at least $\beta$, and strictly above $\beta$
if $F(x)<\beta$.
\end{lemma}

\begin{proof}
It is useful to distinguish the argument $t_i$ of the signed
inverse from the orbit point $u_i=t_i^\ell$. In these
coordinates the recursion reads
\[
 u_0=1,\qquad u_{i+1}=G(-u_i^\alpha),\qquad F(u_{i+1})=u_i.
\]
Each new right endpoint is the preimage of the preceding
one by the increasing branch of $F$. To justify the recursion
we prove at the same time that the images of $[1,u_i]$ at
times $1,\ldots,q-1$ lie above $u_i$.

Indeed the signed inverse extends to $[-1,1]$ with all
intermediate points above one, since an equality would give
a terminal point on the cycle of one after fewer than $q$
steps, contrary to the least period $q$. Thus $u_1=G(-1)>1$
and $F([1,u_1])=[0,1]$. In fact the intermediate images of
$[1,u_1]$ exceed $u_1$. Otherwise some intermediate point would
belong to $[1,u_1]$ and, in fewer than $q$ further steps,
would reach a value at most one. This contradicts the bound
above one just obtained on the whole interval.

Inductively, if
$[1,u_i]$ has all its intermediate images above $u_i$,
continue $G$ up to $|u|\le t_i$. No intermediate point
can enter $[1,u_i]$ since the terminal value is at most
$u_i$, whereas a point in $[1,u_i]$ has its next $q-1$ images
above $u_i$. This also prevents any inverse argument from vanishing.
Then $u_{i+1}>u_i$ by strict increase of $y\mapsto G(-y^\alpha)$.
On $[1,u_{i+1}]$ all intermediate images exceed $u_i$ and the
final image lies in $[0,u_i]$. If an intermediate image met
$[1,u_{i+1}]$, the remaining fewer than $q$ steps would give
a value above $u_i$. This proves the induction.

Since $F(u_{i+1})=u_i<u_{i+1}$ and $F(x)>x$ for all sufficiently
large $x$, the increasing sequence $u_i$ has a finite limit
$\beta>1$. Put $b=\beta^\alpha$. For $|u|\le t_i$ the whole
signed branch has intermediate points above $u_i$. They
therefore stay away from zero up to both endpoints $\pm b$.
In the limit they are at least $\beta$ for every $|u|\le b$.
Since $G$ is decreasing and $F(G(u))=|u|^\ell$, we obtain
\eqref{eq:partner}. An intermediate equality puts the final
point on the orbit of $\beta$, whose minimum is $\beta$.
\end{proof}

We call $\beta$ the partner of the minimum of $C$. For the
increasing inverse $y\mapsto G(-y^\alpha)$, the smallest
fixed point larger than one is $\beta$. Indeed if $y>1$
were another such fixed point below $\beta$, all the iterates
of one by this inverse would be less than $y$.
The following observation will give a strict inequality
when we compare the two ends of the signed inverse.

\begin{lemma}[The two possible periods]\label{le:partnerperiod}
Let $N$ be the cycle of minimum $\beta$ and least period $n$,
still in the units of $C$. If $N$ is positive then $\overline C=N$. If $N$ is negative
then $\overline C=N^2$. In either case all intermediate
points at the argument $b$ of $G_C$ are strictly above $\beta$.
\end{lemma}

\begin{proof}
The segment at $-b$ starts and ends at $\beta$ and has word
$\overline C$, so $q=jn$ and $\overline C=N^j$ for some $j\ge1$.
The word $\overline C$ is positive. At $b$ only the last sign
changes, so the word is $N^{j-1}\overline N$. Suppose $j\ge2$.
At time $q-n$ the point is $\beta$ for the argument $-b$ and
$G_N(-b)$ for the argument $b$. We use the same units for $N$
and $C$, so $G_N(b)=\beta$. By \eqref{eq:partner}
we have $G_N(-b)\ge\beta$. Since $G_N$ is strictly monotone,
$N$ must be negative and $G_N(-b)>\beta$. Thus $j$ is even.
If $j>2$,
at time $q-2n$ the point for the argument $b$ is
\[
 G_N\big(G_N(-b)^\alpha\big)<G_N(b)=\beta ,
\]
contrary to the intermediate bounds. This proves the two
possibilities for $\overline C$. An intermediate equality
at the argument $b$ requires a positive multiple of $n$
steps still to be taken. The only possibility is $j=2$
with $n$ steps left, which we have just excluded by
$G_N(-b)>\beta$.
\end{proof}

\subsection{The visits of the prefix}

Write $Z=G(-1)$ and $S=G(b)$. Thus $S<1<G(0)<Z<\beta$.
We can see all five points already for a fixed point of a
quadratic map. Indeed take $\ell=2$ and let $r$ be the fixed
point with $r<a$. Since $1<a<2$, we have $1/4<r<1$ by
$a=r+\sqrt r$. In units of $r$,
\[
 F(y)=\big(1+\sqrt r(1-y)\big)^2,\qquad
 G(u)=1+\frac{1-u}{\sqrt r}.
\]
Solving $G(-b)=b^2$ gives $b=1+1/\sqrt r$. In this example
$S=1-1/r<0$. In particular we must allow the signed inverse
to take negative values.

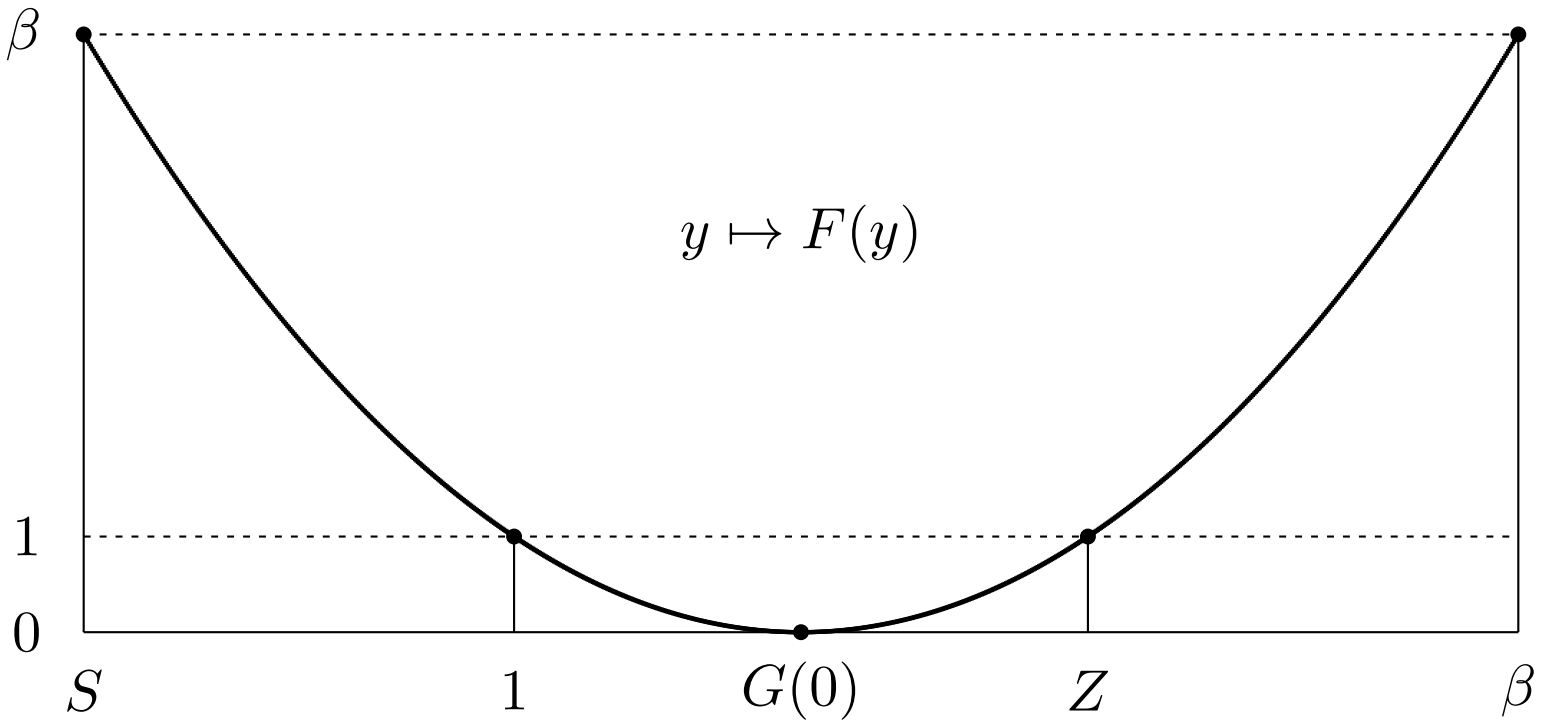
\begin{figure}[htbp]
\centering
\setlength{\unitlength}{1pt}
\begin{picture}(308,135)
 \thinlines
 \put(19,17){\line(1,0){270}}
 \put(19,17){\line(0,1){112.5}}
 \put(289,17){\line(0,1){112.5}}
 \multiput(19,35)(3,0){90}{\line(1,0){1.3}}
 \multiput(19,129.5)(3,0){90}{\line(1,0){1.3}}
 \put(100,17){\line(0,1){18}}
 \put(208,17){\line(0,1){18}}
 \thicklines
 \qbezier(19,129.5)(86.5,17)(154,17)
 \qbezier(154,17)(221.5,17)(289,129.5)
 \put(19,129.5){\circle*{3.3}}
 \put(100,35){\circle*{3.3}}
 \put(154,17){\circle*{3.3}}
 \put(208,35){\circle*{3.3}}
 \put(289,129.5){\circle*{3.3}}
 \put(11,129.5){\makebox(0,0)[r]{$\beta$}}
 \put(11,35){\makebox(0,0)[r]{$1$}}
 \put(11,17){\makebox(0,0)[r]{$0$}}
 \put(19,6){\makebox(0,0){$S$}}
 \put(100,6){\makebox(0,0){$1$}}
 \put(154,6){\makebox(0,0){$G(0)$}}
 \put(208,6){\makebox(0,0){$Z$}}
 \put(289,6){\makebox(0,0){$\beta$}}
 \put(154,92){\makebox(0,0){$y\mapsto F(y)$}}
\end{picture}
\caption{The graph for $q=1$ and $\ell=2$. At height $y$,
the two abscissas are $G(y^\alpha)$ and $G(-y^\alpha)$.
At height one they are $1$ and $Z$, and at height $\beta$
they are $S$ and $\beta$.}\label{fig:partner}
\end{figure}

We return to an arbitrary period and order. As in
Figure~\ref{fig:partner}, a horizontal line at height
$y\in(1,\beta)$ meets the two branches at points of
$(S,1)$ and $(Z,\beta)$. The images of the intervals between
them at time $q$ are
\[
\begin{array}{c|c|c|c}
 \text{interval} &[S,1]&(1,Z)&[Z,\beta]\\ \hline
 \text{image by }F &[1,\beta]&[0,1)&[1,\beta]\\
 \text{orientation}& - &\text{both}&+
\end{array}
\]
On the middle interval the turning point is $G(0)$. No point
of $[S,\beta]$ visits $(1,\beta)$ during the first $q-1$ steps.
Take the word $A$ of Proposition~\ref{pr:allcomparison} and
first use its realization ending at one. Call an intermediate
point in $(1,\beta)$ a \emph{visit}. There are $j\ge0$ visits.
Read backwards from the end of $A$, they are
\[
 \begin{array}{c|cccc}
   \text{steps from the end}&q&2q&\cdots&jq\\ \hline
   \text{point}&t_1^\ell&t_2^\ell&\cdots&t_j^\ell .
 \end{array}
\]
Indeed, after a visit the next $q-1$ points exceed $\beta$
by Lemma~\ref{le:partner}, so the end cannot occur during
those steps. The next point at time $q$ is below $\beta$
and has to be at least one. The table then places the visit
in $[Z,\beta)$, on the increasing branch. Thus a visit is
followed exactly $q$ steps later by another visit or by the
endpoint one. Reading this sequence backwards amounts to
iterating $y\mapsto G(-y^\alpha)$ from one.

Let $B$ be the prefix obtained by deleting the final $jq$
steps of $A$. We have $A=B\overline C^{\,j}$. For $0\le i\le j$
put
\[
           H_i=H_{B\overline C^{\,j-i}}(t_i^\ell).
\]
Thus $H_0=H_A(1)$ and $H_j=H_B(t_j^\ell)$. If $j=0$ then
$B=A$ and $t_j^\ell=1$. Every intermediate point of $B$ is
above $\beta$. A point equal to $\beta$ could never reach one.

We call the second realization of $A$ in
Proposition~\ref{pr:allcomparison} the corresponding segment.
Its terminal value belongs to $(1,Z)$. As we vary the terminal
value from one to this value, intermediate points cannot cross
$\beta$, since the orbit of $\beta$ never goes below $\beta$.
They cannot cross one either, since the orbit of one avoids
$(1,\beta)$. In particular, the corresponding prefix $B$ has
intermediate points above $\beta$. Its terminal point lies in
$(t_j^\ell,t_{j+1}^\ell)$ since the $j$ increasing inverses
take the endpoints $1,Z$ to $t_j^\ell,t_{j+1}^\ell$ respectively.
For $j=2$, for instance, the two
segments are
\[
 \begin{array}{ccccccc}
 g_A(1)&\xrightarrow{B}&t_2^\ell&
  \xrightarrow{\overline C}&t_1^\ell&
  \xrightarrow{\overline C}&1\\
 x'&\xrightarrow{B}&u_2&
  \xrightarrow{\overline C}&u_1&
  \xrightarrow{\overline C}&u_0 ,
 \end{array}
\]
where $x'\in[0,1)$ and $t_i^\ell<u_i<t_{i+1}^\ell$ for
$i=0,1,2$. In particular the initial point in the second
line is nonnegative, a fact we will use at the next step.

\subsection{The estimate for the first visit}

\begin{lemma}[Estimate at entry]\label{le:entry}
Under (i) and the hypotheses of Proposition~\ref{pr:allcomparison},
the prefix $B$ up to the first visit in forward time (up to
the end if $j=0$) satisfies
\begin{equation}\label{eq:entry}
 H_j\le 1+\frac{t_j}{(1+\sigma)b+\sigma t_j}.
\end{equation}
\end{lemma}
\begin{proof}
We estimate $H_j$ from above by obtaining a lower bound on
$k_{G_B}$ at the opposite end of the signed inverse. Continue
$G_B$ from $t_j$ to $-b$. For $-b<u\le t_j$ the terminal
point $|u|^\ell$ is below $\beta$. The intermediate points
stay above $\beta$ and the initial point stays below $\beta$,
since the orbit of $\beta$ never goes below it.

We claim $1+\gamma b k_{G_B}(-b)\ge0$. If $G_B(-b)<\beta$,
take $u$ just to the right of $-b$. The terminal point
$|u|^\ell$ is then larger than $G_B(u)$ and than the terminal
point of the corresponding prefix in $(t_j^\ell,t_{j+1}^\ell)$.
That prefix starts in $[0,1)$, has intermediate points above
$\beta$, and shares all but the last sign with the segment at
$u$. It is therefore a witness in \eqref{eq:witness}. Apply
(i) and \eqref{eq:jet} and let $u$ tend to $-b$. If
$G_B(-b)=\beta$, the segment there consists of whole turns
around a cycle of period at most $|B|\le m$. Now (i) and
\eqref{eq:turns} give the claim directly.

Thus $k_{G_B}(-b)\ge-\sigma/b$. Apply \eqref{eq:k} from
$-b$ to $t_j$. Since $x/(1-(b+t_j)x)$ increases where its
denominator is positive, we obtain
\[
 k_{G_B}(t_j)\ge -\frac{\sigma}{b+\sigma(b+t_j)} .
\]
Now \eqref{eq:jet} gives \eqref{eq:entry}.
\end{proof}

Applying the same argument at $-b$ to $G=G_C$ itself, the cycle at
$\beta$ gives
\begin{equation}\label{eq:kmin}
 k_G(-b)\ge-\frac{\sigma}{b},\qquad
 k\ge-\frac{\sigma}{(1+\sigma)b+\sigma}>-\frac{\delta}{2}.
\end{equation}
Here its period divides $q\le m$ and we again used \eqref{eq:k}.

\subsection{One more visit}

We now pass from $H_{i+1}$ to $H_i$. A direct substitution
of the derivative at $-t_i$ would leave a different unknown at
every visit. The next inequality uses only its logarithmic
derivative there and the data at one.

For $0\le i<j$, put $t=t_i$, $w=G(-t)=t_{i+1}^{\ell}$ and
\[
 L=1-(1+t)k_G(-t),\qquad z=1+(p/\alpha)(1+t)L .
\]
The number $L$ is the positive tangent factor of
Lemma~\ref{le:tangent} from $-t$ to $1$. By \eqref{eq:k},
$k\ge k_G(-t)/L$, so $1+(1+t)k\ge1/L$. Together with
\eqref{eq:der} and \eqref{eq:chord} this gives
\begin{equation}\label{eq:L}
 L\ge\frac1{1+(1+t)k},\qquad
 |G'(-t)|\le (p/\alpha)L^2,\qquad w\le z .
\end{equation}
For the last estimate use
$w-1\le(1+t)\sqrt{(p/\alpha)|G'(-t)|}$. The lower chord
bound from $-t$ to $1$ gives
\[
 \frac{\alpha |G'(-t)|}{w}\le
 \frac{\alpha L}{1+t}\left(1-\frac1w\right)
 \le\frac{pL^2}{z}.
\]
Consequently, if $H_{i+1}\le J(t_{i+1})$ for a nonnegative
nondecreasing function $J$, then
\begin{align}
 H_i
 &=1+\gamma t k_G(-t)+\frac{\alpha t |G'(-t)|}{w} H_{i+1}
 \nonumber\\
 &\le 1+\frac{\gamma t(1-L)}{1+t}
        +\frac{ptL^2}{z}J(z^\alpha).
 \label{eq:step}
\end{align}
Indeed the last $q$ steps from $w$ to $t^\ell$ use the
increasing inverse. Its $H$ is $1+\gamma t k_G(-t)$ and
its inverse derivative multiplied by $t^\ell/w$ is
$\alpha t|G'(-t)|/w$ by \eqref{eq:jet}. This gives the
equality by \eqref{eq:split}. For the inequality we used
$t_{i+1}=w^\alpha\le z^\alpha$ and $J\ge0$.

\section{Space for a landing}\label{sec:space}

A lower bound on $H_C$ makes the inverse $G$ cover a certain
distance in going from $1$ to $-1$ and back to $t_1$. How much
space does this leave for the initial point of a landing? We
will need the answer also for cycles for which we know only
$H_C>0$. Here and below we use (i) for cycles of period at most
$m$. We retain the notation of Section~\ref{sec:partner} for
negative cycles, with their minimum as unit.

\subsection{Two applications of the tangent estimate}

We first note that
\begin{equation}\label{eq:power}
 (1+d)^\alpha\ge1+\frac{\alpha d}{1+\delta d/2}
 \qquad(d\ge0).
\end{equation}
Indeed the concavity bound $(1+s)^{\delta/2}\le1+\delta s/2$
implies $(1+s)^{-\delta}\ge(1+\delta s/2)^{-2}$, and
integration from $0$ to $d$ after multiplication by $\alpha$
gives \eqref{eq:power}. Recall that $k=k_G(1)=\sigma(1-H_C)$
and $p=|P_C|$. To estimate the next signed argument $G(-t)^\alpha$
by the tangent at $1$, define
\[
 f_k(t)=\left(1+\frac{p}{\alpha}
             \frac{1+t}{1+k(1+t)}\right)^\alpha .
\]

\begin{lemma}[Displacement in two turns]\label{le:gap}
For $1\le t\le b$ we have
\begin{align}
 G(-t)^\alpha&\ge f_k(t)
 \ge 1+\frac{p(1+t)}{1+\sigma(1-H_C+p)(1+t)},\label{eq:grow}\\
 1-G(G(-t)^\alpha)&\ge
 \frac{(p/\alpha)(f_k(t)-1)}{1-k(f_k(t)-1)}.
 \label{eq:shrink}
\end{align}
In particular
\begin{equation}\label{eq:gap}
 1-S\ge 1-G(t_1)\ge
 \frac{2p^2}{1-\delta H_C(1-p)}\ge2p^2 .
\end{equation}
If $k\le k_0$, the first inequality of \eqref{eq:grow} and
inequality \eqref{eq:shrink} hold with $k$ replaced by $k_0$
both in $f_k$ and in the denominator of \eqref{eq:shrink}.
\end{lemma}

\begin{proof}
The tangent at one towards $-t$ gives
\[
 G(-t)-1\ge \frac{p}{\alpha}\frac{1+t}{1+k(1+t)}.
\]
Raise to the power $\alpha$ after adding one, and use
\eqref{eq:power}. This proves \eqref{eq:grow}. For
$w=G(-t)$ apply the tangent at one towards $w^\alpha$
to obtain
\[
 1-G(w^\alpha)\ge
 \frac{p/\alpha}{1/(w^\alpha-1)-k}.
\]
Here $1<w^\alpha\le b$, so the denominator is positive.
Using $w^\alpha\ge f_k(t)$ gives \eqref{eq:shrink}.
For $t=1$ the second bound in \eqref{eq:grow} gives
$f_k(1)-1\ge 2\alpha p/(1-\delta H_C+\delta p)$. Inserting
this in \eqref{eq:shrink} and using $2\alpha k=\delta(1-H_C)$
gives
\[
 1-G(t_1)\ge
 \frac{2p^2}{1-\delta H_C+\delta p-2\alpha pk}
 =\frac{2p^2}{1-\delta H_C(1-p)} .
\]
Here $0<p<1$ and $H_C>0$ by (i). Also $b>t_1$ and $G$ is
decreasing, proving \eqref{eq:gap}.

Increasing $k$ decreases $f_k(t)$. To justify changing $k$
also in the denominator, rearrange the first tangent estimate
to get the first of the following inequalities,
\[
 \frac1{w^\alpha-1}-k
 \le \frac1{w^\alpha-1}-\frac{p/\alpha}{w-1}+\frac1{1+t}
 \le \frac1{f_{k_0}(t)-1}-k_0 .
\]
For the last inequality substitute the lower bound
$w\ge f_{k_0}(t)^\ell$ into the decreasing function
$1/(w^\alpha-1)-(p/\alpha)/(w-1)$. At the lower endpoint
$(p/\alpha)/(f_{k_0}(t)^\ell-1)=k_0+1/(1+t)$.
To check the sign of the derivative multiply it by $(w-1)^2$.
Writing $w=e^{2s}$ and using convexity of $\sinh$ gives
\[
 \frac{\alpha w^{\alpha-1}(w-1)^2}{(w^\alpha-1)^2}
 =\alpha\left(\frac{\sinh s}{\sinh(\alpha s)}\right)^2
 \ge 1/\alpha>p/\alpha .
\]
The bound on the last denominator thus keeps it positive.
\end{proof}

\subsection{Where can a landing start?}

\begin{lemma}[Space for a landing]\label{le:space}
Let $C$ be a cycle of positive minimum and period at most $m$,
assume (i) and use the minimum as unit. If there is a landing
on one, then for a negative cycle we have $G(t_1)\ge0$ and
$p^2\le1/2$. For a positive cycle we have $G_C(-1)\ge0$
and $P_C\le1/2$.

For a negative cycle, suppose that a positive segment $A$
starts at $x\in[0,1)$, ends at $v\in[1,\beta)$ and has
intermediate points above one. They all exceed $v$, and
\begin{equation}\label{eq:space}
 x<S,\qquad G_A(b)\le S .
\end{equation}
\end{lemma}

\begin{proof}
For a negative cycle
every point of $(G(t_1),1)$ goes to $(1,Z)$ in one period
and then below one in another period, without any intermediate
visit to one. This follows from the three intervals in
Section~\ref{sec:partner}. Thus a landing must start at or
to the left of $G(t_1)$, and \eqref{eq:gap} gives $p^2\le1/2$.
For a positive cycle $C$ admitting a landing on one we have
instead $P_C\le1/2$. To see this, the signed inverse extends
to $[-1,1]$ with intermediate points above one as before,
and starts below one at $-1$. If $G_C(-1)<0$, every point
of $[0,1)$ is $G_C(u)$ for some $-1<u<1$. It goes below one
in one period without a visit to one, excluding a landing.
Thus $G_C(-1)\ge0$. By \eqref{eq:chord} from $1$ to $-1$,
\[
 1\ge1-G_C(-1)\ge\frac{2P_C}{1-\delta H_C}.
\]
The denominator is positive by Lemma~\ref{le:tangent} and
at most one by (i).
Indeed $G_C'(1)=P_C/\alpha$ and
$1+2k_{G_C}(1)=(1-\delta H_C)/\alpha$.

Return to a negative cycle and suppose first that $v>1$.
Any intermediate visits to
$(1,\beta)$, read backwards from $v$, have to use the
increasing inverse $y\mapsto G(-y^\alpha)>y$ on this
interval. This last inequality follows by placing $y$
in $[t_i^\ell,t_{i+1}^\ell)$ for some $i\ge0$.
Indeed the image by the increasing inverse is at least
$t_{i+1}^\ell$. Thus all intermediate points exceed $v$.
Starting in $[S,1)$,
the first visit to $[1,\beta]$ is on the decreasing branch
of $F$. All further visits below $\beta$ and at or above
one before dropping below one have to use the increasing
branch, so the orientation to any such visit is negative.
The endpoint $S$ itself leads to $\beta$, whose orbit avoids
$(1,\beta)$. This proves $x<S$. As the terminal value
increases to $\beta$, the intermediate points stay above one
and the initial point stays below one since the orbit of one
avoids $(1,\beta)$. The initial point increases, so it
remains nonnegative. The same argument at every intermediate
terminal value shows that it stays below $S$. Taking the
limit gives \eqref{eq:space}.
If $v=1$, increase the terminal value a little. Since $A$
is positive its initial point increases and remains in
$[0,1)$. We have just proved that the new point is below $S$
and that $G_A(b)\le S$.
\end{proof}

\section{Comparison with a negative cycle}\label{sec:extended}

We prove Proposition~\ref{pr:allcomparison} under its two
hypotheses on the word $A$. Recall that $P_C=-p$, $j$ counts
the visits of $A$ to $(1,\beta)$, and $H_i$ is evaluated on
the prefix ending at $t_i^\ell$. We start with the estimate
on $H_j$ in \eqref{eq:entry} and apply \eqref{eq:step} in
decreasing order of $i$ until we reach $H_0=H_A(1)$. How
much do we lose at each step? The answer depends on $p$.
Define
\begin{equation}\label{eq:cut}
 M_0=\frac{1+\alpha}{h_0},\qquad
 A_0=1-\delta h_0=1-\frac{1-\alpha^2}{M_0},\qquad
 P=\frac{13}{23}.
\end{equation}
The letter $P$ without a subscript in this section is a fixed
number. The first threshold $p=1/M_0$ is where the two terms
of the minimum in \eqref{eq:fullbound} agree. The second,
$p=P$, separates two ways of using the positions of the visits.
\begin{enumerate}
\item If $p\le1/M_0$, we have $H_C\ge (1+\alpha)p$.
A bound depending only on the point of the visit gives
$H_A\le1+\alpha$.
\item If $1/M_0<p\le P$, we have $H_C\ge h_0$ and need
a better bound. We use the position of the first visit in
forward time to get $H_A\le h_0/P$.
\item If $p>1/M_0$ and $p>P$, the point $G(t_2)$ is negative.
This determines the entire word $A$. It consists of two
periods, with the last sign changed in the second one.
\end{enumerate}
We choose $P$ so that the last two estimates overlap.
The middle case can be empty.

\subsection{An estimate independent of the number of visits}

\begin{lemma}[Small inverse multiplier]\label{le:smallp}
If $p\le1/(1+\alpha)$ and $H_C\ge(1+\alpha)p$, then
$H_A\le1+\alpha$ and $pH_A\le H_C$.
\end{lemma}

\begin{proof}
We claim $H_i\le J(t_i)$, where
\[
 J(t)=1+\frac{t}{1+\sigma(1+t)} .
\]
This gives $H_A\le J(1)=1+\alpha$, as needed. The estimate
for $i=j$ follows from \eqref{eq:entry} since $b>1$.

To carry out the induction, suppose $H_{i+1}\le J(t_{i+1})$.
In \eqref{eq:step} keep $t=t_i$ fixed. The variable
$z=1+(p/\alpha)(1+t)L$ varies with $L$. We want to use a
lower bound on $L$, so we first show that the right side of
\eqref{eq:step} decreases with $L$. Using
\[
 \frac{d}{dL}\frac{L^2}z=\frac{L(1+z)}{z^2},\qquad
 L\frac{d}{dL}z^\alpha=\alpha z^\alpha(1-z^{-1}),
\]
we obtain for its derivative multiplied by $(1+t)/t$
\begin{equation}\label{eq:dL}
 -\gamma+\alpha(1-z^{-2})J(z^\alpha)
 +\alpha^2(1-z^{-1})^2 z^\alpha J'(z^\alpha).
\end{equation}
Since
\[
 J(u)+uJ'(u)
 =1+\gamma-\frac{\gamma(1+\sigma)^2}{(1+\sigma(1+u))^2}
 \le 1+\gamma ,
\]
this derivative has the sign of a number at most
$-\gamma+\alpha(1+\gamma)=-\alpha$.

Write $B=(1+\alpha)p$ and set
\[
 U_0=1+\sigma(1+t),\qquad
 U=1+\sigma(1-B)(1+t),\qquad W=1+\frac{p(1+t)}{\alpha U}.
\]
By \eqref{eq:L} and $k\le\sigma(1-B)$ we have
$L\ge1/(1+(1+t)k)\ge1/U$. Replacing $L$ by $1/U$ in the
upper bound in \eqref{eq:step} replaces $z$ by $W$. Thus
\[
 H_i\le 1+\frac{t(1-B)}{U}
       +\frac{pt}{U(U+p(1+t)/\alpha)}J(W^\alpha).
\]
The difference between $J(t)$ and the first two terms is
$t B/(U_0U)$. Thus it remains to prove
\begin{equation}\label{eq:Jineq}
 J(W^\alpha)\le (1+\alpha)\frac{U+p(1+t)/\alpha}{U_0}.
\end{equation}
Put $X=p(1+t)/U_0$. Then $U/U_0=1-\sigma(1+\alpha)X$
and $\sigma X<p\le1/(1+\alpha)$. By concavity of the power,
\[
 W^\alpha-1\le\alpha(W-1)
 =\frac{X}{1-\sigma(1+\alpha)X}.
\]
Subtracting $J(1)$ and using the increase of
$u\mapsto u/(1+\sigma(2+u))$ gives
\begin{align*}
 J(W^\alpha)-(1+\alpha)
 &=\frac{1+\alpha}{2}\,
   \frac{W^\alpha-1}{1+\sigma(1+W^\alpha)}\\
 &\le\frac{1+\alpha}{2}\frac{\alpha X}{1-\sigma X}
 \le (1+\alpha)\frac{1+\alpha^2}{2\alpha}X .
\end{align*}
The last inequality uses $\sigma X\le1/(1+\alpha^2)$.
Since $1/\alpha-\sigma(1+\alpha)=(1+\alpha^2)/(2\alpha)$,
this is \eqref{eq:Jineq}. This proves the claim by induction.
\end{proof}

\subsection{Checking the constants}
All terminating decimals in the estimates stand for exact
rational numbers. Here is one way to check the bounds on logarithms
and exponentials by hand. Write a positive rational as
$2^k y$, with $1\le y<2$, and use, for $s=(y-1)/(y+1)$,
\begin{equation}\label{eq:logseries}
 0\le\log y-2\sum_{i=0}^5\frac{s^{2i+1}}{2i+1}
 \le \frac{2s^{13}}{13(1-s^2)}
 \le\frac{2}{13(1-1/9)3^{13}} .
\end{equation}
This follows by integrating the geometric series for
$2/(1-s^2)$ from zero to $s$. It also applies to $\log 2$.
For $\log(2^ky)$ add $k\log 2$, interchanging the upper and
lower bounds for $\log 2$ when $k<0$. Bounds on exponentials
can then be checked by taking logarithms. For example, to check
$e^{1.696}<5.48$ take $k=2$, $y=137/100$ and $s=37/237$.
The lower sum for $\log y$ plus twice the lower sum for $\log2$
exceeds $1.696$.

\subsection{The choice of the cut}

The next arithmetic lemma contains the checks on the single
constant $P$. We use the first inequality if $j=0$ and the
second if $j\ge1$ in the intermediate range of $p$. The third
will exclude two visits when $p\ge P$ and $H_C\ge h_0$.
The last one will be used in Section~\ref{sec:order}.

\begin{lemma}[Inequalities at the cut]\label{le:cut}
For $0<\alpha<1$ put $w=\alpha^2$, $J=1+4\alpha/3$, and define
\[
 Q(p,\alpha)=2p^2-1+(1-A_0)(1-p)
  +\frac5{16}(1-w)\frac{p}{A_0+2p}+w\frac{p}{A_0+p}.
\]
Then
\begin{align}
 1+\frac{\alpha}{1+\alpha h_0}
 &\le \frac{h_0}{P},\label{eq:cutentry}\\
 (A_0+2P)\big(A_0-P(M_0-1)\big)
 &\ge wP^2 M_0\frac{J}{1+\alpha},\label{eq:cutmedium}\\
 Q(P,\alpha)&>0,\label{eq:cutlarge}\\
 (1-w)\left(1-\frac1{PM_0}\right)&\le\frac1{18}.
 \label{eq:cutlater}
\end{align}
\end{lemma}

\begin{proof}
We have $M_0=7/4+4w/9$ for $0\le w\le9/16$, and $M_0=2$
for $9/16\le w\le1$. In \eqref{eq:cutentry} the right side
minus the left, divided by $1+\alpha$, equals, respectively,
\[
 \frac{567+324\alpha+w(16848-7488\alpha-3328w)}
 {13(16w+63)(52w+36\alpha+63)},\qquad
 \frac{23w-3\alpha-6}{26(w+\alpha+2)}.
\]
In the first numerator $16848-7488\alpha-3328w>0$. The
second numerator increases with $\alpha$ on $[3/4,1]$ and
is positive at $3/4$. For \eqref{eq:cutlater}, subtracting
the left side from $1/18$ on the two intervals gives
\[
 \frac{3744w^2-3698w+981}{234(16w+63)},\qquad
 \frac{27w-14}{234}.
\]
The first numerator has negative discriminant.

To check \eqref{eq:cutmedium} use
\[
 \frac{J}{1+\alpha}=1+\frac{\alpha}{3(1+\alpha)}
 \le E(w):=\frac87+\frac{\max\{0,w-9/16\}}{12}.
\]
Indeed the left side is increasing and its derivative with
respect to $w$ is $1/(6\alpha(1+\alpha)^2)<1/12$ for
$\alpha\ge3/4$. Put
\[
 L=M_0-1+w+PM_0,\qquad N=L+PM_0 .
\]
These are $M_0(A_0+P)$ and $M_0(A_0+2P)$. In
\eqref{eq:cutmedium} replace $J/(1+\alpha)$ by $E(w)$ and
multiply the difference of the two sides by $M_0^2$ to get
$V$ below. For \eqref{eq:cutlarge} multiply $Q(P,\alpha)$
by $M_0NL$ to get $U$. Thus it suffices to check positivity of
\begin{align*}
 V&=N\big(M_0-1+w-PM_0(M_0-1)\big)-wP^2M_0^3 E(w),\\
 U&=\big((2P^2-1)M_0+(1-w)(1-P)\big)NL\\
 &\hspace{12mm}+\tfrac5{16}(1-w)PM_0^2L+wPM_0^2N .
\end{align*}

For clarity we give lower bounds for the coefficients in
increasing powers of $w$. As $w\ge0$, replacing each coefficient
by a lower bound gives a lower bound for the polynomial, even
when the coefficient is negative. For example on the
first interval $L=3/4+7P/4+(13+4P)w/9$ and
$N=L+P(7/4+4w/9)$. The constant coefficient of $V$ is
$(3/4+7P/2)(3/4-21P/16)>0.022$.
\[
\begin{array}{c|c|rrrrr}
 &w&1&w&w^2&w^3&w^4\\ \hline
 V &[0,9/16]&0.022&0.286&-0.207&-0.596&-0.033\\
 U &[0,9/16]&0.005&0.773&-0.520&-0.417&0\\
 V &[9/16,1]&-0.426&0.329&0.787&0&0\\
 U &[9/16,1]&-0.491&2.004&-1.0771&-0.4348&0
\end{array}
\]
The lower polynomials in the first, second and fourth rows are
concave and positive at both endpoints. The third is increasing
and positive at $9/16$. This proves the two remaining inequalities.
\end{proof}

\subsection{Using the position of the first visit}

\begin{lemma}[Intermediate inverse multiplier]\label{le:medium}
If $1/M_0<p\le P$ and $H_C\ge h_0$, then
\begin{equation}\label{eq:medium}
 H_A\le h_0/P<1+\alpha,\qquad pH_A\le H_C .
\end{equation}
\end{lemma}

\begin{proof}
It suffices to prove the first weak inequality. If $j=0$, use
$H_C\ge h_0\ge 4/7>P$ in \eqref{eq:grow} to get
$b-1\ge t_1-1\ge2\alpha p$. Hence
$(1+\sigma)(b-1)\ge(1+\alpha)p>h_0$. By \eqref{eq:entry}
at $t_0=1$ and \eqref{eq:cutentry},
\[
 H_A\le1+\frac{\alpha}{1+\alpha(1+\sigma)(b-1)}
     \le1+\frac{\alpha}{1+\alpha h_0}\le h_0/P .
\]

Suppose $j\ge1$. We will use the position of the last visit
in the list $t_1,\ldots,t_j$ to estimate all the others.
First note that $G(t_j)>0$. This holds if $S\ge0$, since
$t_j<b$. If $S<0$, every point of $[0,1)$ maps to
$(1,\beta)$ by the decreasing branch of $F$, with all
intermediate points above $\beta$. Thus the prefix $B$ of
the corresponding segment up to its first visit has length
$q$ and the signs of $C$. If its terminal point is $v$, we
have $v>t_j^\ell$ and $G(v^\alpha)\ge0$. Since $G$ decreases,
$G(t_j)>G(v^\alpha)\ge0$.

We claim that $H_i\le J:=1+4\alpha/3$ for $0\le i\le j$.
At $i=j$ use \eqref{eq:entry} and $t_j<b$ to get $H_j\le1+\alpha$.
Given the bound at $i+1$, put $t=t_i$ and $a'=k_G(-t)$.
Since $G(t_j)>0$, the lower chord estimate from $-t$ to
$t_j$ gives
\[
 G(-t)>G(-t)-G(t_j)\ge
 \frac{(t+t_j)|G'(-t)|}{1-(t+t_j)a'},\qquad
 \frac{|G'(-t)|}{G(-t)}\le\frac{1}{t+t_j}-a'.
\]
Use $H_{i+1}\le J$ in the equality of \eqref{eq:step}.
Since $t/(t+t_j)\le1/2$ and $\alpha=\delta\gamma/2$, we get
\[
 H_i\le 1+\frac{\alpha J}{2}
        +(1-\delta J/2)\gamma t a'.
\]
The last coefficient is positive since $\delta J<2$.
If $H_C\ge1$, then $a'\le k\le0$. Otherwise $k>0$ and
the tangent from one to $t_j$ gives
\[
 1>1-G(t_j)\ge\frac{(p/\alpha)(t_j-1)}{1-k(t_j-1)}
               \ge (p/\alpha)(t_j-1).
\]
Thus $t_j<1+\alpha/p\le1+2\alpha$ since $p>1/M_0\ge1/2$.
From \eqref{eq:k} between $-t$ and $1$ we have
$a'\le k/(1+(1+t)k)$. Using $H_C\ge D$ we get in both cases
\[
 \gamma t a'\le
 \frac{t(1-H_C)}{1+\sigma(1-H_C)(1+t)}
 \le V:=\frac{\alpha\delta(1+2\alpha)}{1+\alpha-\alpha^2+\alpha^3}.
\]
Here, if $H_C<1$, the fraction increases with $t$ and
with $1-H_C$. Substitute $t=1+2\alpha$ and $1-H_C=\delta/2$
to get $V$. If $H_C\ge1$ the fraction is already nonpositive.
It remains to check $1+\alpha J/2+(1-\delta J/2)V\le J$,
or equivalently
\[
 \frac{2(1+V)}{2-\alpha+\delta V}
 =1+\alpha+\frac{\alpha^2(1+\alpha)^2\delta}
                     {2+\alpha\delta^2(\alpha+2)}
 \le J .
\]
Indeed the maximum of $\alpha(1+\alpha)^2\delta$ occurs at
$(1+\sqrt{17})/8<2/3$, so it is at most
$(5/3)\max_{[0,1]}\alpha(1-\alpha^2)=10/(9\sqrt3)<2/3$.

We now use the estimate on $H_1$ in \eqref{eq:step} at $t=1$.
The derivative \eqref{eq:dL} for the constant $J$ is negative
since $\delta J<2$. By \eqref{eq:L}, $L\ge\alpha/A_0$.
Substitute this lower bound and then use the increase of
$p/(A_0+2p)$ to get
\begin{align*}
 H_A&\le1+\frac{\alpha(1-h_0)}{A_0}
             +\frac{\alpha^2 P J}{A_0(A_0+2P)}\\
    &=1+\alpha-\frac{\alpha^2}{A_0}
               \left(h_0-\frac{P J}{A_0+2P}\right).
\end{align*}
Multiply the inequality between this last expression and
$h_0/P$ by $A_0P(A_0+2P)/h_0$. Using
$A_0M_0-\alpha^2=M_0-1$ gives precisely \eqref{eq:cutmedium}.
\end{proof}

\subsection{How many visits are possible?}

The inequalities $G(t_1)\ge0$ and $G(t_2)\ge0$ restrict how
large $p$ can be. In either case \eqref{eq:shrink} gives an
upper bound on a power. To see what we gain when the exponent
is strictly less than one, we first prove a scalar inequality.

\begin{lemma}[A power estimate]\label{le:coth}
For $W\ge3/2$, $W\ge2\alpha$, put
$z=\operatorname{arctanh}(\alpha/W)/\alpha$. Then
\[
 W\coth z\ge W^2+\frac5{16}(1-\alpha^2).
\]
\end{lemma}

\begin{proof}
We have $0<z\le 4/(3W)<1$, by integrating the derivative
of $\operatorname{arctanh}$ up to $\alpha/W\le1/2$.
Put $w(t)=t\coth t$, with $w(0)=1$. We claim
\[
 w'(t)\ge\frac{2t}{3+2t^2/5}\qquad(t>0).
\]
In fact this is equivalent to
$(3+2t^2/5)(\sinh(2t)-2t)\ge 2t(\cosh(2t)-1)$.
For degree three the coefficients agree. For degree $2n+1$
with $n\ge2$ the ratio of the coefficients on the left
and right is $3/(2n+1)+n/5\ge1$, since after subtracting
one the numerator over $5(2n+1)$ is $(n-2)(2n-5)$.
The series converge absolutely. Now for $0\le y<z$,
integration with $s=t^2$ and convexity of $s\mapsto1/(3+2s/5)$ give
\[
 \frac{w(z)-w(y)}{z^2-y^2}
 \ge\frac{1}{z^2-y^2}\int_{y^2}^{z^2}\frac{ds}{3+2s/5}
 \ge\frac1{3+(z^2+y^2)/5}.
\]
Applying this bound between $0$ and $y\le1$ gives
$w(y)\ge1+y^2/4$. Take $y=\alpha z$ and use
$\tanh y=\alpha/W$, so that $w(y)=Wz$. Then
\[
 \frac{W\coth z-W^2}{1-\alpha^2}
 =w(y)\frac{w(z)-w(y)}{z^2-y^2}
 \ge\frac{1+y^2/4}{3+(z^2+y^2)/5}\ge\frac5{16}.
\]
\end{proof}

\begin{lemma}[Large inverse multiplier]\label{le:force}
Suppose a negative cycle $C$ has $p\ge P$ and $H_C\ge h_0$.
Then $G(t_2)<0$ and $S<0$. If $G(t_1)\ge0$, we have
\begin{equation}\label{eq:firstexclude}
  2p^2-1+(1-A_0)(1-p)+\frac5{16}(1-\alpha^2)
             \frac{p}{A_0+2p}\le0 .
\end{equation}
Under the additional hypotheses on $A$ of
Proposition~\ref{pr:allcomparison} we have
\[
              j=1,\qquad A=C\overline C,\qquad G(t_1)>0 .
\]
\end{lemma}
\begin{proof}
We will derive a necessary inequality for $G(t_i)\ge0$, first
with $i=1$ and then with $i=2$. Write $k_0=\sigma(1-h_0)$,
$W=A_0+2p$ and $f=f_{k_0}$ as in Section~\ref{sec:space}.
Since $M_0\ge7/4$ and $h_0\le1$, we have
$A_0=1-(1-\alpha^2)/M_0\ge3/7$ and $A_0\ge\alpha$.
Thus $W\ge3/7+2P>3/2$ and $W\ge2\alpha$.
If $G(t_i)\ge0$, use \eqref{eq:shrink} at $t=t_{i-1}$ with
$k\le k_0$. As the left side is at most one, we obtain
$(p/\alpha+k_0)(f(t)-1)\le1$, or
\[
 f(t)\le1+\frac1{p/\alpha+k_0}
       =\frac{W+\alpha}{W-\alpha}.
\]
Put $z=\operatorname{arctanh}(\alpha/W)/\alpha$. Raising the
last display to the power $1/\alpha$ and subtracting one gives
\[
 \frac{p}{\alpha}\frac{1+t}{1+k_0(1+t)}\le e^{2z}-1.
\]
Since $2/(e^{2z}-1)=\coth z-1$, it follows that
\[
 p(\coth z-1)\le
 \delta(1-h_0)+\frac{2\alpha}{1+t}
 = A_0-\alpha\frac{t-1}{t+1}.
\]
By Lemma~\ref{le:coth} we can replace $\coth z$ on the left
by $W+5(1-\alpha^2)/(16W)$. Using
$p(W-1)-A_0=2p^2-1+(1-A_0)(1-p)$, we obtain
\[
 2p^2-1+(1-A_0)(1-p)+
 \frac5{16}(1-\alpha^2)\frac p{A_0+2p}
 +\alpha\frac{t-1}{t+1}\le0 .
\]
For $i=1$ we have $t=1$, which gives \eqref{eq:firstexclude}.
For $i=2$ we have
$t=t_1\ge f(1)=(1+2p/A_0)^\alpha$ by \eqref{eq:grow}.
By the concavity of $\tanh$ on $[0,\infty)$,
\[
 \frac{t-1}{t+1}\ge
 \tanh\left(\frac{\alpha}{2}\log(1+2p/A_0)\right)
 \ge\alpha\frac{p}{A_0+p}.
\]
We would obtain
\begin{equation}\label{eq:twoexclusion}
                       Q(p,\alpha)\le0 .
\end{equation}
But $Q(P,\alpha)>0$ by \eqref{eq:cutlarge} and $Q$ increases
for $p\ge P$, since $4p-(1-A_0)>0$ and both fractions
increase. Thus $G(t_2)<0$ and $S=G(b)<0$.

Now suppose $A$ is given. Every point of $[0,1)$ follows the
decreasing branch of $F$ into $(1,\beta)$ with intermediate
points above $\beta$. This applies to the segment from
$[0,1)$ to $(1,Z)$ in our hypotheses. Its prefix ending
at the first visit to $(1,\beta)$ must have length $q$
and the signs of $C$. By Section~\ref{sec:partner} this prefix ends above
$t_j^\ell$ and starts at a nonnegative point. Thus $G(t_j)>0$.
We cannot have $j=0$ since then $A$ would start at $G(1)=1$.
As $G(t_2)<0$, we conclude that $j=1$, so $A=C\overline C$.
\end{proof}

\subsection{The numerical consequence of the first visit}

When $A=C\overline C$, the estimate on $H_A$ will involve
two fractions. We prove separately the inequality we need
for their sum. This is where it is important to use
\eqref{eq:firstexclude} even though we already know
$p<1/\sqrt2$.

\begin{lemma}[One visit]\label{le:onevisit}
Suppose $0<p<1$ satisfies \eqref{eq:firstexclude}. For
$h_0\le h\le1$ set $R=1-\delta h$ and $e_h=(1-h)/h$. Then
\begin{equation}\label{eq:targeth}
 \frac1p+\frac{\alpha^2}2
 \left(\frac{1+\alpha e_h}{R}+\frac{1-\alpha e_h}{R+2p}\right)
 -\frac{1+\alpha}h\ge0.
\end{equation}
\end{lemma}

\begin{proof}
The left side increases with $h$. Both numerators are positive since $h\ge D$
and $R$ decreases. The remaining terms in the derivative give
\[
 \frac1{h^2}\left(1+\alpha-\frac{\alpha^3}2
     \left(\frac1R-\frac1{R+2p}\right)\right)>0
\]
since $R\ge\alpha$. Thus take $h=h_0$ in \eqref{eq:targeth}.

Write $w=\alpha^2$ and $u=1-w$. Multiplying by $pA_0$,
using $A_0 M_0-w=M_0-1$ and collecting the two fractions,
we see that it suffices to prove
\[
 A_0\ge (M_0-1)p+
          \frac{w(1-\alpha e_{h_0})p^2}{A_0+2p}.
\]
The right side increases with $p$. We will bound both terms
at a single rational function $\rho$ which lies above every
$p$ allowed by \eqref{eq:firstexclude}. More precisely we use
\[
        p<\rho:=\frac{8+9w}{14+10w},\qquad
        \alpha e_{h_0}\ge wu/4 .
\]
For the latter inequality, if $\alpha\le3/4$, then $h_0\le7/8$
by differentiation of $(1+\alpha)/(7/4+4\alpha^2/9)$.
Thus $\alpha e_{h_0}\ge\alpha/7\ge wu/4$, since
$\alpha(1-\alpha^2)\le 2/(3\sqrt3)<4/7$.
If $\alpha\ge3/4$, we have
$\alpha e_{h_0}=\alpha u/(1+\alpha)^2\ge wu/4$.

We explain how to check the choice of $\rho$. By
\eqref{eq:firstexclude} it suffices to prove
\begin{align*}
 2\rho^2-(1-A_0)\rho-A_0+\frac{5u\rho}{16(A_0+2\rho)}&>0,\\
 A_0-(M_0-1)\rho-\frac{w(1-wu/4)\rho^2}{A_0+2\rho}&\ge0 .
\end{align*}
Indeed the first expression increases for $\rho\ge1/2$,
so the first inequality gives $p<\rho$. The second then gives
the desired estimate.

Put $B=8+9w$, $E=14+10w$, $L=M_0-1+w=M_0 A_0$ and
$N=LE+2M_0B$. Multiplying by $M_0E^2N$ and $M_0EN$,
respectively, gives the polynomials
\begin{align*}
 F_1&=(2M_0B^2-uBE-LE^2)N+\tfrac5{16}uM_0^2BE^2,\\
 F_2&=(LE-M_0(M_0-1)B)N-w(1-wu/4)M_0^2 B^2.
\end{align*}
For $0<w\le9/16$ substitute $M_0=7/4+4w/9$ and round each
coefficient down to an integer. This gives
\begin{align*}
 F_1&\ge153-238w-49w^2+776w^3+w^4(163-193w-56w^2),\\
 F_2/w&\ge74+84w-120w^2-223w^3-139w^4-35w^5-4w^6 .
\end{align*}
For example the first two coefficients of $F_1$ are $1225/8$
and $-15211/64$. At $9/16$ the two decreasing quadratics
in the first line have values $927/256$ and $1175/32$.
The second line is concave and positive at both endpoints.
For $9/16\le w\le1$ substitute $M_0=2$ to obtain
\begin{align*}
 F_1&=-432+201w+1745w^2+175w^3-1125w^4-100w^5,\\
 F_2&=(2+2w-w^2)(81w^3+125w^2-4w-46).
\end{align*}
Here $F_1''$ is negative and decreasing, and $F_1$ is positive at
both endpoints. The cubic in $F_2$ is increasing and its value
at $9/16$ is $23417/4096$. This proves the two inequalities.
\end{proof}

\subsection{End of the comparison}

\begin{proof}[Proof of Proposition~\ref{pr:allcomparison}]
If $p\le1/M_0$, then $p\le1/(1+\alpha)$ and we use
Lemma~\ref{le:smallp}. If $1/M_0<p\le P$, apply
Lemma~\ref{le:medium}. We are left with $p>P$, $p>1/M_0$
and $H_C\ge h_0$.
By Lemma~\ref{le:force} there is just one intermediate visit,
$A=C\overline C$, and $G(t_1)>0$. In particular the first
prefix is $C$ evaluated at $t_1^\ell$, so that
$H_1=1-\gamma t_1 k_G(t_1)$.

We first consider $H_C\ge1$. Put $u=t_1$, $w=u^\ell$ and
$a'=k_G(-1)\le k\le0$. Since $G(u)>0$ and $G(-1)=w$,
the lower chord estimate and \eqref{eq:k} from $-1$ to $u$ give
\[
 \frac{|G'(-1)|}{w}\le\frac1{1+u}-a',\qquad
 H_1=1-\gamma u k_G(u)
 \le1-\frac{\gamma u a'}{1-(1+u)a'} .
\]
The second upper bound is positive. Substituting both in
the equality in \eqref{eq:step} gives
\[
 H_A\le1+\frac{\alpha}{1+u}
  +a'\left(\gamma\left(1-\frac{\alpha u}{1+u}\right)-\alpha\right)
 \le1+\frac{\alpha}{1+u}
\]
since $\gamma(1-\alpha)-\alpha=\alpha$. Now $u\ge1+2\alpha p$
by \eqref{eq:grow} and $p<1/\sqrt2$ by $G(u)>0$ and
\eqref{eq:gap}. Thus $H_A<1+\alpha$ and
\[
 pH_A\le p+\frac{p\alpha}{2+2\alpha p}
 \le p+\frac p{2+2p}<1 .
\]

Suppose now $h_0\le h=H_C<1$.
Put $R=1-\delta h$. By \eqref{eq:grow},
\[
 t_1\ge 1+\frac{2\alpha p}{R+\delta p}\ge1+\alpha,
\]
since $R\le (1+\alpha^2)/2\le(1+\alpha)p$.
As the prefix has the signs of $C$, \eqref{eq:k} gives
\[
 H_1\le1-\frac{(1-h)t_1}{1-k(t_1-1)}\le h-\alpha(1-h).
\]
The last bound is positive since $h\ge D$, and is at most one.
Use this constant bound in \eqref{eq:step} at $t=1$,
with $L$ replaced by $1/(1+2k)=\alpha/R$ by \eqref{eq:dL}.
This gives
\begin{align}
 H_A&\le1+\frac{\alpha(1-h)}R
      +\frac{\alpha^2 p}{R(R+2p)}(h-\alpha(1-h))
 \nonumber\\
 &=1+\alpha-\frac{\alpha^2h}{R}
         \left(1-\frac{p}{R+2p}\left(1-\frac{\alpha(1-h)}h\right)\right).
 \label{eq:onevisit}
\end{align}
This gives $H_A\le1+\alpha$. To compare with $h/p$,
subtract the last expression from $h/p$ and divide by $h$.
Using
\[
 \frac1R\left(1-\frac p{R+2p}(1-\alpha e_h)\right)
 =\frac12\left(\frac{1+\alpha e_h}{R}
              +\frac{1-\alpha e_h}{R+2p}\right)
\]
we obtain exactly the left side of \eqref{eq:targeth}.
Lemma~\ref{le:force} gives \eqref{eq:firstexclude} since
$G(t_1)>0$. Hence Lemma~\ref{le:onevisit} gives $pH_A\le h$.
\end{proof}

\clearpage
\part{The estimate at a periodic minimum}\label{part:cycles}

We now prove Proposition~\ref{pr:cyclestep}, the remaining step
in the induction of Section~\ref{sec:induction}. Suppose (i)
and (ii) hold. Fix a negative cycle $R$ of period $m$. For
$m=1$ we have $H_R=1>h_0$. Let $m\ge2$ and apply
Lemma~\ref{le:meeting} to the whole cycle $R$ starting at
its minimum. In units of the first meeting we write
\[
              R=AE,\qquad E=C^d,\qquad x=\min R<1.
\]
Here $R=AE$ is an equality of words. The points on the
original cycle and the points at the meeting need not coincide.
The terminal argument distinguishes them. In these units
$P_R=P_R(x)$ and $H_R=H_R(x)$ refer to the cycle, whereas
$P_R(1)$ and $H_R(1)$ refer to the meeting. For the shorter
cycle $C$ we have $P_C=P_C(1)$ and $H_C=H_C(1)$.

We have $g_A(1)<1$, $g_E(1)=1$ and $g_A(g_E(x))=x$.
The sign of $P_E$ is the same at both arguments. Since
$P_R<0$ and $g_E(x)$ is a point of $R$ distinct from its
minimum, we have two possibilities,
\[
\begin{array}{c|c|c|c}
 \text{sign of }P_E &\text{sign of }P_A &g_E(x)&
 \operatorname{sgn}(P_E H_A(1))\\ \hline
 +&-&x<g_E(x)<1&+\\
 -&+&1<g_E(x)&-
\end{array}
\]
In both lines we are looking at the same word at two
terminal points,
\[
 \begin{array}{ccccc}
 x &\xrightarrow{\ A\ }&g_E(x)&\xrightarrow{\ E\ }&x\\
 g_A(1)&\xrightarrow{\ A\ }&1&\xrightarrow{\ E\ }&1 .
 \end{array}
\]
All intermediate points of $A$ in the second display are
above one on both lines. This holds at the meeting, and
decreasing the endpoint of $R$ from one to $x$ cannot cause
a crossing of one by the observation after Lemma~\ref{le:meeting}.
To see the signs in the last column of the table, if $P_E>0$
use the prefix starting at $x$ as a witness for $A$ at one.
If $P_E<0$, we first apply (i) at $g_E(x)$ and then decrease
the terminal point of $A$ to one, as explained in
Section~\ref{sec:record}.
For $P_E>0$ the main point is to compare two preimages of $x$.
For $P_E<0$ both the sign and the size of the difference of two
terms matter. We will first show that, if \eqref{eq:fullbound}
fails, then $P_E<0$ and $d=1$.
We then compare the first meetings of $A$ and $C$. If the
comparison produces another copy of $A$, we repeat it with a
shorter cycle. The main estimate in this repetition will be
independent of the number of copies.

\section{A positive last part}\label{sec:positive}

We prove \eqref{eq:fullbound} when $P_E>0$. Put $v=g_E(x)$.
The signed inverse of $A$ is decreasing, and $g_A(v)=x<v$.
How far can this inverse go if we change the last sign?
We will see that $G_A(-x^\alpha)\le v$. This observation will
give an upper bound on $|P_A(v)|$.

\subsection{The effect of moving the terminal point down}

Write
\[
 \theta=\frac{1-\alpha}{1+\alpha},
 \qquad h(x)=\frac{1-x^\alpha}{1-\theta x^\alpha}\quad(0<x<1).
\]

\begin{lemma}[Transferring a lower bound]\label{le:transfer}
If $H_W(1)\ge0$ on a branch defined between $x$ and $1$, then
\begin{equation}\label{eq:transfer}
              H_W(x)\ge h(x)\ge D(1-x).
\end{equation}
Moreover $h$ decreases, and for $L=\log(1/x)$,
\begin{equation}\label{eq:boundB}
 1-h(x)/D\le x\exp\left(-(1-\alpha^2)L^3/12\right).
\end{equation}
\end{lemma}

\begin{proof}
Put $Y=x^\alpha$ and $k=k_{G_W}$. By \eqref{eq:jet} we have
$k(1)\le\sigma$. Apply \eqref{eq:k} from $Y$ to $1$ to get
\[
 \frac{k(Y)}{1-(1-Y)k(Y)}\le k(1)\le\sigma,
 \qquad k(Y)\le\frac{\sigma}{1+\sigma(1-Y)}.
\]
Since $\gamma\sigma=1$ and $\theta=\sigma/(1+\sigma)$,
\eqref{eq:jet} gives
\[
 H_W(x)\ge 1-\frac{Y}{1+\sigma(1-Y)}
           =\frac{1-Y}{1-\theta Y}=h(x).
\]
The decrease of $h$ follows by differentiation. To prove
the remaining bounds put
\[
 B(s)=1-h(e^{-s})/D
     =\frac{e^{-\alpha s}-\theta}{1-\theta e^{-\alpha s}} .
\]
If $B(L)\le0$ there is nothing to prove. Otherwise
$B(s)>0$ on $[0,L]$. Writing $z=e^{-\alpha s}$ we have
\[
 \begin{aligned}
 -\frac{d}{ds}\log B(s)
 &=\frac{\alpha z(1-\theta^2)}{(z-\theta)(1-\theta z)}\\
 &=\frac{1}{1-(\alpha^{-2}-1)\sinh^2(\alpha s/2)}
 \ge 1+(1-\alpha^2)s^2/4 .
 \end{aligned}
\]
Here $1/(1-u)\ge1+u$ for $0\le u<1$, and $\sinh t\ge t$
for $t\ge0$. Integrating from zero to $L$ proves
\eqref{eq:boundB}, hence also the second inequality
in \eqref{eq:transfer}.
\end{proof}

This explains the two terms in $h_0$. We will separate the
cases $L\le8/3$ and $L>8/3$. We want to use $H_R<h_0$ to
rule out the second case as often as possible. Put
$h_*=h(e^{-8/3})$.
We have $h_0=D$ for $\alpha\ge3/4$ and $h_0\le h_*$ otherwise.
Indeed
\[
 h(e^{-L})=\frac{1+\alpha}{1+a_L},\qquad
 a_L=\alpha\coth(\alpha L/2)\le 2/L+\alpha^2 L/6 .
\]
The last bound follows from $\coth u\le 1/u+u/3$ for $u>0$.
To see this, differentiate $(1+u^2/3)\sinh u-u\cosh u$.
Its derivative is $u(u\cosh u-\sinh u)/3\ge0$.
Now take $L=8/3$.

\subsection{The order of the two preimages}

Take $Y=x^\alpha$, $V=v^\alpha$. Suppose $P_E>0$.
Then $x<v<1$ by the least period of $R$ and the increase
of $G_E$. All intermediate points of $A$ on the original
cycle exceed one, since they cannot cross one before the
meeting. Thus the original prefix is a witness for $A$
at the meeting, where $H_A(1)>0$ by (i).
Also $H_E(1)>0$ by (i) on $C$ and \eqref{eq:turns}.
Put
\[
 H_1=H_A(v),\qquad H_2=H_E(x),\qquad d_0=P_E(x)x/v .
\]
By \eqref{eq:transfer} and \eqref{eq:split},
\begin{equation}\label{eq:pieces}
 H_1\ge h(v),\qquad H_2\ge h(x),\qquad H_R=H_2+d_0 H_1 .
\end{equation}
Here $d_0$ is the derivative of the inverse of $E$ in
logarithmic coordinates at $\log x$. In particular $d_0>0$.

\begin{lemma}[Order of the preimages]\label{le:otherprefix}
In the above situation $G_A$ extends to $[-1,V]$ and
\[
            G_A(-1)\le1,\qquad G_A(-Y)\le v .
\]
\end{lemma}

\begin{proof}
Note that $G_A$ extends to $-1$ with $G_A(-1)\le1$.
Indeed, for signed arguments of modulus less than one no
intermediate point or initial point can cross one, since
the orbit of one never goes below one.
Suppose $G_A(-Y)>v$. Since $G_A(V)=x<v$, there is a
$u\in(-Y,V)$ with $G_A(u)=v$. The corresponding segment
starts at $v$, ends at $|u|^\ell<v$ and has intermediate
points above one. As $x$ is the minimum of the orbit of $v$,
we have $|u|^\ell\ge x$, so $|u|\ge Y$. Since $u>-Y$, we
must have $u\ge Y$. Thus the segment uses the original last
sign of $A$ and has negative orientation.

This segment is a prefix of $E$ on the original cycle. Indeed,
if $|A|>|E|$, the point $x<1$ reached after $|E|$ steps from
$v$ would be intermediate. But every nonempty prefix of $E$
ending below one there has positive orientation. This holds for
$E$ itself. For a proper prefix write $E=BU$ temporarily, with
$B$ the prefix and $U$ the remaining word. Then $g_U(x)<1$ by
hypothesis and $g_U(1)\ge1$ since at the meeting all points
of $E$ are at least one. Thus $g_U$ is increasing. Since $E$
is positive so is $B$, a contradiction. This proves $G_A(-Y)\le v$.
\end{proof}

\subsection{Bounds in terms of the two distances}

Let $s=\log(v/x)$, $t=\log(1/v)$ and $L=s+t=\log(1/x)$.
These are the two distances from $x$ to $v$ and from $v$ to
the meeting in logarithmic coordinates. Apply the lower
chord estimate from $Y$ to $1$ on $G_E$. Since $G_E(Y)=v$
and $G_E(1)=1$, it gives
\[
 G_E'(Y)\le(1-v)\left(\frac1{1-Y}-k_{G_E}(Y)\right).
\]
Substitute $\gamma Y k_{G_E}(Y)=1-H_2$ and
$d_0=\alpha YG_E'(Y)/v$. Using $a_L=\alpha(1+Y)/(1-Y)$ gives
\begin{equation}\label{eq:dm}
 d_0\le \frac{1-v}v\left(
 \frac{\alpha Y}{1-Y}-\frac{\delta}{2}(1-H_2)\right)
 =\frac{e^t-1}2(a_L-1+\delta H_2).
\end{equation}
It will be convenient to write this as
\begin{equation}\label{eq:Wpositive}
 \frac{H_2}{D d_0}\ge\frac{W}{e^t-1},\qquad
 W=\frac{2 H_2}{D(a_L-1+\delta H_2)} .
\end{equation}
In particular $a_L-1+\delta H_2>0$.
For the prefix we have, for $r=1$ and $r=Y$,
\begin{equation}\label{eq:twoends}
 |P_A(v)|\le\frac{G_A(-r)-x}{v}
        \left(\frac{\alpha V}{V+r}+\frac\delta2(1-H_1)\right).
\end{equation}
Indeed apply the same tangent estimate at $V$ towards $-r$,
multiply by $\alpha V/v$ and use \eqref{eq:jet}.

\begin{lemma}[The distance to the meeting]\label{le:longpositive}
If \eqref{eq:fullbound} fails and $P_E>0$, then $L\le8/3$.
\end{lemma}
\begin{proof}
Suppose $L>8/3$. Since $h_*<h(x)\le H_2<H_R<h_0$,
necessarily $\alpha\ge3/4$ and $h_0=D$. Since $h(x)<D$, we have
$a_L>1$, so using $H_2\ge h(x)$ gives
\[
 \frac4W=(1-\alpha^2)+\frac{(1+\alpha)(a_L-1)}{H_2}
 \le a_L^2-\alpha^2 .
\]
Use $r=1$ in \eqref{eq:twoends}, $G_A(-1)\le1$
and $H_1\ge h(v)$ to obtain
\begin{align*}
 |P_A(v)|&\le\frac{1-x}v
 \left(\frac{\alpha V}{1+V}+\frac\delta2(1-H_1)\right)
 \le\frac{1-x}{2v}\omega(v),\\
 \omega(v)&=\frac{4\alpha V}{(1+V)(1+\alpha-\delta V)} .
\end{align*}
Since $|P_R|=d_0(v/x)|P_A(v)|$ and $H_R<2D|P_R|$,
we have $H_R<Dd_0(1-x)\omega(v)/x$.
On the other hand, by \eqref{eq:pieces} and $H_R<D$,
\[
 d_0 h(v)\le H_R-H_2\le H_R-h(x)<H_R(1-h(x)/D).
\]
Substituting the upper bound on $H_R$ and cancelling $d_0$
gives
\[
 \frac{\sinh(\alpha t)}{\alpha}
 =\frac{h(v)}{D\omega(v)}
 <\frac{1-x}x(1-h(x)/D)
 \le(1-x)e^{-(1-\alpha^2)L^3/12}
\]
by \eqref{eq:boundB}. In particular $t<1$.

On the other hand $2/\omega(v)=1+\cosh(\alpha t)+
\sinh(\alpha t)/\alpha$, so $\omega(v)\le2/(1+e^{\alpha t})$.
By integration, $e^t-1\le e^{\delta t}(e^{\alpha t}-1)/\alpha$.
Thus $\omega(v)(e^t-1)\le e^{\delta t}\sinh(\alpha t)/\alpha$,
using $2(e^u-1)/(1+e^u)\le\sinh u$. Combining the upper bound
on $H_R$ with \eqref{eq:Wpositive} yields
\begin{align*}
 1&<\frac{(1-x)\omega(v)(e^t-1)}{xW}\\
 &\le e^{\delta t-(1-\alpha^2)L^3/12}
     \left(\frac{\alpha\sinh(L/2)}{\sinh(\alpha L/2)}\right)^2\\
 &\le e^{\delta t-(1-\alpha^2)L^2(L-1)/12}.
\end{align*}
In the second line we used $(1-x)^2/x=4\sinh^2(L/2)$ and
$4/W\le a_L^2-\alpha^2=\alpha^2/\sinh^2(\alpha L/2)$.
For the last line note that
\[
 \log\frac{\alpha\sinh(L/2)}{\sinh(\alpha L/2)}
 =\int_{\alpha L/2}^{L/2}(\coth u-1/u)\,du
 \le (1-\alpha^2)L^2/24 .
\]
The last exponent is negative. Indeed $t<1$ whereas
$(1+\alpha)L^2(L-1)/12>(7/4)(8/3)^2(5/3)/12>1$.
This proves the reduction.
\end{proof}

\begin{proposition}[Positive last part]\label{pr:positive}
Under (i), if $P_E>0$ at the first meeting of the negative
cycle $R$ of period $m\ge2$, then \eqref{eq:fullbound} holds.
\end{proposition}

\begin{proof}
Suppose \eqref{eq:fullbound} fails. We have $L\le8/3$
by Lemma~\ref{le:longpositive}. This time take $r=Y$ in
\eqref{eq:twoends} and use $G_A(-Y)\le v$ to get
\begin{align}
 |P_A(v)|
 &\le (1-e^{-s})\left(
 \frac{\alpha}{1+e^{-\alpha s}}+\frac{\delta}{2}(1-H_1)\right)
 \nonumber\\
 &=\frac{1-e^{-s}}2
       \left(1+\alpha\tanh(\alpha s/2)-\delta H_1\right).
 \label{eq:betterA}
\end{align}
We have
$|P_R|=e^s d_0|P_A(v)|$ and $H_R=H_2+d_0 H_1$.
Divide $H_R<(1+\alpha)|P_R|$ by $D d_0$ and use
\eqref{eq:betterA} to obtain
\[
 \frac{H_2}{D d_0}
 <(e^s-1)\left(1+\alpha\tanh(\alpha s/2)-\delta H_1\right)
       -H_1/D .
\]
Multiplying by $e^t-1$ and applying \eqref{eq:Wpositive}
we obtain
\begin{equation}\label{eq:mainplus}
 W+t^2<
 (e^s-1)(e^t-1)
 \left(1+\alpha\tanh(\alpha s/2)
             -\frac{1-\alpha^2}{2}(1-e^{-t})\right).
\end{equation}
Here we used $H_1\ge h(v)\ge D(1-e^{-t})$ and
$(e^t-1)(1-e^{-t})=2(\cosh t-1)\ge t^2$.

We finish by proving that this strict inequality cannot hold
on $s+t\le8/3$. First we will reduce it to a single line
$s+t=8/3$, then to an inequality for a quadratic polynomial.

\subsubsection*{Reduction to $L=8/3$}
Put $L_0=8/3$ and $w=\alpha^2$. We replace $W$ by a lower
bound $W_1(L)$ depending only on $L$ and the order. Indeed,
\begin{align*}
 \frac4W&=1-w+\frac{(1+\alpha)(a_L-1)}{H_2}\\
 &\le\frac4{W_1(L)}:=
 \begin{cases}
 a_L^2-w,& a_L\ge1,\\
 1-w+(a_L-1)(1+a_{L_0}),& a_L<1.
 \end{cases}
\end{align*}
For $a_L\ge1$ we used $H_2\ge h(x)$. For $a_L<1$,
$H_R>h(x)>D$ implies $h_0>D$, so that $H_2<h_0\le h_*$.
The second expression on the right is
$a_L^2-w+(1-a_L)(a_L-a_{L_0})\ge a_L^2-w>0$. Thus, using
$-a_L'=(a_L^2-w)/2$, we get
\[
 \frac{d}{dL}\log W_1(L)
 \le\begin{cases}a_L,&a_L>1,\\(1+a_{L_0})/2,&a_L<1.\end{cases}
\]

We have now eliminated $H_2$. In the resulting numerical
inequality, exchanging $s$ and $t$ if $s<t$ increases the
right side of \eqref{eq:mainplus} and decreases $W_1(L)+t^2$.
Thus we can take $s\ge t$. Write
\[
       \xi=(s-t)/L,\qquad s=L(1+\xi)/2,\qquad t=L(1-\xi)/2.
\]
Here $0\le \xi<1$ measures the relative difference of the two
lengths.

Fix $\xi$ and increase $L$ to $L_0$. We claim the ratio of
the right side of \eqref{eq:mainplus} to $W_1(L)+t^2$ is
nondecreasing. Indeed, since $ds/dL=s/L$ and $dt/dL=t/L$,
\[
 \frac{d}{dL}\log\big((e^s-1)(e^t-1)\big)
 =\frac12+\frac{s\coth(s/2)+t\coth(t/2)}{2L}
 \ge\frac12+\frac2L .
\]
The factor in parentheses in \eqref{eq:mainplus} is at least
$e^{-t}$ and its derivative is at least $-(1-w)e^{-t}/4$
since $t/L\le1/2$. The logarithmic derivative of the whole
numerator is therefore at least
\[
 \frac12+\frac2L-\frac{1-w}4\ge\max\{1,a_L\},
\]
where we used $a_L\le 2/L+wL/6$ and $L\le8/3$.
This bounds $(\log W_1)'$ from above since $a_{L_0}\le a_L$.
It also bounds $(\log t^2)'=2/L$ from above. The logarithmic
derivative of the sum is a weighted average of these two
derivatives. This proves the claim on each side of $a_L=1$,
and $W_1$ is continuous there.

\subsubsection*{A quadratic inequality on the last line}
At $L=L_0$ we have
$W_1(L_0)=(2\sinh(\alpha L_0/2)/\alpha)^2$ and
\begin{align*}
 \frac{(e^s-1)(e^t-1)}{L^2}
 &=\frac{(e^{L/2}-1)^2-2e^{L/2}(\cosh(L\xi/2)-1)}{L^2}\\
 &\le\frac{(e^{L/2}-1)^2}{L^2}-\frac{e^{L/2}}4 \xi^2 .
\end{align*}
We have $t\ge1-\xi$, hence $1-e^{-t}\ge(5/8)(1-\xi)$ by concavity.
The positive term with $\tanh$ is at most
$\alpha\tanh(2\alpha(1+\xi)/3)$. By the tangent at $2\alpha/3$
this is bounded above by
\[
 \frac{2w}3-\frac{2w^2}{27}
 +\frac{2w}3\left(1-\frac{4w}{13}\right)\xi .
\]
Indeed $\tanh u\le u-u^3/4$ for $0\le u\le2/3$.
To see this, integrate $(\tanh u)'=1-\tanh^2u$ first
using $\tanh u\le u$, then $\tanh u\ge u-u^3/3$. This gives
$\tanh u\le u-u^3/3+2u^5/15$ on this interval.
For the slope use $1/\cosh^2 u\le1/(1+u^2)$.
Thus the parentheses in \eqref{eq:mainplus} are bounded by
\[
 A(w)+\frac{47}{100}\xi,\qquad
 A(w)=\frac{11}{16}+\frac{47}{48}w-\frac{2}{27}w^2 ,
\]
since $5/16+17w/48-8w^2/39<47/100$ by completing the square.

The exponential bounds $3.76<e^{4/3}<3.795$ and
$8/3<e<49/18$ used here follow by summing the exponential
series through degree seven and bounding the tail from
degree eight by a geometric series of ratio $4/27$.
At $L=L_0$ the product of exponentials divided by $L^2$
is therefore at most $1.1-0.94\xi^2$. The series for $\cosh$
gives $W_1(L_0)/L_0^2\ge1+16w/27+0.14w^2$.
The reduction above now gives
\[
 1+\frac{16}{27}w+0.14w^2+\frac{(1-\xi)^2}{4}
 <(1.1-0.94\xi^2)(A(w)+0.47\xi).
\]
Subtract the right side and drop the positive cubic term.
The difference is at least
\[
 \left(1.25+\frac{16}{27}w+0.14w^2-1.1 A(w)\right)
 -1.017\xi+(0.25+0.94 A(w))\xi^2 .
\]
The constant coefficient decreases and the quadratic
coefficient increases on $[0,1]$. On $[0,1/2]$ these
coefficients exceed $0.30$ and $0.89$, respectively.
On $[1/2,1]$ they exceed $0.23$ and $1.30$.
Both lower quadratics have negative discriminant and
positive leading coefficient, a contradiction.
\end{proof}

\section{A positive prefix}\label{sec:record}

Suppose, for the rest of the proof of Proposition~\ref{pr:cyclestep},
that the bound \eqref{eq:fullbound} fails at $R$. Thus
\[
            H_R<h_0,\qquad H_R<(1+\alpha)|P_R| .
\]
We will prove that the inverse of its prefix $A$ sends zero
to a negative point. This will allow us to compare the inverse
with the diagonal. We will also estimate how far below one
it starts at the meeting.

\subsection{What we know about the shorter cycle}

By Proposition~\ref{pr:positive} the decomposition at the meeting
is $R=AE$ with $P_E<0$. Thus $E=C^d$ for a negative cycle
$C$ and an odd $d$, and $A$ is positive. In units of the
meeting, write $Y=x^\alpha$ and $v=G_E(Y)$. For this cycle $C$
we use the notation from Section~\ref{sec:partner},
\[
 G=G_C,\quad p=-P_C,\quad Z=G(-1),\quad
 \beta=b^\ell=G(-b),\qquad S=G(b).
\]
Since $d$ is odd, $1<v<Z$ as in Lemma~\ref{le:signstep}.
Indeed for $d=1$ this follows from $0<Y<1$. For $d>1$
the increasing inverse of the last $d-1$ turns takes $x$
to a point in $(0,1)$, to which we apply the decreasing
inverse of the first turn.
The original prefix takes $x$ to $v$ with all intermediate
points above one. Lemma~\ref{le:space} gives
\[
                  0<x<S,\qquad G_A(b)\le S.
\]
It also gives that the intermediate points exceed $v$.
So (i) applied with the segment itself as witness gives
$H_A(v)>0$, and by \eqref{eq:dec}, $H_A(1)>0$.

Since $C$ has period less than $m$, (ii) gives
\eqref{eq:fullbound} for $C$. We can apply
Proposition~\ref{pr:allcomparison}, using the original prefix
as the second segment. In addition $p<\max\{1/M_0,P\}$.
Otherwise $H_C\ge h_0$ and Lemma~\ref{le:force} would give
$S<0$. As $1/M_0\le4/7$ and $P<4/7\le h_0$, we have
\begin{equation}\label{eq:indhyp}
 p<4/7,\qquad H_C\ge p,\qquad 0<H_A(1)\le1+\alpha,
 \qquad H_C\ge p H_A(1).
\end{equation}

\subsection{Two bounds on the inverse multiplier}

The first estimate uses the interval available for the whole
inverse. The second uses the derivative of the prefix at the
meeting. Write $\mathcal G=G_R$ in the units of $C$.

Since $S>x>0$, the decreasing inverse $y\mapsto G(y^\alpha)$
takes $[S,\beta]$ into itself. Indeed its image lies in
$[G(b),G(0)]\subset[S,\beta]$. The signed inverse $G_E$ is
obtained by applying $G$ once and this ordinary inverse $d-1$
times. Thus $G_E$ extends to $[-b,b]$. Since $d$ is odd,
$G_E$ is decreasing, so $v=G_E(Y)<G_E(-b)\le\beta$. The
positive prefix has $G_A$ increasing up to $b$ by
Lemma~\ref{le:space}. It follows that
\[
 \mathcal G(-b)=G_A(G_E(-b)^\alpha)\le S .
\]
The tangent of $\mathcal G$ from $Y$ towards $-b$ gives
\begin{equation}\label{eq:whole}
 |P_R|\le \frac{S-x}{x}
        \left(\frac{\alpha Y}{b+Y}+\frac\delta2(1-H_R)\right).
\end{equation}
Indeed $\mathcal G(Y)=x$ and
$|P_R|=\alpha Y|\mathcal G'(Y)|/x$.
The tangent from $Y$ towards one gives a different bound.
By \eqref{eq:jet} we have
$k_{\mathcal G}(Y)=\sigma(1-H_R)/Y>0$. At the meeting
$g_E(1)=1$, hence $\alpha|\mathcal G'(1)|=p^d P_A(1)$.
Since $\alpha|\mathcal G'(Y)|=x^\delta |P_R|$,
\eqref{eq:der} gives
\begin{equation}\label{eq:meetder}
 x^\delta |P_R|\le p^d P_A(1) D_Y^2,\qquad
 D_Y=1-\sigma(1-H_R)\frac{1-Y}{Y}\in(0,1).
\end{equation}
The derivative on the right is taken at the meeting,
where the prefix can start at a negative point.

By \eqref{eq:indhyp} and \eqref{eq:comp}, the whole word at
the meeting has $H_R(1)\ge0$. Thus
\begin{equation}\label{eq:hR}
           H_R=H_R(x)\ge h(x)\ge D(1-x)
\end{equation}
by Lemma~\ref{le:transfer}, so that
\[
 |P_R|>\frac{H_R}{1+\alpha}\ge
 \frac{h(x)}{1+\alpha}\ge\frac{1-x}{2}.
\]
Using $H_R\ge h(x)$ also on the right of \eqref{eq:whole}
and simplifying yields
\begin{equation}\label{eq:needed}
 S-x> \frac{x(1-Y)}{\alpha Y}
       \frac{b+Y}{(1+\alpha)(1+\theta b)} .
\end{equation}
Indeed the factor in parentheses in \eqref{eq:whole} is
at most $\alpha Y(1+\theta b)/((b+Y)(1-\theta Y))$.
We will combine \eqref{eq:needed} with \eqref{eq:meetder}.

\begin{proposition}[Position and derivative of the prefix]\label{pr:central}
If the negative cycle $R$ of period $m$ fails
\eqref{eq:fullbound}, its positive prefix at the first
meeting satisfies
\begin{equation}\label{eq:strong}
 \lambda:=P_A(1)>x,\quad G_A(0)<0,\quad
 1-G_A(1)\ge\frac{2p\lambda}{1-\delta H_C+\delta pH_A(1)}
             \ge2p\lambda .
\end{equation}
\end{proposition}

\begin{proof}
We first bound $p$ from above using the position of $S$.
Put $Y=x^\alpha$ and $L=\log(1/x)$. The function
$(b+Y)/(1+\theta b)$ increases with $b$ since $\theta Y<1$.
Thus the last factor in \eqref{eq:needed} is at least its
value $(1+Y)/2$ at $b=1$. Using
$(1-Y^2)/(2Y)=\sinh(\alpha L)$ and \eqref{eq:gap} gives
\begin{align}
 \frac{2p^2}{1-\delta H_C(1-p)}
 &\le 1-S <1-x-x\,\frac{\sinh(\alpha L)}{\alpha}
 \nonumber\\
 &\le1-(1+L)e^{-L}
 \le \frac{2L^2}{4+2L+L^2}.
 \label{eq:quadratic}
\end{align}
For the last inequality multiply by $(4+2L+L^2)e^L$.
In the series for $(4+2L-L^2)e^L$ the coefficients of
$L^j/j!$ are $4+3j-j^2$. These are nonpositive for $j\ge4$,
and the first four terms are bounded above by
$(1+L)(4+2L+L^2)$.

We prove $\lambda>x$ by comparing two bounds for $1/p$.
If $\lambda\le x$, then \eqref{eq:meetder} gives
$x^\delta |P_R|<p x$ since $D_Y<1$ and $p^d\le p$.
Combining this with $|P_R|>h(x)/(1+\alpha)$ gives
\[
 p>\frac{1-Y}{Y(1+\alpha-\delta Y)},\qquad
 u:=\frac1p<
 \frac{2\alpha}{e^{\alpha L}-1}+\delta e^{-\alpha L}
 \le \frac2L+\delta .
\]
Put $U=1+2/L$. Take reciprocals in \eqref{eq:quadratic}
and multiply by two. Using $U^2-U+1=1+2/L+4/L^2$ gives
\begin{equation}\label{eq:reciprocal}
 U^2-U+1 < u^2-\delta H_C u(u-1).
\end{equation}
But $U-u\ge\alpha$ and $H_C\ge p=1/u$. Consequently
\[
 u^2-\delta H_C u(u-1)\le u(u-\delta)+\delta
               \le U(U-1)+1,
\]
since $0<u-\delta\le U-1$ and $u<U$. This contradicts
\eqref{eq:reciprocal} and proves $\lambda>x$.

Suppose $G_A(0)\ge0$. Since $G_A(1)<G_A(v^\alpha)=x$,
$H_A(1)>0$ and $\lambda>x$, the tangent from one to zero gives
\[
 x>G_A(1)-G_A(0)\ge
 \frac{\lambda}{\alpha+(\delta/2)(1-H_A(1))}
 \ge \frac{\lambda}{D}>x .
\]

Thus $G_A(0)<0$.

The tangent from $1$ to $b$ on $G_A$ gives a particularly
simple inequality because $pH_A(1)\le H_C$ in
\eqref{eq:indhyp}. Indeed by \eqref{eq:grow},
\[
 \frac{\alpha}{b-1}+\frac\delta2(H_A(1)-1)
 \le \frac{1-\delta H_C+\delta p H_A(1)}{2p}
 \le\frac1{2p}.
\]
By \eqref{eq:chord}, $G_A(b)-G_A(1)$ is at least $\lambda$
divided by the left side. Now $G_A(b)\le S<1$ by
\eqref{eq:space}, which finishes the proof.
\end{proof}

\section{The displacement at the first meeting}\label{sec:first}

To compare $A$ and $C$ it is convenient to express the distance
between their inverse images of one in units of the derivative
of the whole inverse. We will show that this quotient is less
than $5.48$. In particular $R$ ends with just one turn around
$C$. We keep track of two improvements of this bound, one
depending on the order and one on the logarithmic derivative.
They will be needed when the same prefix occurs several times.

We keep the hypotheses of Section~\ref{sec:record}, in particular
$H_R<h_0$ and $H_R<(1+\alpha)|P_R|$. Write $n$ for the odd
number of turns at the meeting, so $R=AC^n$ as words. With
$g=g_A$ define
\[
 \xi=g(1),\quad \lambda=g'(1),\quad s_0=1-\xi,\quad
 m_1=|g_R'(1)|=p^n\lambda,\qquad \tau_0=\frac{s_0}{m_1}.
\]
The points $1$ and $\xi$ are the starting points of the cycle
$C$ and the prefix $A$ at the meeting. The number $s_0$ is
their distance in these units. The equality for $m_1$ follows
from the chain rule since each turn fixes one and has inverse
derivative $-p$ there. We allow $\xi$ to be negative. We have
\begin{equation}\label{eq:firstdata}
 G_A(0)<0,\qquad \tau_0\ge 2p^{1-n},\qquad
 a_1:=1-\delta H_A(1)\in[\alpha^2,1).
\end{equation}
Indeed the first two assertions follow from \eqref{eq:strong}.
The bounds on $a_1$ are equivalent to the bounds on $H_A(1)$
in \eqref{eq:indhyp}.

\subsection{Tangents at two terminal points}

We express the tangent estimates for a signed inverse in terms
of the ordinary inverse $f$. For $0<y$ in its domain, the quantity
that will enter the estimates is
\[
 \frac{d}{d\log y}\log\big(y|f'(y)|\big)
       =1+y\frac{f''(y)}{f'(y)}=1-\delta H(y).
\]
We compare it at $1$ and $e^{2u}$. The notation below lets us
use addition formulas when we repeat this comparison.

Write
\[
 w=\alpha^2,\qquad A_u=\cosh(\alpha u),\qquad
 B_u=\frac{\sinh(\alpha u)}{\alpha},\qquad W_u=A_u+B_u .
\]
For $u\ge0$ put
\[
 \rho(u)=\frac{W_u'}{W_u}=\frac{A_u+wB_u}{A_u+B_u},
 \qquad E(u)=e^{-u}W_u .
\]
Then $\rho$ decreases from one to $\alpha$ since
$\rho'=w-\rho^2=-(1-w)/W_u^2$. In particular $E(u)\le1$.

We now use $E(u)$ only for this function, writing the last
part of a word explicitly as a power of a cycle. In the next
lemma $c$ and $T$ are scalar quantities local to the estimate.

\begin{lemma}[Tangent estimates in logarithmic coordinates]\label{le:twotan}
Let $Y=e^{2u}>1$ and let $f$ be an ordinary inverse on
$[1,Y]$. If $c=1+f''(1)/f'(1)$ and $T=A_u-c B_u$, then
$T>0$ and
\begin{equation}\label{eq:twotan}
 Y|f'(Y)|\ge\frac{|f'(1)|}{T^2},\qquad
 \frac{2B_u |f'(1)|}{T}\le |f(Y)-f(1)|
 \le 2B_u\sqrt{|f'(1)|Y|f'(Y)|}.
\end{equation}
\begin{equation}\label{eq:twoc}
 1+Y\frac{f''(Y)}{f'(Y)}\ge\frac{cA_u-wB_u}{A_u-c B_u}.
\end{equation}
Suppose also that the signed inverse is defined down to
$-Y^\alpha$ and that the word with the last sign changed
has nonnegative $H$ at $Y$. Then
\begin{equation}\label{eq:oppositetan}
 c\ge\alpha\frac{(1+\alpha)Y^\alpha-\delta}
                      {(1+\alpha)Y^\alpha+\delta}
   =w\frac{A_u+B_u}{A_u+wB_u},\qquad T\le\frac1{A_u+wB_u} .
\end{equation}
\end{lemma}

\begin{proof}
Let $G$ be the signed inverse for $f$. The estimates
\eqref{eq:twotan} follow from
\eqref{eq:der} and \eqref{eq:chord} at $1,Y^\alpha$,
since $k_G(1)=(c-\alpha)/(2\alpha)$ and
$1-k_G(1)(Y^\alpha-1)=e^{\alpha u}T$.
Indeed $Y|f'(Y)|=\alpha Y^\alpha|G'(Y^\alpha)|$ and
$Y^\alpha-1=2\alpha e^{\alpha u}B_u$. For \eqref{eq:twoc},
use \eqref{eq:k} to obtain
\begin{align*}
 1+Y f''(Y)/f'(Y)
 &=\alpha+2\alpha Y^\alpha k_G(Y^\alpha)\\
 &\ge\alpha+e^{\alpha u}(c-\alpha)/T
   =(cA_u-wB_u)/T .
\end{align*}
Finally \eqref{eq:jet} gives $k_G(-Y^\alpha)\ge-\sigma/Y^\alpha$
under the last hypothesis. Thus $k_G(1)\ge
-\sigma/(Y^\alpha+\sigma(1+Y^\alpha))$ by \eqref{eq:k}.
Substitute into $c=\alpha+2\alpha k_G(1)$ and use
$A_u^2-wB_u^2=1$ to get \eqref{eq:oppositetan}.
\end{proof}

\subsection{A factor that is preserved in the comparison}

We next locate the point where the transferred bound $h(x)$
reaches the threshold $h_0$. We use the following constants
throughout the rest of the proof. In particular $d_0$ and $L_0$
will now denote constants depending only on the critical order.
\begin{equation}\label{eq:orderconstants}
 \begin{gathered}
 d_0=\frac{1+\alpha}{h_0}-1=\min\{1,3/4+4w/9\},\\
 L_0=\frac1\alpha\log\frac{d_0+\alpha}{d_0-\alpha},\quad
 \rho_*=1-\delta h_0=\frac{d_0+w}{1+d_0},\quad
 \kappa=\frac1{\rho_*+\sqrt{\rho_*^2-w}} .
 \end{gathered}
\end{equation}
Here $d_0>\alpha$ because $\alpha<1$ and
$3/4+4\alpha^2/9-\alpha>0$. Also
$\rho_*^2-w=(1-w)(d_0^2-w)/(1+d_0)^2>0$.
Solving $\alpha\coth(\alpha L_0/2)=d_0$ gives exactly the
displayed $L_0$. Therefore
\[
 \frac{A_{L_0/2}}{B_{L_0/2}}=d_0,\quad
 \rho(L_0/2)=\frac{d_0+w}{d_0+1}=\rho_*,
 \quad h(e^{-L_0})=\frac{1+\alpha}{1+d_0}=h_0 .
\]
Put
\[
 \mathcal M_0=e^{-L_0}\frac{1+d_0}{d_0^2-w},\qquad
 \Omega=\frac{1-e^{-L_0}}{\mathcal M_0}+\frac{2}{1+d_0}.
\]

The estimate $\tau_0\le\Omega$ would suffice for the first
meeting alone. For the next ones we must retain $E(v_0)^2$,
where $v_0$ also controls the logarithmic derivative of the
whole inverse at the meeting.

\begin{lemma}[First displacement]\label{le:firstdisplacement}
With $R=AC^n$ as above, we have $x>e^{-L_0}$ and there
is $v_0\in[0,L_0/2]$ such that
\begin{equation}\label{eq:commonstart}
 D_*:=1-\delta H_R(1)\ge\rho(v_0),\qquad
 \frac{x-\xi}{m_1}\le\kappa,\qquad
 \tau_0\le\Omega E(v_0)^2 .
\end{equation}
\end{lemma}

\begin{proof}
We have $h(x)\le H_R(x)<h_0$ by \eqref{eq:hR}, so $x>e^{-L_0}$.
Let $l=\frac12\log(1/x)$ and write
\[
 d=1-\delta H_R(x)=\rho(u),\qquad 0<u<L_0/2.
\]
Such a $u$ exists and is unique since $\rho$ decreases from
$1$ to $\rho_*$ on $[0,L_0/2]$ and $0<H_R(x)<h_0$.
We apply Lemma~\ref{le:twotan} in units of $x$. In that lemma
take $f(z)=g_R(xz)/x$ and $Y=1/x=e^{2l}$. The endpoint data
are
\[
 \begin{array}{c|cc}
 z & 1 & Y\\ \hline
 f(z)&1&\xi/x\\
 z|f'(z)|& |P_R| &m_1/x\\
 1+zf''(z)/f'(z)& d & D_* .
 \end{array}
\]
Here $|P_R|>H_R(x)/(1+\alpha)=(1-d)/(1-w)$ by the assumed
failure of \eqref{eq:fullbound}. With $C_l=A_l-dB_l$ we obtain
\begin{equation}\label{eq:firsttwo}
 \frac{m_1}{x}\ge\frac{1-d}{(1-w)C_l^2},\qquad
 \frac{x-\xi}{m_1}\le2B_l C_l,\qquad
 1\ge D_*\ge\frac{dA_l-wB_l}{C_l}.
\end{equation}
For the middle inequality combine the upper chord and the
derivative bound in \eqref{eq:twotan},
\[
 \frac{x-\xi}{x}\le 2B_l\sqrt{|P_R|\,m_1/x}
                  \le 2B_l C_l\,m_1/x.
\]
The upper bound $D_*\le1$ follows
from $H_C\ge pH_A(1)$ and \eqref{eq:comp}.
Also $2B_l C_l\le2B_l(A_l-\rho_* B_l)\le\kappa$.
Indeed, write $b'=B_l/A_l$ and divide the last inequality
by $A_l^2$. Using $A_l^2-wB_l^2=1$ gives the equivalent
inequality
\[
 \kappa-2b'+(2\rho_*-\kappa w)(b')^2
 =(\kappa-b')^2/\kappa\ge0,
\]
since $\kappa(2\rho_*-\kappa w)=1$.

We now choose the number $v_0$ in the statement. By the
addition formulas and $d=W_u'/W_u$,
\[
 C_l=A_l-dB_l=\frac{W_{u-l}}{W_u}>0,\qquad
 dA_l-wB_l=\frac{W_{u-l}'}{W_u}.
\]
Thus, with $v_0=u-l$, the last bound of \eqref{eq:firsttwo}
reads $1\ge D_*\ge W_{v_0}'/W_{v_0}$. Since $W_{v_0}>0$ and
$W_t-W_t'=(1-w)B_t$, we have $B_{v_0}\ge0$. Consequently
$0\le v_0\le u<L_0/2$ and $D_*\ge\rho(v_0)$.
We now estimate $\tau_0=(1-x)/m_1+(x-\xi)/m_1$.
As $(1-d)/(1-w)=B_u/W_u$, \eqref{eq:firsttwo} gives
\[
 \tau_0\le (e^{2l}-1)\frac{W_{v_0}^2}{B_u W_u}
              +2 B_l\frac{W_{v_0}}{W_u} .
\]
Dividing by $E(v_0)^2$ and using $l=u-v_0$ we get
\[
 \frac{\tau_0}{E(v_0)^2}
 \le \frac{e^{2u}+e^{2v_0}(2 B_u B_{u-v_0}/W_{v_0}-1)}{B_u W_u}.
\]

For fixed $u$ the right side is largest at $v_0=0$.
To see this put $b(t)=B_{u-t}/W_t$. Then
$b'(t)=-W_u/W_t^2$ and
\[
 (2b+b')'(t)=2(1-\rho(t))b'(t)\le0 .
\]
The derivative of $e^{2t}(2B_u b(t)-1)$ has the sign of
$B_u(2b(t)+b'(t))-1$. At zero this is
$B_u(B_u-A_u)-1<0$, since
\[
 B_u(B_u-A_u)\le\frac{1-d_0}{d_0^2-w}<1 .
\]
Indeed $A_u/B_u\ge d_0$, $B_u^2\le1/(d_0^2-w)$ and
$d_0^2-w>1-d_0$. For the last inequality the difference
is $(256w^2+144w+405)/1296$ when $w\le9/16$ and $1-w$
otherwise. Consequently
\[
 \frac{\tau_0}{E(v_0)^2}
 \le\frac{e^{2u}-1}{B_u W_u}+\frac{2B_u}{W_u}\le\Omega.
\]
Both terms increase up to $u=L_0/2$, where the sum is
$\Omega$. Indeed $B_u/W_u$ increases and the logarithmic
derivative of $B_u W_u$ is
$\alpha\coth(\alpha u)+\rho(u)\le\coth u+1$, the logarithmic
derivative of $e^{2u}-1$. Here $t\coth t$ increases for
$t>0$ since $\sinh(2t)>2t$.
\end{proof}

\subsection{Dependence on the critical order}

We give bounds on $\Omega$ and $\kappa$ that we will use
to compare the two branches. Define
\begin{equation}\label{eq:ceiling}
 \mathcal T=
 \begin{cases}
 \exp(1.696-0.675w),&w\le9/16,\\
 \exp(1.475-0.28w),&w>9/16 .
 \end{cases}
\end{equation}

\begin{lemma}[Bounds depending on the order]\label{le:ordertau}
We have $\kappa\le7/6$ and $3<\mathcal T<5.48$, with
$\Omega\le\mathcal T$. For $w\le9/16$ we have
\begin{equation}\label{eq:ceiling2}
 \log\left(\frac{0.931\mathcal T}{\mathcal T-\kappa}\right)
 \le0.17+0.14w .
\end{equation}
For $w>9/16$ we have $\kappa=1$ and $\mathcal T<3.74$.
\end{lemma}

\begin{proof}
The bounds on $\mathcal T$ follow from its definition.
For instance $e^{1.696}<5.48$ and $e^{1.475-0.28(9/16)}<3.74$,
using \eqref{eq:logseries}.

\subsubsection*{The range $w\le9/16$}
Write $u=16w/27\le1/3$. Then
\[
 \begin{gathered}
 d_0=\frac34(1+u),\quad d_0^2-w=\frac9{16}(1-u+u^2),\\
 \mathcal M_0=\frac{28 e^{-L_0}}9\frac{1+3u/7}{1-u+u^2},\qquad
 \kappa\le\frac{7}{6+3u}.
 \end{gathered}
\]
For the last inequality write $B=(6+3u)/7$. We have
\[
 2\rho_*-B-\frac{w}{B}
 =\frac{3u(1-3u)(16u+11)}{112(u+2)(3u+7)}\ge0 .
\]
Hence $(B-\rho_*)^2\le\rho_*^2-w$ and $B\le1/\kappa$.

To estimate $L_0$, differentiate $\alpha L_0$ with respect
to $\alpha$, recalling $u=16\alpha^2/27$. We get
$(8/3)(1-u)/(1-u+u^2)$. Integrate from $0$ to $\alpha$
and divide by $\alpha$. With the integration variable written
as $\alpha y$, the corresponding value of $u$ is $u y^2$.
Subtracting from $8/3$ gives
\[
 D_0:=\frac83-L_0
 =\frac83\int_0^1\frac{u^2 y^4}{1-u y^2+u^2 y^4}\,dy .
\]
For $0\le v'\le1/3$,
$1+4v'/5\le1/(1-v'+(v')^2)$ by multiplication. Consequently
\[
 D_0\ge D_1:=\tfrac8{15}u^2+\tfrac{32}{105}u^3,\qquad
 \frac{e^{L_0}-1}{e^{8/3}-1}\le1-0.57u^2-0.25u^3.
\]
For the second estimate subtract the ratio from one to get
$(1-e^{-D_0})/(1-e^{-8/3})$. Use $1-e^{-D_0}\ge D_1-D_1^2/2$,
$D_1\le0.635u^2$, $u^4\le u^3/3$ and
$1/(1-e^{-8/3})>1.074$. Here we use $14.39<e^{8/3}<14.395$,
obtained by summing the exponential series through degree
thirteen and bounding the tail starting at degree fourteen
by a geometric series of ratio $8/45$.

It follows that
\begin{align*}
 \Omega
 &\le \frac{4.306(1-u+u^2)(1-0.57u^2-0.25u^3)+8/7}{1+3u/7}\\
 &\le 5.45\exp(-0.675w)\le\mathcal T .
\end{align*}
In the first inequality we used $(e^{8/3}-1)9/28<4.306$.
To verify the second, put $v=0.675(27/16)u$ and replace
$e^{-v}$ by its lower bound $1-v+v^2/2-v^3/6$.
After multiplication by $1+3u/7$, the right side minus
the left is bounded below by
\[
 0.001+u(0.433-0.977u-1.206u^2+0.802u^3).
\]
Indeed the coefficient of $u^5$ is positive and we rounded
the other coefficients down. The parentheses decrease and
are positive at $1/3$. Finally $\log 5.45<1.696$.

We have $\kappa/\mathcal T\le0.214 e^{0.41w}$ since
$\kappa\le(7/6)/(1+8w/27)$, $(7/6)e^{-1.696}<0.214$
and $\log(1+s)\ge s-s^2/2$ for $s\ge0$. The function
$\log(0.931/(1-0.214e^{0.41w}))$ is convex and has values
less than $0.17$ and $0.24875$ at $0$ and $9/16$,
respectively. Its chord gives \eqref{eq:ceiling2}.

\subsubsection*{The range $w\ge9/16$}
Here $d_0=\kappa=1$, $\mathcal M_0=2e^{-L_0}/(1-w)$ and
$L_0/2=\operatorname{arctanh}(\sqrt w)/\sqrt w$.
Differentiating the logarithm and expanding $\operatorname{arctanh}$
gives
\[
 \frac{d}{dw}\log \mathcal M_0=\frac{L_0/2-1}{w}
   =\sum_{n\ge0}\frac{w^n}{2n+3}=:B(w).
\]
The series is locally uniformly convergent on $0<w<1$ and
$B(w)=\int_0^1 y^2/(1-wy^2)\,dy$. Differentiating under
the integral, which is allowed by uniform boundedness of the
derivative on every compact subinterval of $0<w<1$, gives
\[
 B'(w)=\int_0^1\left(\frac{y^2}{1-wy^2}\right)^2\,dy
       \ge B(w)^2
\]
by Cauchy--Schwarz. Thus $(B/\mathcal M_0)'=(B'-B^2)/\mathcal M_0
\ge0$. At $w=9/16$ we have
\[
 L_0=\frac43\log 7,\qquad B>0.528,\qquad
 0.34<\mathcal M_0=\frac{32}{7\cdot 7^{4/3}}<0.342.
\]
Here we used $\log7>1.9455$. Consequently
$\Omega=1+1/\mathcal M_0-(1-w)/2$ satisfies
$\Omega'\le1/2-0.528/0.342$ and $\Omega<3.723$.
It follows that $(\log\Omega)'<-0.28$. At $w=9/16$,
$\log\Omega<\log(3.723)<1.316<1.475-0.28(9/16)$.
Integration gives $\log\Omega\le1.475-0.28w$ for $w>9/16$,
as required.
\end{proof}

\begin{proposition}[Only one negative turn]\label{pr:single}
Under (i) and (ii), a negative cycle $R$ of period $m$ failing
\eqref{eq:fullbound} splits at its first meeting as
\begin{equation}\label{eq:single}
 R=A C,\qquad D_*=1-\delta H_C+p(1-a_1),\qquad
 \tau_0\ge 2/D_* ,
\end{equation}
where $A$ is positive and $C$ is a shorter negative cycle.
\end{proposition}
\begin{proof}
By \eqref{eq:firstdata}, \eqref{eq:commonstart} and
Lemma~\ref{le:ordertau} we have
$2p^{1-n}\le\tau_0\le\mathcal T<5.48$. If $n\ge3$, the
left side is larger than $2(7/4)^2$ by \eqref{eq:indhyp}.
Thus $n=1$ since it is odd. The expression for $D_*$
follows from $H_R(1)=H_C-pH_A(1)$, and the lower bound
on $\tau_0$ from \eqref{eq:strong} divided by $p\lambda$.
\end{proof}

\section{Repeated copies of the same prefix}\label{sec:repeated}

Keep $R=A C$ and $g=g_A$ from Section~\ref{sec:first}. What if
the first meeting of $C$ also gives a decomposition with
prefix $A$? We must be able to make the same comparison again.
A bound on the distortion at each step would introduce a
constant for each copy of $A$. We will make one estimate on
the whole interval between the first and last minima.

\subsection{Changing the last sign of a landing}

\begin{lemma}[A positive landing]\label{le:e}
Assume (i). Let $B$ be a positive word of length at most $m$
such that $0<g_B(t)<t$ and $B$ takes $g_B(t)$ to a periodic
minimum $t$ with intermediate points above $t$. The signed inverse
$G_B$ is defined on $[-t^\alpha,t^\alpha]$. For $0<y\le t$
we have
\[
 H_B(y)\le1+\alpha,\qquad yP_B(y)\le tP_B(t),\qquad H_{\overline B}(t)\ge0.
\]
\end{lemma}

\begin{proof}
The signed inverse extends down to $-t^\alpha$.
The intermediate points are strictly above $t$ except for
possible equalities at that endpoint. We claim that $H$
is nonnegative there. For $y<t$ close to $t$, compare the
two segments at $-y^\alpha$ and $y^\alpha$. All intermediate
points exceed $t$ by the observation after Lemma~\ref{le:meeting}.
Both initial points are below $y$ by continuity, since
$G_B(-t^\alpha)<G_B(t^\alpha)<t$. Moreover $G_B(y^\alpha)>0$
because the original landing starts strictly above zero.
Thus the segment at $y^\alpha$ is a witness for the one at
$-y^\alpha$. Apply (i) and let $y$ tend to $t$.
Applying \eqref{eq:k} from $-t^\alpha$ as in
\eqref{eq:entry} gives
\[
 H_B(y)\le1+\frac{y^\alpha}{(1+\sigma)t^\alpha+\sigma y^\alpha}
 \le1+\alpha .
\]
Finally
\[
 \frac{d}{dy}\log(yP_B(y))
 =\frac{1-\delta H_B(y)}y\ge\frac{\alpha^2}{y}>0 .
\]
\end{proof}

\subsection{A sequence of first meetings}

In this section we use the minimum of $C_0=C$ as a fixed unit,
even when we pass to another cycle. A \emph{chain} of length
$k$ consists of negative cycles $C_0,\ldots,C_k$ with minima
$1=y_0,\ldots,y_k$. We write $\beta_i$ for the partner of
$y_i$ expressed in this same unit. Thus if the construction of
Lemma~\ref{le:partner} with $y_i$ as unit gives the number
$\beta$, then $\beta_i=y_i\beta$. We require
\begin{equation}\label{eq:chain}
 C_{i-1}=A C_i,\qquad y_i>\beta_{i-1},\qquad 1\le i\le k .
\end{equation}
Each splitting is the first meeting of $C_{i-1}$, with the
same word $A$. We require $A$ to land at $y_i$ from a strictly
positive point for $1\le i\le k$. When $k=0$ we only require
$C_0=C$. In particular we allow $g_A(1)=\xi<0$. All the
ordinary inverses of $A$ agree on their common domains since
the signs and the unit are fixed.

Write $f_i$ for the ordinary inverse of the period of $C_i$
fixing $y_i$, so $f_{i-1}=g\circ f_i$ on the corresponding
branch. With $Y=y_k$ put
\begin{equation}\label{eq:tauchain}
 \tau_k=\frac{Y-g(Y)}{Y|f_k'(Y)|g'(Y)} .
\end{equation}
This agrees with the definition of $\tau_0$ since $n=1$.
For $k\ge1$ the denominator equals $Y|f_{k-1}'(Y)|$.
The derivative in the denominator thus measures how much
the preceding inverse moves for a unit change of the logarithm
of the terminal point. For $k=0$ use $R$ as the preceding word.
For the initial comparison define
\[
 c_*=1-\delta H_C(1)+\frac{2p}{s_0}
     =D_*+p\left(\frac{2}{s_0}-(1-a_1)\right),\qquad
 u=\tfrac12\log Y .
\]
Here $p=|P_{C_0}|$ and $s_0=1-g(1)$.
The term $2p/s_0$ will arise by comparing consecutive
intervals with the same terminal point.

\subsection{The distortion on adjacent intervals}

\begin{lemma}[Distortion on adjacent intervals]\label{le:distortion}
Let $g$ be an increasing ordinary inverse. For $a<b$ in
its domain put
\[
 \mathcal D(a,b)=
 \frac{(b-a)\sqrt{g'(a)g'(b)}}{g(b)-g(a)} .
\]
For $a<b<c$ in its domain,
\begin{equation}\label{eq:adjacent}
          1\le\mathcal D(a,b),\qquad
          \mathcal D(a,b)\mathcal D(b,c)\le\mathcal D(a,c).
\end{equation}
\end{lemma}
\begin{proof}
The first assertion is \eqref{eq:chord}. For the second,
\[
 \partial_a\partial_b\log\mathcal D(a,b)
 =\frac1{(b-a)^2}-\frac{g'(a)g'(b)}{(g(b)-g(a))^2}\le0
\]
by the same estimate. For $b<b'<c$, integrate over
$[a,b]\times[b',c]$ to obtain
\[
 \log\mathcal D(b,c)-\log\mathcal D(a,c)
 -\log\mathcal D(b,b')+\log\mathcal D(a,b')\le0 .
\]
Let $b'$ decrease to $b$, using $\mathcal D(b,b')\to1$.
\end{proof}

\subsection{Comparison with the first displacement}

\begin{lemma}[Comparison along the sequence]\label{le:chain}
For every chain in \eqref{eq:chain} with $k\ge1$,
\begin{equation}\label{eq:chainbound}
 \frac{\tau_k}{\tau_0}
 \le\frac{e^u\sinh u}{B_u(A_u+wB_u)}
     \frac{A_u-c_*B_u}{A_u}.
\end{equation}
\end{lemma}

\begin{proof}
We first keep the terminal point at one and compare the
successive intervals between the $f_i(1)$. We then move the
terminal point to $Y$. Using both choices of the last sign
in this second comparison will allow us to estimate the
distortion over all the intervals by that on $[1,Y]$.
The case $k=1$ involves only the last interval.

\subsubsection*{Keeping the terminal point fixed}
Set $u_{-1}=\xi$, and for $0\le i\le k-1$ put
\[
 \begin{gathered}
 u_i=f_i(1),\quad n_i=|f_i'(1)|,\quad
 c_i=1+f_i''(1)/f_i'(1),\quad \Delta_i=u_i-u_{i-1},\\
 \psi=1/\sqrt{g'},\qquad \psi_i=\psi(u_i),\qquad
 q_i=\frac{\Delta_i \psi_i}{n_i}.
 \end{gathered}
\]
The $u_i$ are the starting points of the inverse branches
ending at one. The $\Delta_i$ are the intervening distances, with
$\Delta_0=s_0$. The factors $\psi_i$ in $q_i$
are chosen so that successive quotients $q_i/q_{i-1}$ measure
the distortion of $g$ on adjacent intervals.

We have $u_0=1$. For $i>0$ the inverse $f_i$ is decreasing,
fixes $y_i>1$ and takes zero, by continuity, to a point below
$\beta_i$ by Lemma~\ref{le:partner}. Thus $y_i<u_i<\beta_i$.
Since $\beta_i<y_{i+1}$, we obtain $u_0<\cdots<u_{k-1}<Y$
when $k>1$, and $u_0<Y$ also when $k=1$. The equalities
$g(u_i)=u_{i-1}$ follow by reading the inverse of $C_{i-1}$
at one. In fact the decreasing inverse of each period extends
from its minimum down to one by \eqref{eq:partner}, and the
identity holds at the level of the signs.

For $1\le i\le k-1$, differentiating $f_{i-1}=g\circ f_i$ gives
\[
 n_i=n_{i-1}\psi_i^2,\qquad
 c_i=c_{i-1}-\frac{2n_i\psi'(u_i)}{\psi_i}.
\]
Indeed $g''/g'=-2\psi'/\psi$ and $f_i'(1)=-n_i$.
On the other hand, by \eqref{eq:chord} for the ordinary
inverse $g$, with the tangent taken at $u_i$,
\[
 1\le\frac{q_i}{q_{i-1}}
 =\frac{\Delta_i}{\psi_{i-1}\psi_i \Delta_{i-1}}
 \le\frac{\psi_i-\Delta_i\psi'(u_i)}{\psi_{i-1}} .
\]
To check this, use $\Delta_{i-1}=g(u_i)-g(u_{i-1})$ in
\eqref{eq:chord} and $k_g(u_i)=-\psi'(u_i)/\psi_i$.
The upper bound can be written as
\[
 \frac{2\psi_i}{q_i}-\frac{2\psi_{i-1}}{q_{i-1}}
 \ge \frac{2\Delta_i\psi'(u_i)}{q_i}
 =\frac{2n_i\psi'(u_i)}{\psi_i}.
\]
Consequently
\[
 c_i+\frac{2\psi_i}{q_i}\ge c_{i-1}+\frac{2\psi_{i-1}}{q_{i-1}} .
\]
Write $h=\psi_{k-1}$, $q=q_{k-1}$ and $T=A_u-c_{k-1}B_u$.
Since $c_0+2\psi_0/q_0=c_*$, we get
\begin{equation}\label{eq:changingc}
 T-\frac{2B_u h}{q}\le A_u-c_* B_u.
\end{equation}

\subsubsection*{Changing the terminal point from one to $Y$}
Put $s=u_{k-1}$, $z=g(Y)=f_{k-1}(Y)$, $n=n_{k-1}$ and
$N=Y|f_{k-1}'(Y)|$. We have
\[
 g(s)=u_{k-2}<z<s.
\]
Indeed $s<Y$ and $g$ increases, so $g(s)<g(Y)$. Also
$f_{k-1}$ decreases, so $z=f_{k-1}(Y)<f_{k-1}(1)=s$.
For $k=1$ we use $u_{-1}=\xi$.
At the opposite sign we have
\[
 G_{C_{k-1}}(-Y^\alpha)
 =g\big(G_{C_k}(-Y^\alpha)\big)<Y .
\]
Indeed, $G_{C_k}(-Y^\alpha)$ is between $Y$ and $\beta_k$
by \eqref{eq:partner}, and $g(\beta_k)<Y$ by
\eqref{eq:space} for the positive landing $A$ at $Y$.
In the units of $C_k$, this last assertion is
$g(\beta_k)/Y\le S_k<1$, with $S_k$ the left endpoint in
Lemma~\ref{le:space}. All the signed arguments between
$-Y^\alpha$ and $1$ are available. Indeed the signed inverse
of $C_k$ there is positive and runs inside $[Y,\beta_k]$,
and $g$ is defined throughout this interval.
Applying the tangent for $G_{C_{k-1}}$ from one to
$-Y^\alpha$ gives
\[
 Y-s\ge\frac{2n}{c_{k-1}-\alpha\tanh(\alpha u)},\qquad
 T\le\frac1{A_u}-\frac{2B_u n}{Y-s}.
\]
For the first inequality the tangent gives
\[
 Y-s\ge
 \frac{(1+Y^\alpha)n/\alpha}
      {1+(1+Y^\alpha)(c_{k-1}-\alpha)/(2\alpha)}.
\]
Use $(Y^\alpha-1)/(Y^\alpha+1)=\tanh(\alpha u)$.
For the second inequality use $\alpha\tanh(\alpha u)=wB_u/A_u$
and $A_u^2-wB_u^2=1$ to obtain
\[
 T=A_u-c_{k-1}B_u
 =\frac1{A_u}-B_u\big(c_{k-1}-\alpha\tanh(\alpha u)\big).
\]
Now \eqref{eq:twotan} for $f_{k-1}$ gives $N\ge n/T^2$ and
$s-z\le2B_u\sqrt{nN}$. Hence
\begin{equation}\label{eq:oppositeturn}
 \tau_k=\frac{Y-s}{N}+\frac{s-z}{N}
 \le\frac{Y-s}{n}T^2+2B_u T
 \le\frac{Y-s}{n}\frac{T}{A_u}.
\end{equation}
We estimate the last interval by putting
\[
 L=\frac{(Y-s)g'(s)}{g(Y)-g(s)} .
\]
Recall that $g'(s)=1/h^2$ and $\Delta_{k-1}=nq/h$. Thus
$z-g(s)=\Delta_{k-1}-(s-z)=nq/h-(s-z)$. Using the lower chord
bound $s-z\ge2B_u n/T$ from \eqref{eq:twotan} gives
\[
 \frac{Y-s}{n}T
 =L h^2 T\left(\frac qh-\frac{s-z}{n}\right)
 \le L q h\left(T-\frac{2B_u h}q\right)
 \le L q h(A_u-c_* B_u)
\]
by \eqref{eq:changingc}. In particular $A_u-c_*B_u>0$.

\subsubsection*{One cross-ratio estimate for all the intervals}
The point of inserting the factors $\psi_i$ in $q_i$
is that every factor $q_i/q_{i-1}$ is exactly
$\mathcal D(u_{i-1},u_i)$. Therefore
\[
 \frac{q}{q_0}\mathcal D(s,Y)
  =\left(\prod_{i=1}^{k-1}\mathcal D(u_{i-1},u_i)\right)
     \mathcal D(s,Y)\le\mathcal D(1,Y)
\]
by Lemma~\ref{le:distortion}. For $k=1$ the product is empty.
We have $Lh=\psi(Y)\mathcal D(s,Y)$ by definition. Also
$q_0=s_0\psi(1)/p=\tau_0/\psi(1)$ since $\psi(1)^2=1/\lambda$.
Including the last interval gives
\begin{align*}
 Lqh&\le\tau_0\frac{\psi(Y)}{\psi(1)}\mathcal D(1,Y)
 =\tau_0\frac{(Y-1)\lambda}{g(Y)-g(1)}\\
 &\le\tau_0\frac{e^u\sinh u}{B_u(A_u+wB_u)}
\end{align*}
by \eqref{eq:twotan} for $g$. Here $T$ for $g$ is at most
$1/(A_u+wB_u)$ by Lemma~\ref{le:e} applied at $Y$ and
\eqref{eq:oppositetan}. Use the bound on $(Y-s)T/n$
obtained just before this comparison in \eqref{eq:oppositeturn}.
This gives \eqref{eq:chainbound}.
\end{proof}

\subsection{A bound independent of the number of copies}

The estimate on $\tau_k/\tau_0$ contains the factor
$\sinh u/B_u$, which may be large. Recall the factor $E(v_0)^2$
that we kept in Lemma~\ref{le:firstdisplacement}. We show how
the two estimates compensate each other. Use $E(t)=e^{-t}W_t$
also for negative $t$.

\begin{lemma}[An inequality for two displacements]\label{le:compensation}
Suppose $u>0$, $v\ge0$ and $W_{v-u}>0$. If $\alpha<1/2$
assume also $v\le4/3$. Then
\[
 \frac{\sinh u}{B_u A_u(A_u+wB_u)}E(v)E(v-u)\le1 .
\]
\end{lemma}
\begin{proof}
On the interval $W_t>0$ the function $E$ has maximum one at
zero since $E'(t)=-(1-w)e^{-t} B_t$.
If $\alpha\ge1/2$, then $B_u A_u=\sinh(2\alpha u)/(2\alpha)
\ge\sinh u$ by convexity, which proves the assertion.

Suppose $\alpha<1/2$. We will compare the logarithms of
$\sinh u/B_u$ and $1/(E(v)E(v-u))$. For $0\le t\le4/3$,
\[
 -\log E(t)=(1-w)\int_0^t\frac{B_y}{W_y}\,dy
 \ge (1-w)\int_0^t\frac{y\,dy}{1+y+wy^2/3}
 \ge\frac{(1-w)t^2}{4}.
\]
For the first inequality we used the upper bound on $\coth$.
For the second use $1/d\ge1-d/4$ for $d>0$, which is
equivalent to $(d-2)^2\ge0$. Indeed
\[
 \int_0^t y\left(1-\frac{1+y+wy^2/3}{4}\right)dy
 =\frac{t^2}{2}\left(1-\frac{1+2t/3+wt^2/6}{4}\right)
 \ge\frac{t^2}{4}
\]
since $t\le4/3$ and $w<1/4$.

For $t<0$ with $W_t>0$ we have
$-(\log E)''(t)=(1-w)/W_t^2\ge1-w$, as $W_t\le1$. Thus
$-\log E(t)\ge(1-w)t^2/2$. We conclude that
\[
 -\log\big(E(v)E(v-u)\big)
 \ge(1-w)\left(\frac{v^2}{4}
               +\frac{\max\{u-v,0\}^2}{2}\right)
 \ge(1-w)\frac{u^2}6
\]
since for $v\le u$ we have
$v^2/4+(u-v)^2/2-u^2/6=(3v-2u)^2/12$ and for $v\ge u$
the first term suffices. On the other hand
\[
 \log\frac{\sinh u}{B_u}
 =\int_{\alpha u}^u\big(\coth t-1/t\big)\,dt
 \le(1-w)\frac{u^2}6 .
\]
The two bounds give $E(v)E(v-u)\sinh u\le B_u$,
which suffices since $A_u(A_u+wB_u)\ge1$.
\end{proof}

\begin{proposition}[Uniform bound along the sequence]\label{pr:chain}
For every chain in \eqref{eq:chain} we have $\tau_k\le\mathcal T$.
\end{proposition}

\begin{proof}
For $k=0$ use \eqref{eq:commonstart}, $E(v_0)\le1$ and
Lemma~\ref{le:ordertau}. Suppose $k\ge1$. To apply
Lemma~\ref{le:compensation} we need the same $v$ in the
estimate on $\tau_0$ and in the estimate on $\tau_k/\tau_0$.

First choose $v\in[0,L_0/2]$ such that
\begin{equation}\label{eq:vchoice}
 c_*\ge\rho(v),\qquad \tau_0\le \mathcal T E(v)^2 .
\end{equation}
We may take $v=v_0$ if $c_*\ge D_*$. Suppose $c_*<D_*$.
Then $2/s_0<1-a_1\le1-w$. But by \eqref{eq:commonstart}
and \eqref{eq:single},
\[
 \frac1{s_0}\ge1-\frac{\kappa}{\tau_0}\ge1-\frac7{12}D_* .
\]
Indeed $s_0=(1-x)+(x-\xi)\le1+\kappa m_1$ and
$m_1=s_0/\tau_0$. It follows that
$2-7D_*/6\le2/s_0<1-w$, and $1-\kappa/\tau_0<1/2$.
Thus $D_*>6(1+w)/7$, $w<1/6$ and $\tau_0<7/3$.
Since $p<3/5$ we get
\[
 c_*\ge D_*-\frac35\left(\frac76 D_*-1-w\right)>\frac67(1+w).
\]
Take $v=1/4$. Indeed $B_v/A_v\ge1/5$ by
$\alpha\coth(\alpha v)\le1/v+wv/3$, hence
$\rho(v)\le(5+w)/6<c_*$. Also $v<L_0/2$ by $d_0\le1$,
and $\mathcal T E(v)^2\ge4e^{-1/2}>7/3$ in this range.

Use \eqref{eq:vchoice} in \eqref{eq:chainbound}. The addition
formula gives $A_u-\rho(v)B_u=W_{v-u}/W_v$. Consequently
\[
 E(v)^2 e^u(A_u-\rho(v)B_u)
      =e^{-2v+u}W_vW_{v-u}=E(v)E(v-u).
\]
This is the reason for retaining the factor $E(v)^2$.
We obtain
\begin{equation}\label{eq:Epair}
 \frac{\tau_k}{\mathcal T}\le
 \frac{\sinh u}{B_u A_u(A_u+wB_u)}E(v)E(v-u).
\end{equation}
We have $W_{v-u}>0$ since $A_u-c_*B_u>0$ by \eqref{eq:chainbound}.
If $\alpha<1/2$ then $v\le L_0/2\le4/3$ by the estimate
on $L_0$ in Lemma~\ref{le:ordertau}. Thus
Lemma~\ref{le:compensation} gives the result.
\end{proof}

\clearpage
\part{The last two inverse branches}\label{part:last}

\section{Which inverse meets first?}\label{sec:order}

We continue under the assumption that the negative cycle $R$
of period $m$ fails \eqref{eq:fullbound}. By
Proposition~\ref{pr:single} we can start a chain with $C_0=C$
from the splitting $R=AC$. Choose one of largest length $k$.
Such a chain exists since each new splitting decreases the
period by $|A|\ge1$.

We compare the increasing inverse $g_A$ and the decreasing
inverse $f_k$ of the last cycle. At its minimum $Y=y_k$ we
have two estimates. Proposition~\ref{pr:chain} and
\eqref{eq:tauchain} give
\[
       Y-g_A(Y)\le\mathcal T\,Y\,|f_k'(Y)|g_A'(Y).
\]
Also $C_k$ satisfies \eqref{eq:fullbound} by (ii), since its
period is strictly less than $m$. We will use these estimates
to prove that $g_A$ meets first, allowing a simultaneous meeting,
and that its last part at the meeting is positive. Otherwise we
either contradict the bound on $\tau_k$ or extend the chain.

\subsection{Normalization at the last minimum}

Take $y_k$ as unit and write $C$ for $C_k$. Thus if an inverse
in the preceding units was $f$, we now use $y\mapsto f(y_ky)/y_k$.
In particular, in the notation of Section~\ref{sec:partner},
\[
 p=|P_C|,\qquad G_C(-b)=\beta=b^\ell,\qquad
 S=G_C(b)<1<Z=G_C(-1)<\beta .
\]
Here $w=\alpha^2$. We need a realization of $A$ going from
a point in $(0,1)$ to a terminal value $v\in[1,Z)$ with all
intermediate points above one. There are two cases.
\begin{itemize}
 \item If $k=0$, let $x_R$ be the minimum of $R$ in the units
 of $C_0$. Take $v=g_C(x_R)$, so $1<v<Z$ and $g_A(v)=x_R$
 by Section~\ref{sec:record} and \eqref{eq:single}.
 \item If $k>0$, take $v=1$. The last splitting in
 \eqref{eq:chain} gives a positive landing from $g_A(1)>0$.
 Increasing $v$ slightly preserves the strict inequalities
 and gives the second realization in
 Proposition~\ref{pr:allcomparison}.
\end{itemize}
In both cases Lemma~\ref{le:space} and
Proposition~\ref{pr:allcomparison} apply. Since $S>0$ excludes
the conclusion of Lemma~\ref{le:force}, we obtain as in
Section~\ref{sec:record}
\[
 \begin{gathered}
 0<g_A(v)<S,\qquad H_C\ge pH_A(1),\\
 0<H_A(1)\le1+\alpha,\qquad p<\max\{P,1/M_0\}\le4/7 .
 \end{gathered}
\]
Here $P=13/23$, $M_0=(1+\alpha)/h_0$ and $C$ satisfies
\eqref{eq:fullbound} by (ii).
From now on $x$ denotes the value of the inverse of $A$
at one in these units. Thus $x$ may be negative when $k=0$.
We have
\begin{equation}\label{eq:newstart}
 \begin{gathered}
 x=g_A(1),\quad \lambda=P_A(1),\qquad
 a_1=1-\delta H_A(1)\in[w,1),\\
 s=1-x,\quad m_1=p\lambda,\qquad
 2\le \tau=\frac{s}{m_1}=\tau_k\le\mathcal T .
 \end{gathered}
\end{equation}
Indeed, if $\widetilde g$ is the inverse of $A$ in the
preceding units, then $g_A(y)=\widetilde g(y_k y)/y_k$.
Thus $1-x=(y_k-\widetilde g(y_k))/y_k$ and
$p\lambda=|f_k'(y_k)|\widetilde g'(y_k)$, giving
$\tau=\tau_k$ by \eqref{eq:tauchain}. The upper bound follows
from Proposition~\ref{pr:chain}. For the lower bound use the tangent
from $1$ to $b$ as in the last paragraph of the proof of
Proposition~\ref{pr:central}. It uses only $G_A(b)\le S<1$
and $H_C\ge pH_A(1)$ and gives $1-x\ge2p\lambda$.
Also
\begin{equation}\label{eq:subdiag}
 g_A(y)<y\quad(0<y\le1),\qquad
 y g_A'(y)\le\lambda\quad(0<y\le1,\ x>0).
\end{equation}
In fact $G_A(0)<0$ by \eqref{eq:firstdata}, a property
unchanged by rescaling. When we decrease the terminal point
from one, all intermediate points stay above one by the
observation after Lemma~\ref{le:meeting}. If $g_A(y)-y$ had
a first zero as $y$ increases from zero, the point $y$ would
be periodic with positive minimum. Repulsion gives
$g_A'(y)-1<0$, impossible at a first zero approached from
below. For the derivative estimate when $x>0$ apply
Lemma~\ref{le:e} with $t=1$.

We record the bounds
\begin{equation}\label{eq:disps}
 \begin{gathered}
 s\le1+7m_1/6,\qquad s\tau\le6.5,\\
 \log(\tau s^{1/5})\le\log\mathcal T+(0.17+0.14w)/5
 \quad(w\le9/16).
 \end{gathered}
\end{equation}
For $k>0$ these follow from $s<1$. For $k=0$ we have by
\eqref{eq:commonstart}
\begin{equation}\label{eq:sextra}
 s\le X+\kappa m_1,\qquad
 X=1-e^{-L_0}\le
 \begin{cases}0.931,& w\le9/16,\\1,&w>9/16.\end{cases}
\end{equation}
Here $L_0\le8/3$ in the first case, and $e^{8/3}<14.395$
gives $1-e^{-L_0}<0.931$. Substituting $m_1=s/\tau$ gives
\[
 s\le\frac{X\tau}{\tau-\kappa},\qquad
 s\tau\le X\left(\tau+\kappa+\frac{\kappa^2}{\tau-\kappa}\right).
\]
The second bound is convex in $\tau$ and increases in $\kappa$.
Use the endpoints $2$ and $5.48$ with $\kappa=7/6$ in the first
case, $2$ and $3.74$ with $\kappa=1$ in the second. Finally,
the first bound gives
\[
 \tau s^{1/5}\le X^{1/5}\frac{\tau^{6/5}}{(\tau-\kappa)^{1/5}} .
\]
The right side increases for $\tau>6\kappa/5$. Use
$\tau=\mathcal T$ for an upper bound and apply \eqref{eq:ceiling2}.

We now specify the two meetings to be compared. Increase the
terminal point of $A$ from $v$ and that of $C$ from one. Write
$t_A,t_C$ for the respective first meetings of
Lemma~\ref{le:meeting}, with value $+\infty$ for length one.
At a finite meeting the \emph{last part} consists of all turns
after the first intermediate visit to the terminal point.
Its sign is the product of the signs of these turns. The table
describes what remains to be proved.
\[
 \begin{array}{c|c|l}
 \text{order}&\text{last part}&\text{consequence}\\ \hline
 t_C\le t_A& C\text{ ends positively}
                      &\text{Lemma~\ref{le:excludepositive} excludes this}\\
 t_A\le t_C& A\text{ ends negatively}
                      &\text{Lemmas~\ref{le:excludenegative}, \ref{le:double} exclude this}\\
 t_C<t_A& C\text{ ends negatively}
                      &\text{the sequence extends by one step}\\
 t_A\le t_C& A\text{ ends positively}
                      &\text{treated in Section~\ref{sec:joint}}
 \end{array}
\]
In the third line, the extension contradicts maximality. For
simultaneous meetings both applicable restrictions must hold.

\subsection{Bounds on a common interval}

Write $t=\min\{t_A,t_C\}$. Initially we allow $t=+\infty$.
On the inverse of $C$ all intermediate points are above
$\beta$ up to terminal values strictly below $\beta$ by
Lemma~\ref{le:partner}. At $\beta$ itself the strict inequality
on this branch is Lemma~\ref{le:partnerperiod}. Thus $t_C>\beta$.
For $A$ the proof of \eqref{eq:space} gives $t_A\ge\beta$.
For $1\le y<t$ we have
\[
 g_A(y)<g_C(y).
\]
Indeed this holds up to $v$ by monotonicity and
$g_A(v)<S\le g_C(v)$.
For $v<y<t$ an equality would give two segments from the
same point to $y$ with intermediate points above $y$. Their
lengths must agree, since otherwise the end of the shorter
one would be intermediate in the longer one. They would
therefore have the same signs, contrary to their opposite
orientations. At a finite $t$ we have $g_A(t)\le g_C(t)$ by
continuity.

For $y\ge1$ define
\[
 I(y)=\frac{y^\alpha-1}{\alpha(1+\delta(y^\alpha-1)/2)},\qquad
 D(J)=1+\alpha^2 J-\alpha^2(1-\alpha^2)J^2/4 .
\]
The function $I$ gives the smallest displacement from the
tangent estimate when $H(1)\le1+\alpha$. In this section
$D(J)$ denotes the indicated polynomial, with its argument
always displayed.

\begin{lemma}[The common interval]\label{le:logspace}
The common endpoint $t$ is finite. For $U=\log t$ and
$1\le y\le t$ we have
\begin{align}
 U&\le I(t)\le\frac{s}{p+\lambda}
 \le\min\left\{\frac{1.27p}{p^2+0.23},\,5.48p,\,\frac{\sqrt{6.5}}2\right\}<1.28,
 \label{eq:smallt}\\
 g_A'(y)&\ge\lambda I'(y),\qquad
 |g_C'(y)|\ge p I'(y),\qquad yI'(y)=D(I(y))\ge1 .
 \label{eq:scaledder}
\end{align}
Moreover
\begin{equation}\label{eq:betap}
 \beta\ge\frac{1+p}{1-p}\quad(p\le1/2),\qquad
 \beta\ge3\quad(p\ge1/2).
\end{equation}
\end{lemma}

\begin{proof}
We first prove the derivative inequalities up to $\min\{t,e^4\}$.
For $C$ we have $k_G(1)\ge-\delta/2$ by \eqref{eq:kmin}
and for $A$ the same estimate follows from $H_A(1)\le1+\alpha$.
Thus for either ordinary inverse $g$, \eqref{eq:der} gives,
with $u=\alpha\log(y)/2$,
\begin{align*}
 \frac{y|g'(y)|}{|g'(1)|}&\ge yI'(y)=D(I(y))\\
 &=\frac{y^\alpha}{(1+\delta(y^\alpha-1)/2)^2}
 =\frac1{(\cosh u-\alpha\sinh u)^2}.
\end{align*}
For $y\le e^4$ we have $\tanh(u/2)\le u/2\le\alpha$.
Thus $\cosh u-1=\sinh u\tanh(u/2)\le\alpha\sinh u$ and the
positive denominator is at most one.

Since $I(1)=0$, integration gives $I(y)\ge\log y$ and
\[
 (p+\lambda)I(y)
 \le g_A(y)-x+1-g_C(y)
 =s-\big(g_C(y)-g_A(y)\big)\le s.
\]
Now $s/(p+\lambda)\le s/(2\sqrt{m_1})=\sqrt{s\tau}/2$.
Moreover $s\le1+(7/6)s/\tau$ by \eqref{eq:disps}, so
\[
 \frac{s}{p+\lambda}
 =\frac{\tau p}{1+\tau p^2/s}
 \le\frac{\tau p}{1+(\tau-7/6)p^2}
 \le\frac{5.48p}{1+(5.48-7/6)p^2}
 \le\frac{1.27p}{p^2+0.23},
\]
where the fraction $\tau p/(1+(\tau-7/6)p^2)$ increases in
$\tau$ since $1-7p^2/6>0$. For the last inequality, cross
multiplication leaves $0.0096-(31/15000)p^2>0$.
If $t\ge e^4$, the preceding estimates at $y=e^4$ give
$4\le\sqrt{6.5}/2$, which is impossible. Hence they hold all
the way to the finite endpoint $t$. This proves \eqref{eq:smallt}.

Finally, write $r=(\beta-1)/(\beta+1)$ and $p_0=\min\{p,1/2\}$.
The tangent of $G$ at one towards $-b$ gives
\[
 \frac{2p}{\beta-1}\le
 \frac{2\alpha}{1+b}+\delta(1-H_C).
\]
Since $p_0\le1/2$ and $h_0\ge D$, \eqref{eq:fullbound}
implies $H_C\ge(1+\alpha)p_0$. Substitute this and
$p\ge p_0$ in the tangent inequality. Using
$2/(\beta-1)=1/r-1$ gives
\[
 p_0/r\le1+\alpha^2 p_0
           -\alpha\tanh(\alpha\log(\beta)/2)
 \le1+\alpha^2(p_0-r)
\]
by concavity of $\tanh$. Thus $(p_0-r)(1-\alpha^2r)\le0$,
as required.
\end{proof}

\begin{lemma}[Distance to the partner]\label{le:logbeta}
We have
\begin{equation}\label{eq:hcestimate}
              \frac{\delta H_C}{p}\ge1-w-\frac1{18}
\end{equation}
and
\begin{equation}\label{eq:logbeta}
                         \log\beta\ge 2p .
\end{equation}
\end{lemma}
\begin{proof}
If $p\le1/M_0$, we have $H_C\ge(1+\alpha)p$ and the first
bound holds even without the last term. Otherwise $p<P$
and $H_C\ge h_0=(1+\alpha)/M_0$, so that
\[
       \frac{\delta H_C}{p}\ge\frac{1-w}{P M_0}
                 \ge1-w-\frac1{18}
\]
by \eqref{eq:cutlater}.

For $p\le1/2$, \eqref{eq:betap} gives $\log\beta\ge
2\operatorname{arctanh}p\ge2p$.
For $p>1/2$, put $r=(\beta-1)/(\beta+1)$.
The tangent used for \eqref{eq:betap}, now with $p$ and
$H_C$ instead of their lower bounds, gives
\[
 (p-r)(1-\alpha^2 r)
 \le r((1-\alpha^2)p-\delta H_C)\le rp/18
\]
by the estimate for $\delta H_C/p$ in \eqref{eq:hcestimate}.
If $\log\beta<2p$, then $r<\tanh p\le p-p^3/4<0.55$
by $p<3/5$ and the estimate for $\tanh$ in Section~\ref{sec:positive}. The left side
would exceed $0.45p^3/4>p^2/18$, a contradiction.
\end{proof}

The parameter of the original family is fixed. In what
follows $c$ will denote a value of $1-\delta H$ on a branch.
For any real $c$ put
\[
 I_c(y)=\frac{2}{\alpha\coth(\alpha\log(y)/2)-c}
\]
for $y>1$ with positive denominator, and set $I_c(1)=0$.
Thus $I=I_w$. To see where $I_c$ comes from, take an
ordinary inverse $g$ and its signed inverse $G$, with
$c=1-\delta H(1)$. By \eqref{eq:jet} we have
$k_G(1)=(c-\alpha)/(2\alpha)$. The tangent at one gives
\[
 \frac{|g(y)-g(1)|}{|g'(1)|}
 \ge \frac{y^\alpha-1}{\alpha(1-k_G(1)(y^\alpha-1))}
 =\frac{2}{\alpha (y^\alpha+1)/(y^\alpha-1)-c}=I_c(y).
\]
In particular $I_{a_1}$ is defined up to $t$ for the branch
of $A$. Using the corresponding derivative estimate
\eqref{eq:der} with $u=\alpha\log(y)/2$ gives
\begin{equation}\label{eq:actual}
 g_A'(y)\ge\lambda I_{a_1}'(y),\qquad
 y I_{a_1}'(y)=\frac1{(\cosh u-(a_1/\alpha)\sinh u)^2}\ge1 .
\end{equation}
Indeed $a_1\ge w$ and the positive expression in parentheses
is at most $\cosh u-\alpha\sinh u\le1$, as in
Lemma~\ref{le:logspace}.

\subsection{An exclusion for the decreasing inverse}

\begin{lemma}[The last part of the decreasing inverse]\label{le:excludepositive}
If $t_C\le t_A$, the last part at the meeting of $C$ has
negative orientation.
\end{lemma}

\begin{proof}
Suppose $C=BE$ at $t=t_C$, with $E$ positive. Write
$z_E=G_E(1)$. We have $z_E<t$ by monotonicity and $G_E(t^\alpha)=t$.
At the partner of $C$, the point $G_E(-b)$ is an intermediate
point and hence at least $\beta$. Thus $\beta\le G_E(-b)<z_E<t$.
The prefix $B$ takes one to $z_E$ with intermediate points
above $t$. At the meeting these points exceed $t$, and they
cannot cross $t$ when the terminal value of the whole word
decreases to one. As in Lemma~\ref{le:otherprefix}, the signed
inverse of $B$ extends to $-t^\alpha$ with value at most $t$.
Since $H_B(z_E)>0$ and $H_E(1)>0$, the tangents from $(z_E)^\alpha$
to $-t^\alpha$ and from $1$ to $-b$ give respectively
\[
 z_E|P_B(z_E)|\le(t-1)/2,\qquad P_E(1)\le(z_E-\beta)/2 .
\]
For example, for $B$ the factor multiplying $t-1$
in the tangent estimate is
\[
 \frac{\alpha(z_E)^\alpha}{t^\alpha+(z_E)^\alpha}
     +\frac{\delta}{2}(1-H_B(z_E))\le\frac12 .
\]
For $E$ use $\alpha/(1+b)+\delta(1-H_E(1))/2\le1/2$.
Here $H_B(z_E)>0$ follows from (i), and the sign for $E$
follows from (i) on the cycle of $t$, \eqref{eq:turns}
and \eqref{eq:dec}. Since $p=|P_B(z_E)|P_E(1)$, multiplying
the estimates gives $4p\le(t-1)(1-\beta/z_E)$. Using $z_E<t$
we obtain
\begin{equation}\label{eq:fourp}
 4p\le(t-1)(1-\beta/t).
\end{equation}
If $p\ge1/2$ then $\beta\ge3$ and $t<e^{4/3}<4$.
This contradicts \eqref{eq:fourp}.

For $p<1/2$, substitute \eqref{eq:betap} into
\eqref{eq:fourp} and multiply by $1-p$. This gives
\[
 4p(1-p)\le2(\cosh U-1)-2p\sinh U,\qquad U=\log t .
\]
For $0\le U\le4/3$ we have
$2(\cosh U-1)\le U^2+0.09U^4$. Indeed after the term
$U^4/12$ the ratio of successive terms is at most
$(4/3)^2/30$. Also $U< (1.27/0.23)p<5.6p$. Hence
\begin{align*}
 4p(1-p)&\le U^2-2pU+0.09U^4-pU^3/3\\
 &\le1.06U^2-2pU .
\end{align*}
Use \eqref{eq:smallt} to replace $U$ by $1.27p/(p^2+0.23)$
on the right, since the quadratic is increasing where it is
positive and $U>0$. We obtain
\[
 0\ge4(1-p)(p^2+0.23)^2+2(1.27)p(p^2+0.23)-1.06(1.27)^2p .
\]
But the right side is at least
\[
 0.2116-1.338p+1.84p^2+0.70p^3+2p^4 .
\]
Replacing the last two terms by their tangent at $p=1/4$
gives a lower bound $0.166-1.082p+1.84p^2>0$ by its
negative discriminant. This contradiction proves the lemma.
\end{proof}

\subsection{An exclusion for the increasing inverse}

We use a consequence of the order of two landings on the same
periodic minimum $t$. Suppose the landings have length at most
$m$ and start at $z<z'$. If the first landing $B$ is negative,
then
\begin{equation}\label{eq:distinct}
 G_B(-t^\alpha)\le z',\qquad t|P_B(t)|\le (z'-z)/2 .
\end{equation}
Indeed the interior of the interval from $z$ to
$G_B(-t^\alpha)$ goes strictly below $t$ at time $|B|$
with all earlier images at positive times above $t$. This
follows by continuing the signed inverse, since the orbit
of $t$ avoids $[0,t)$. No point of that open interval can
start the second landing. By the tangent from $t^\alpha$
to $-t^\alpha$,
\[
 G_B(-t^\alpha)-z\ge
       \frac{2t|P_B(t)|}{1-\delta H_B(t)}\ge 2t|P_B(t)|.
\]
The denominator is positive by Lemma~\ref{le:tangent} and
at most one since (i) applied to $B$ itself gives $H_B(t)>0$.
When the second landing is positive the same argument
gives $G_{B'}(-t^\alpha)\ge z$ and
$t P_{B'}(t)\le(z'-z)/2$ for that landing $B'$.

\begin{lemma}[A negative last part for the increasing inverse]\label{le:excludenegative}
If $t_A\le t_C$ and the last part at the meeting of $A$ is
negative, then $t_A=\beta<t_C$. More precisely, for a
negative cycle $N$ of minimum $\beta$ and an odd $d\ge1$,
\[
 C=N\overline N,\qquad A=CN^d ,
\]
where $\overline N$ is obtained by changing the last sign of $N$.
\end{lemma}

\begin{proof}
Suppose $A=BE$ at $t=t_A$, with $E$ negative. Thus $E$
consists of an odd number of turns around a negative cycle $N$
of minimum $t$ and $B$ is negative. Put $r=|P_E(t)|$
and $z_A=g_A(t)$, $z_C=g_C(t)$. We have
$0<g_A(v)\le z_A\le z_C<t$. There is a landing from $z_C$
at $t$, namely $C$ when $t_A<t_C$, or the prefix of $C$ at
its meeting when $t_A=t_C$. If $z_A<z_C$, apply
\eqref{eq:distinct} to the negative landing $B$ from $z_A$.
We have $P_A(t)=r|P_B(t)|$ and, by integration of
\eqref{eq:scaledder}, $z_C-z_A\le s-(p+\lambda)U$. Thus
\[
 \lambda\le t P_A(t)
 \le r(z_C-z_A)/2\le r(s-(p+\lambda)U)/2
 \le r(s-2p\lambda)/2 ,
\]
since $U\ge\log\beta\ge2p$. As $N$ admits a landing, we have
$r\le |P_N(t)|\le1/\sqrt2$ by Lemma~\ref{le:space} in its units.
Dividing by $p\lambda$ gives
$\tau\ge 2+2/(rp)>5.48$ since $p<4/7$, a contradiction.

Suppose $z_A=z_C$. The two landings agree since the first
time the common starting point reaches $t$ determines the
length and all the signs. In particular $t_A<t_C$,
as the prefix of $C$ in the case of simultaneous meetings
would be positive by Lemma~\ref{le:excludepositive}.
Hence $B=C$. If $\beta<t$ we claim
\begin{equation}\label{eq:rbelow}
 r\le\sqrt{(1-\beta/t)/2}.
\end{equation}
At terminal point $t$ the intermediate points of $C$ exceed
$t$. Thus they stay above $t$ as we vary its signed argument
in $(-t^\alpha,t^\alpha)$, with weak inequality at the
endpoints. If $\beta=t$, then $\overline C=N^2$ by
Lemma~\ref{le:partnerperiod}, so $C=N\overline N$ as asserted.

It remains to rule out $\beta<t$. The increasing inverse
$y\mapsto G_C(-y^\alpha)$ fixes $\beta$ and has derivative
less than one there by repulsion. It stays below the diagonal
up to $t$. Indeed a new fixed point would be a periodic
minimum with positive multiplier, and the derivative of the
inverse would again be less than one. This excludes a first
crossing from below. Thus $G_C(-t^\alpha)$ belongs to
$(\beta,t)$ and starts a
landing at $t$, by stopping at the first visit to $t$. As
in the proof of \eqref{eq:gap}, a landing at $t$ for $N$
starts at most at $t(1-2|P_N|^2)$. This gives
\eqref{eq:rbelow}.

Since $g_C$ is convex on $[1,t]$, we have
$1-z_C\ge(t-1)|g_C'(t)|$. Indeed $H_C(t)>0$ by (i)
and then \eqref{eq:dec} applies. Now $B=C$, so
$t|g_C'(t)|=tP_A(t)/r\ge\lambda/r$. By \eqref{eq:scaledder}
we get
\[
 s=(1-z_C)+(z_A-x)
 \ge\lambda\left(\frac{1-1/t}{r}+U\right).
\]
Write $b'=\log\beta\ge2p$. Since $s/\lambda\le5.48p$,
\eqref{eq:rbelow} implies
\[
 \sqrt2(1-e^{-U})
 \le 3.48p\sqrt{1-\beta/t}
 \le1.74 b'\sqrt{U-b'}
 \le\frac{3.48}{3\sqrt3}U^{3/2}.
\]
Here $1-\beta/t=1-e^{-(U-b')}\le U-b'$ and the maximum
of $b'\sqrt{U-b'}$ occurs at $b'=2U/3$.
But $\sqrt2(1-e^{-U})/U^{3/2}$ decreases by concavity of
$1-e^{-U}$, and is larger than $0.70$ at $U=1.28$ since
$e^{1.28}>25/7$. This contradicts $3.48/(3\sqrt3)<0.70$.
\end{proof}

\subsection{A double turn at the common endpoint}

\begin{lemma}[Excluding a double turn]\label{le:double}
The case $C=N\overline N$, $A=CN^d$ in
Lemma~\ref{le:excludenegative} is impossible.
Consequently, if $t_A\le t_C$, the last part at the meeting
of $A$ is positive.
\end{lemma}

\begin{proof}
Suppose this case occurs. We will get a lower bound on
$\tau=(1-x)/(p\lambda)$ larger than $5.48$. To estimate
$1/p$ and $1-x$ we use the two ends of the same signed inverse.
Here $t=\beta$. At $t^\alpha$ the word of $C$ is
$N\overline N$, and at $-t^\alpha$ it is $N^2$. Write
$z=g_C(t)=g_A(t)$ and put
\[
 r=|P_N(t)|,\quad r_0=\min\{r,1/2\},\quad
 J=I(t),\quad U=\log t,\quad w=\alpha^2.
\]
By \eqref{eq:smallt}, $0<U\le J<1.28$.

\subsubsection*{The derivative of the two turns}
The increasing inverse $\bar g_C(y)=G_C(-y^\alpha)$
fixes $t=\beta$ and $\bar g_C'(t)=r^2$.
We have $H_{N^2}(t)=(1-r)H_N(t)>0$ by (i). Therefore
$K_{\overline C}(t)>0$, and by \eqref{eq:dec} the same is
true throughout $[1,t]$. Since $\bar g_C$ is increasing,
\eqref{eq:curv} gives $\bar g_C''<0$. Thus its derivative
is at least $r^2$ on $[1,t]$, and integration gives the first
of the two bounds
\[
 t-\bar g_C(1)\ge r^2(t-1),\qquad
 \bar g_C(1)-1\ge\frac{2p}{1-\delta H_C}.
\]
The second inequality is the tangent from $1$ to $-1$.
Adding the two gives
\begin{equation}\label{eq:doublep}
 \frac1p\ge\frac{2}{(t-1)(1-r^2)}+\frac{\delta H_C}p
 \ge\frac{2}{(t-1)(1-r^2)}+1-w-\frac1{18}.
\end{equation}
For the last bound use \eqref{eq:hcestimate}.

We now estimate $1-z$. Let $t\beta_N$ be the partner of $N$.
By \eqref{eq:betap} applied to $N$ in its units,
$\beta_N\ge(1+r_0)/(1-r_0)$. That estimate uses only
$H_N(t)\ge(1+\alpha)r_0$, which holds by (ii) and $h_0\ge D$.
We make explicit the two segments of the word $C=N\overline N$.
At terminal point $t$, the prefix $N$ of $C$ takes $z$ to
$G_N(-t^\alpha)\in(t,t\beta_N)$, with intermediate points
above $t\beta_N$ by Lemma~\ref{le:partner}. Its $H$ is
positive by (i), since $0<z<t<G_N(-t^\alpha)$.
The last part $\overline N$ has positive $H$ at $t\beta_N$,
since it consists there of turns around a cycle of period at most
$|N|$, to which we apply (i) and \eqref{eq:turns}.
In \eqref{eq:split} the factor multiplying the $H$ of the
prefix is positive, since $\overline N$ is positive.
Apply \eqref{eq:transfer} to $\overline N$ with $t\beta_N$
as unit. This gives
\[
 H_C(t)\ge H_{\overline N}(t)\ge h(1/\beta_N)
 =\frac{1+\alpha}{1+\alpha\coth(\alpha\log(\beta_N)/2)}
 \ge (1+\alpha)\frac{r_0}{1+r_0}.
\]
For the last inequality use $\alpha\coth(\alpha u)\le\coth u$
for $u>0$ and
\[
 \coth(\log(\beta_N)/2)=(\beta_N+1)/(\beta_N-1)\le1/r_0 .
\]

The tangent from $t^\alpha$ to $1$ and $A=CN^d$ give
\begin{align*}
 1-z&\ge
 \frac{2t|g_C'(t)|}{\alpha\coth(\alpha U/2)+1-\delta H_C(t)},\\
 t|g_C'(t)|&=tP_A(t)/r^d\ge\lambda D(J)/r .
\end{align*}
As $2/J=\alpha\coth(\alpha U/2)-w$, we obtain
\begin{align}
 1-z
 &\ge\frac{\lambda J}r
 \frac{D(J)}{1+(1+w-(1-w)r_0/(1+r_0))J/2}
 \ge\frac{\lambda J}r\frac1{1+J/(2(1+r_0))}.
 \label{eq:doublez}
\end{align}
Indeed the denominator of the middle fraction is
$1+J/(2(1+r_0))+wJ(1+2r_0)/(2(1+r_0))$. Since
$D(J)\ge1+2wJ/3$ by $J<4/3$ and
$(1+2r_0)/(2(1+r_0))\le2/3$, it is at most
$D(J)(1+J/(2(1+r_0)))$.

Adding $z-x\ge\lambda J$ to \eqref{eq:doublez} and dividing
by $m_1$ gives
\begin{equation}\label{eq:doubleneed}
 5.48\ge\tau\ge
 \frac Jp\left(1+\frac1{r(1+J/(2(1+r_0)))}\right).
\end{equation}

\subsubsection*{A lower bound for the same expression}
Use $\coth u\le1/u+u/3$, proved in Section~\ref{sec:positive},
and $U<4/3$ to get
\[
 \frac{2}{J}\le\frac2U-w(1-U/6)\le\frac2U-\frac79w.
\]
Also $2/U\le 2/J+w$, so $U\ge3J/5$ by $J\le4/3$.
By the proof of Lemma~\ref{le:coth},
with $y=0$ and $z=U/2<1$ in the integral estimate, we have
$\coth(U/2)\ge 2/U+5U/32$ since $U/2<1$. Hence
\[
 \frac{2J}{t-1}=J(\coth(U/2)-1)
 \ge 2-J+\frac79wJ+\frac3{32}J^2 .
\]
Multiply \eqref{eq:doublep} by $(1-r^2)J$ and substitute
this lower bound. Collecting the coefficients of $J$ gives
\begin{equation}\label{eq:doublelower}
 \frac{(1-r^2)J}{p}\ge
 2-\left(\frac1{18}+\frac{17}{18}r^2+w(2/9-r^2)\right)J
 +\frac3{32}J^2 .
\end{equation}

If $r^2\le2/9$, the coefficient in parentheses is at most
$5/18$. Completing the square yields a lower bound of
$2-(5/18)^2(8/3)>1.79$. We also have
\[
 \frac1{1-r^2}\left(1+\frac1{r(1+J/(2(1+r_0)))}\right)
 \ge3.09 .
\]
For $r\le1/3$ the numerator is at least $1+0.6/r$ and
$3.09r^3-2.09r+0.6$ is decreasing and positive on
$[0,1/3]$. For $r\ge1/3$ the numerator is at least
$1+2/(3r)$. Applying the arithmetic-geometric mean inequality
to $1/(3r),1/(3r)$ and $3.09r^2$ gives
$2/(3r)+3.09r^2\ge3(3.09/9)^{1/3}>2.09$.
This contradicts \eqref{eq:doubleneed}, since $1.79(3.09)>5.48$.

If $r^2\ge2/9$, drop the term involving $w$ in
\eqref{eq:doublelower}. The resulting quadratic decreases
for $0\le J\le1.28$, so its value is at least
$2.08-1.21r^2$. Also $r_0\ge\sqrt2/3$ and $J\le1.28$ give
\[
 \frac{1}{1+J/(2(1+r_0))}\ge0.69 .
\]
Thus \eqref{eq:doubleneed} requires
$(2.08-1.21r^2)(r+0.69)\le5.48r(1-r^2)$ or
\[
 F(r):=4.27r^3-0.8349r^2-3.40r+1.4352\le0 .
\]
But $F''>10$ for $r\ge\sqrt2/3$, $F(0.58)>0.015$
and $|F'(0.58)|<0.06$. Taylor's formula gives
$F(r)\ge F(0.58)-F'(0.58)^2/20>0$, a contradiction.
\end{proof}

\subsection{When the shorter cycle meets first}

The two increasing branches obtained at the next meeting
cannot start in disjoint intervals. Here it is important to
continue one of them up to the partner of the new cycle.

\begin{lemma}[Identification of the prefix]\label{le:prefix}
If $t_C<t_A$, there is a negative cycle $N$ of minimum $t=t_C$
and integers $j\ge0$ and $d\ge1$, with $d$ odd, such that
\[
 C=A\overline N^{\,j} N^d .
\]
In particular $A$ is a proper prefix of $C$.
\end{lemma}

\begin{proof}
By Lemma~\ref{le:excludepositive} we have $C=BN^d$
with $B$ positive and $d$ odd. Put $r=|P_N(t)|$ and
let $t\beta_N$ be the partner of $N$ in our units.
Both $A$ and $B$ give positive landings at $t$ from
$z_A=g_A(t)$ and $z_C=g_C(t)$, respectively. Indeed
$t_C<t_A$ gives the intermediate inequalities for $A$,
and $B$ stops at the first intermediate visit to $t$ in $C$.
Also $0<g_A(v)\le z_A\le z_C<t$.
If $z_A=z_C$, the landings agree, giving the result with
$j=0$. Suppose $z_A<z_C$.

By \eqref{eq:space} the ordinary inverse of $A$ continues to
$t\beta_N$. Its intermediate points stay above $t$ for terminal
values in $(t,t\beta_N)$. Since $0<z_A<t$, we can choose $y$
slightly larger than $t$ so that
\[
        t<y<G_N(-t^\alpha),\qquad 0<g_A(y)<t.
\]
Taking $t$ as unit, the segments ending at $t$ and $y$ are the
two realizations in Proposition~\ref{pr:allcomparison} for $N$.
The estimate on $N$ holds by (ii) since $|N|<|C|<m$.
Thus $H_N(t)\ge rH_A(t)$.
As in the proof of Proposition~\ref{pr:central}, use the tangent
for $A$ from $t^\alpha$ towards $(t\beta_N)^\alpha$ and
multiply the resulting displacement in units of $t$ by $t$.
We obtain
\[
 g_A(t\beta_N)-z_A\ge2r t P_A(t)\ge2r\lambda.
\]
On the other hand by \eqref{eq:scaledder},
\[
 z_C-G_B(-t^\alpha)\ge2t P_B(t)
 = 2t|g_C'(t)|/r^d\ge 2p/r .
\]
Here the first inequality follows by the tangent for $B$
towards $-t^\alpha$ and $H_B(t)>0$.
If $g_A(t\beta_N)\le G_B(-t^\alpha)$, addition gives
\[
 s\ge z_C-z_A\ge2r\lambda+2p/r\ge4\sqrt{p\lambda},
\]
contrary to $s\tau=s^2/m_1\le6.5$.

By \eqref{eq:distinct} we have
$z_A\le G_B(-t^\alpha)<g_A(t\beta_N)$. Choose
$y\in[t,t\beta_N)$ such that $g_A(y)=G_B(-t^\alpha)$.
Starting at this point the orbit reaches $t$ after $|B|$
steps and reaches $y$ after $|A|$ steps, with intermediate
points of the latter segment above $t$. Thus $|A|\le|B|$.
If the lengths were equal, we would have $y=t$ and the same
segment would have both the positive word $A$ and the negative
word $\overline B$. Thus $|A|<|B|$. Its first $|A|$ signs
are the same in $\overline B$ and $B$, so $A$ is a proper
prefix of $B$. When we move the signed argument of $B$ from
$-t^\alpha$ to $t^\alpha$, the point at time $|A|$ stays below
$t\beta_N$, since a visit to $t\beta_N$ would give a final
image at least $t\beta_N$. At the positive argument this point
is strictly above $t$. The description of visits in Section~\ref{sec:partner}
applied to $N$ now gives $B=A\overline N^{\,j}$ with $j\ge1$.
\end{proof}

\begin{proposition}[Order of the two meetings]\label{pr:AN}
For a longest sequence \eqref{eq:chain} we have $t_A\le t_C$.
The last part of $A$ at this meeting is positive.
\end{proposition}

\begin{proof}
Suppose $t_C<t_A$. We will show $C=A N$ with $N$ negative
and $A$ landing at $t_C>\beta$ from a strictly positive
point. This will extend \eqref{eq:chain} by one more splitting.

Write $C=B N^d$ with $B=A\overline N^{\,j}$ as in
Lemma~\ref{le:prefix}. Let $S_N$ and $\beta_N$ be the two
endpoints of \eqref{eq:partner} for $N$ in the units of $t$.
Put
\[
 r=|P_N(t)|,\quad z_A=g_A(t),\quad z_C=g_C(t),\quad
 n=t|P_C(t)|,\quad m_1=p\lambda .
\]
By \eqref{eq:scaledder}, $n\ge p$. In all cases $A$ is a
positive landing at $t$. As in the proof of Lemma~\ref{le:prefix}
it follows that
\begin{equation}\label{eq:nextroom}
 z_A+2r tP_A(t)\le g_A(t\beta_N)\le t S_N,\qquad
 1-S_N\ge2r^2.
\end{equation}

Suppose $j\ge1$. Then $z_C>z_A$ and as in the proof of
Lemma~\ref{le:prefix} we have $z_C-z_A\ge2tP_B(t)\ge2p/r$.
Also $z_C\ge g_A(G_N(-t^\alpha))$. Indeed, to compute $z_C$
we apply the increasing inverse of $\overline N$ to $t$
exactly $j$ times and then apply $g_A$. The successive values
increase, starting with $G_N(-t^\alpha)>t$.
The tangent for $A$ from $t^\alpha$ to $G_N(-t^\alpha)^\alpha$
gives $z_C-z_A\ge2r tP_A(t)\ge2r\lambda$.
Indeed in \eqref{eq:grow} one can use $t_1$ in place of $b$
in the proof of \eqref{eq:nextroom}, since
$H_N(t)\ge rH_A(t)$. Taking the geometric mean of $2r\lambda$
and $2p/r$ gives $z_C-z_A\ge2\sqrt{m_1}$. As $g_C$ decreases,
$z_C\le1$. Also $z_A-x\ge\lambda U\ge2m_1$, so
$s\ge2\sqrt{m_1}+2m_1$. Subtract $2m_1$, square and divide by
$m_1$, using $m_1=s/\tau$. We get
\[
 4\le s\tau(1-2/\tau)^2\le6.5(1-2/5.48)^2<4 .
\]
Thus $j=0$ and $z_A=z_C=z$.

If $d\ge3$, then $tP_A(t)=n/r^d$. By \eqref{eq:nextroom},
$t-z\ge t(1-S_N)+2n/r^{d-1}$. Since $n\ge p$ and $r<1$,
\[
 t-z\ge 2tr^2+2p/r^2\ge4\sqrt{pt}.
\]
At the meeting $H_C(t)\ge0$ by \eqref{eq:comp} applied to
the splitting formula, since $H_N(t)\ge rH_A(t)$ and
$d$ is odd. By \eqref{eq:dec} the decreasing inverse of
$C$ is convex on $[1,t]$, so $1-z\le p(t-1)$. Hence
$4\sqrt{pt}\le t-z\le(1+p)(t-1)$. Divide by
$2\sqrt t(1+p)$ to get, with $U=\log t$,
\[
 \sinh(U/2)\ge\frac{2\sqrt p}{1+p}.
\]
But $U<1.28$ and $U<5.48p$ by \eqref{eq:smallt}.
Since $\sqrt p/(1+p)$ increases for $0<p<1$, this requires
\[
 \frac{\sinh(U/2)}{\sqrt U}\ge
 \frac{2\sqrt{5.48}}{5.48+U}.
\]
The left side increases and the right side decreases.
At $1.28$ the left side is below $0.61$ and the right side
exceeds $0.69$, a contradiction. The former bound follows
from the series for $\sinh(0.64)$ by bounding the tail
starting at degree three by a geometric series of ratio
$0.64^2/20$.

Hence $d=1$. As $z>0$ and $t_C>\beta$, the resulting
splitting $C=A N$ contradicts the maximality of $k$.
This proves $t_A\le t_C$. Lemmas~\ref{le:excludenegative}
and~\ref{le:double} give the last assertion.
\end{proof}

\section{A positive last part and the partner of the cycle}\label{sec:joint}

We prove that the meeting of $A$ occurs at the partner
$\beta$ of $C$. This determines the end of the word $A$.
We start with two estimates for positive landings.

The reason for studying positive landings is that at the
meeting of $A$ we can write $A=BE$ with $E$ positive by
Proposition~\ref{pr:AN}. The prefix $B$ is a positive landing.
Since $g_A'(t)=P_B(t)P_E(t)$ and the inverse derivative of
the last part has modulus less than one, a lower bound on
$g_A'(t)$ forces the derivative of the prefix to be large.
We will prove an upper bound on this derivative. In this part
$e=\exp(1)$.

\subsection{How large can the derivative of a landing be?}

\begin{lemma}[Derivative at a positive landing]\label{le:eupper}
For a positive landing $B$ from a strictly positive point
as in Lemma~\ref{le:e} we have $P_B(t)<e$. More precisely, let
$t$ be its terminal point, $g(y)=g_B(ty)/t$ its inverse in
units of $t$ and $q$ its first meeting value in those units.
For finite $q$ we have
\begin{equation}\label{eq:landingmeet}
                 q g'(q)\le e(q-g(q))/2 .
\end{equation}
\end{lemma}

\begin{proof}
We prove both assertions by induction on $|B|$. For length
one the meeting value is infinite. At a finite meeting write
$B=B_1V$, where $B_1$ is the prefix and $V$ consists of complete
turns. Put $z=g(q)$, so $0<z<q$. In these units $B_1$ lands
at $q$ from $z$ and $g'(q)=P_{B_1}(q)P_V(q)$. We show that
one factor has modulus at most $(1-z/q)/2$ and the other
has modulus less than $e$.

If the last part is negative, the prefix is negative.
Its inverse derivative has modulus at most $(1-z/q)/2$
by the tangent towards the opposite sign. Indeed its signed
inverse takes $-q^\alpha$ to a point at most $q$ and $H>0$
by (i) at the original landing on $q$. The last part has
inverse derivative of modulus less than one.

If the last part is positive, its inverse derivative is
at most $(1-z/q)/2$. Indeed, for a positive cycle $N$ at $q$
the opposite inverse of one period at $q$ starts at or above
$z$. Every point strictly between $G_N(-q^\alpha)$ and $q$
goes below $q$ without a visit to $q$, which excludes the
starting point of the landing. Thus the tangent as in
Lemma~\ref{le:space} gives
$2qP_N(q)\le q-G_N(-q^\alpha)\le q-z$.
Additional turns decrease the derivative by repulsion.
For an even number of turns around a negative cycle $N$, the
same lemma and \eqref{eq:gap} give $z\le q(1-2|P_N(q)|^2)$.
The prefix in these two cases is a shorter positive landing,
so its derivative is less than $e$ by induction. This proves
\eqref{eq:landingmeet}.

We now bound $g'(1)=P_B(t)$. If $g'(1)\ge e$,
Lemma~\ref{le:e} gives $H_B(1)\le1+\alpha$ in the new units.
Thus the proof of \eqref{eq:scaledder} applies for
$1\le y\le\min\{e,q\}$ and yields $g'(y)\ge e/y$.
If $q\ge e$, integration gives $g(e)\ge g(1)+e>e$,
contrary to Lemma~\ref{le:meeting}. This settles the case
of length one. If $q<e$, the same integration gives
$z\ge g(1)+e\log q>e\log q$, so
\[
 e\le qg'(q)\le\frac e2(q-z)
 <\frac e2(q-e\log q)\le e/2 ,
\]
where the last inequality uses $1\le q\le e$. This is a
contradiction.
\end{proof}

\subsection{Continuing a positive landing in the opposite direction}

We give a refinement of Lemma~\ref{le:eupper}. If a positive inverse
has a large derivative, we can use the opposite sign on an interval
larger than the one given by the landing. To see this we use a
point on the original branch as an endpoint for the opposite one.

\begin{lemma}[A positive landing with large derivative]\label{le:longlanding}
Let $B$ be a positive landing as in Lemma~\ref{le:e}, using
the minimum of its target cycle as unit. Write $g$ for its
ordinary inverse, $z=g(1)>0$ and $\mu=g'(1)$. Put $w=\alpha^2$.
If $\mu\ge1.85$ and $w\le9/16$, then for $0<y\le1$ we have
\begin{equation}\label{eq:longa}
 1-\delta H_B(y)\ge w+(0.45+0.025w)w(1-w).
\end{equation}
Take $b_0=w$ or, if $\mu\ge1.85$, any
$b_0\in[w,1)$ with $1-\delta H_B(1)\ge b_0$. Then
\begin{equation}\label{eq:longdiag}
 \mu\le (e-z)\frac{\alpha\coth(\alpha/2)-b_0}{2}.
\end{equation}
\end{lemma}

\begin{proof}
Let $q$ be the first meeting of $g$, possibly infinite.
We use \eqref{eq:landingmeet} when $q$ is finite.

Suppose $\mu\ge1.85$. We claim that
\[
 q>e^{v_*},\qquad v_*=\frac43+\frac12\min\{w,9/16\}.
\]
Otherwise write $q=e^v$, so $0<v\le v_*<4$. As in the
proof of \eqref{eq:scaledder}, $qg'(q)\ge\mu$ and
$g(q)\ge z+\mu I(q)>\mu I(q)$. Thus \eqref{eq:landingmeet}
requires $e^v=g(q)+(q-g(q))>\mu(I(q)+2/e)$. By
$\alpha\coth(\alpha v/2)\le 2/v+wv/6$ we have
\[
 I(e^v)\ge\frac{v}{1-wv(1-v/6)/2}
 \ge v+wv^2(1-v/6)/2 .
\]
Consequently $e^v>1.85(v+2/e+wv^2(1-v/6)/2)$. We show
the reverse inequality. On $[0,4/3]$ the convex function
$e^v-1.85(v+2/e)$ is negative at both endpoints. On
$[4/3,v_*]$ use $v^2(1-v/6)/2\ge56/81$. With
$b'=\min\{w,9/16\}$ it suffices to check
\[
 e^v\le1.85(v+2/e+56b'/81).
\]
The difference of the left and right sides is convex in $v$.
At $4/3$ we are done, and at $v_*=4/3+b'/2$ it is convex in
$b'$. Thus the only new endpoint is $b'=9/16$, $v_*=155/96$.
The bounds $e^{4/3}<3.795$, $e^{155/96}<5.05$ and $e<49/18$
give the claim.

For $w\le9/16$ put $s=g(e^{v_*})$. Since
$s>\mu I(e^{v_*})$ and $1.85v_*=(37/15)(1+3w/8)$, taking
logarithms in the first lower bound for $I$ and using
$-\log(1-z)\ge z$ for $0\le z<1$ gives
\[
 \log s>\log(37/15)+\log(1+3w/8)+14w/27>0.9+0.85w.
\]
Here we used $v_*(1-v_*/6)/2\ge14/27$ and
$\log(1+d)\ge d/(1+d/2)$ for $d\ge0$, obtained by differentiation.
In fact $(3/8)/(1+3w/16)+14/27>0.85$ on this interval.
Note that $1<s<e^{v_*}$ by Lemma~\ref{le:meeting}.
Continue from the signed argument $e^{\alpha v_*}$ down to
$-s^\alpha$. All intermediate points stay above $s$. Indeed,
an equality would give a terminal point at most $e^{v_*}$
after fewer than $|B|$ steps starting at $s$, whereas all
intermediate points of the segment from $s$ to $e^{v_*}$
are greater than $e^{v_*}$. At $-s^\alpha$ the initial point
is below $s$ and the original landing is a witness since it
ends at one and all its intermediate points are above $s$.
The latter assertion follows from the same continuation
at signed argument $1$. Thus (i) gives $H>0$ at the opposite
end. Write $G=G_B$. Then $k_G(-s^\alpha)\ge-\sigma/s^\alpha$.
Applying \eqref{eq:k} from $-s^\alpha$ to $y^\alpha$ as in
Lemma~\ref{le:e}, we get
\[
 k_G(y^\alpha)\ge-\frac{\sigma}
             {(1+\sigma)s^\alpha+\sigma y^\alpha}.
\]
In $1-\delta H_B(y)=\alpha+2\alpha y^\alpha k_G(y^\alpha)$,
the resulting lower bound is smallest at $y=1$. Thus for
$0<y\le1$ and $L=0.9+0.85w$ we obtain
\begin{align*}
 1-\delta H_B(y)
 &\ge\alpha\,\frac{(1+\alpha)s^\alpha-\delta}
                      {(1+\alpha)s^\alpha+\delta}\\
 &=w+\frac{\alpha(1-w)}{\coth(\alpha\log(s)/2)+\alpha}
 \ge w+w(1-w)\frac L{2+wL(1+L/6)} .
\end{align*}
Here we used the decrease of $\coth$ and its upper bound
at $\alpha L/2$. To get \eqref{eq:longa} multiply by the
positive denominator. Since $L-2(0.45+0.025w)=0.8w$, it
suffices that $(0.45+0.025w)L(1+L/6)\le0.8$, which follows
by taking $w=9/16$.

We now prove \eqref{eq:longdiag} for arbitrary $\mu$. Take
$J=I_{b_0}$ as defined before \eqref{eq:actual}. Its denominator
is positive for $1<y\le e$, since
$\alpha\coth(\alpha\log(y)/2)\ge2$.
We have $b_0\le1-\delta H_B(1)$, by Lemma~\ref{le:e} when
$b_0=w$. Thus for $1\le y\le\min\{q,e\}$ the tangent bound
gives $g(y)\ge z+\mu J(y)$ since $I_c(y)$ increases with $c$.
The desired bound is exactly $\mu J(e)\le e-z$. If $q>e$
this follows from $g(e)<e$. If $q\le e$, the estimate
$q>e^{v_*}$ proved for $\mu\ge1.85$ implies $\mu<1.85$, so
$b_0=w$. Here $J=I$ is concave, since
$I'(y)=y^{-\delta}/(1+\delta(y^\alpha-1)/2)^2$ decreases.
As $qg'(q)\ge\mu$, \eqref{eq:landingmeet} gives
$2\mu/e\le q-g(q)$. By convexity of $y-z-\mu I(y)$ on
$[1,e]$ we obtain
\[
 2\mu/e\le q-z-\mu I(q)\le\max\{1-z,e-z-\mu I(e)\}.
\]
If $\mu I(e)>e-z$, we would have $\mu\le e(1-z)/2$
and consequently $\mu I(e)\le e(1-z)(e-1)/2<e-z$,
since $I(e)\le e-1$ and $e<3$. This proves the claim.
\end{proof}

In particular, for every positive landing in this lemma,
taking $b_0=w$ and using the upper bound on $\coth$ gives
\begin{equation}\label{eq:landingbound}
                \mu\le(1-5w/12)(e-z).
\end{equation}
When $P_B(t)$ is large we will use \eqref{eq:longa} to improve
this bound in Section~\ref{sec:end}.

\subsection{The positive turns at the meeting}

\begin{lemma}[Separation of two minima]\label{le:separate}
Let $E$ consist of one or more turns around a cycle of minimum
$t$, with $P_E(t)>0$. If $\beta<t$ is the minimum of a
periodic orbit, then
\[
 \beta\le G_E(-\beta^\alpha)<G_E(y^\alpha)<t
 \qquad (0<y<t).
\]
If $\beta=0$ we use the continuous extension of $G_E$ at zero.
\end{lemma}

\begin{proof}
First let $E$ be the shortest word of positive orientation
consisting of complete turns. It is one turn for a positive
cycle and two for a negative cycle. Its signed inverse exists
on $[-t^\alpha,t^\alpha]$. For one turn this follows from the
observation after Lemma~\ref{le:meeting}. For two turns, first
apply the signed inverse of the last period. Its values lie
between $t$ and its partner, where the ordinary inverse of
the preceding period is defined by Lemma~\ref{le:partner}.

The increasing ordinary inverse fixes $t$ with derivative in
$(0,1)$, so it lies above the diagonal just to the left of $t$.
If it met the diagonal again in $(0,t)$, at the last such
intersection its derivative would be at least one, violating
repulsion. Thus $G_E(y^\alpha)>y$ for $0<y<t$.
For $0<\beta<t$ start at $G_E(\beta^\alpha)>\beta$ and
decrease the signed argument to $-\beta^\alpha$. In the interior
of this interval the terminal value is below $\beta$, so the
initial point cannot cross $\beta$. Thus $G_E(-\beta^\alpha)
\ge\beta$. If $\beta=0$ this last bound follows by continuity
as $y\downarrow0$. Strict monotonicity gives the other two
inequalities in the statement. For additional turns compose
with copies of the increasing ordinary inverse just considered,
which maps $[\beta,t)$ into itself, with its continuous value
at zero understood.
\end{proof}

\begin{proposition}[Meeting at the partner]\label{pr:partnerfirst}
We have $t=t_A=\beta<t_C$ and $A=B\overline C^{\,j}$,
where $B$ is a nonempty positive landing at $t$ and $j\ge1$.
\end{proposition}

\begin{proof}
By Proposition~\ref{pr:AN} we
can write $A=BE$ at $t=t_A$ with $P_E(t)>0$. As $A$
is positive, $B$ is a positive landing at $t$ from $g_A(t)>0$.
Suppose $\beta<t$. Put
\[
 z_E=G_E(1),\quad h_1=\log(z_E/\beta),\quad
 E_0=et-g_A(t),\quad L=\lambda/E_0 .
\]
Here $z_E$ is the point at the junction of $B$ and $E$ when
the word $A$ ends at one.
By \eqref{eq:landingbound} applied with $t$ as unit,
$tP_B(t)\le et-g_A(t)=E_0$. Also $\beta<z_E<t$ by
Lemma~\ref{le:separate}. The estimate on $H_A(1)$ will use
both the position $z_E$ and the derivative $P_E(1)$ of this
point with respect to the terminal value.

\subsubsection*{The length of the interval from $\beta$ to $t$}
The tangent for $G_E$ from $1$ to $-\beta^\alpha$ gives
\[
 2P_E(1)\le(z_E-\beta)
 \left(1-\alpha\tanh(\alpha\log(\beta)/2)-\delta H_E(1)\right).
\]
Since $H_A(1)=H_E(1)+P_E(1)H_B(z_E)/z_E$, we obtain
\begin{align*}
 a_1&\ge\alpha\tanh(\alpha\log(\beta)/2)
     +\frac{P_E(1)}{z_E}\left(\frac{2z_E}{z_E-\beta}-\delta H_B(z_E)\right)\\
 &\ge \alpha^2\min\{p,1/2\}+ L\frac{z_E+\beta}{z_E-\beta}
 \ge\frac{\alpha^2U}6+\frac{2L}{h_1}.
\end{align*}
Here we used $\lambda=P_B(z_E)P_E(1)$ and
$z_EP_B(z_E)\le tP_B(t)\le E_0$ by Lemma~\ref{le:e}.
This gives $P_E(1)/z_E\ge L$, while $\delta H_B(z_E)\le1$.
Also $\tanh(\log(\beta)/2)\ge\min\{p,1/2\}$ by
\eqref{eq:betap}. For the last line use concavity of
$\tanh$, $U\le\min\{6p,3\}$ by \eqref{eq:smallt}, and
$(z_E+\beta)/(z_E-\beta)=\coth(h_1/2)\ge2/h_1$.
Subtracting this lower bound on $a_1$ from
$\alpha\coth(\alpha U/2)\le2/U+wU/6$ gives
\[
 0<\frac2{I_{a_1}(t)}\le\frac2U-\frac{2L}{h_1},
 \qquad I_{a_1}(t)\ge U+\frac{U^2L}{h_1-UL}.
\]

We also have $t-z_E\ge(t-1)P_E(t)$, by concavity of the
ordinary inverse of $E$. Its $H$ at $t$ is positive, so
\eqref{eq:dec} applies. Since $P_E(t)=P_A(t)/P_B(t)\ge L$
by \eqref{eq:actual} and $tP_B(t)\le E_0$, we have
$\log(t/z_E)\ge(t-z_E)/t\ge (1-e^{-U})L$. Consequently
\[
 h_1=U-\log\beta-\log(t/z_E)\le U-2p-(1-e^{-U})L
\]
by \eqref{eq:logbeta}. In particular $U>2p$. Integrating
\eqref{eq:actual} and \eqref{eq:scaledder} from $1$ to
$t$ and using $g_A(t)\le g_C(t)$ gives
\[
 s\ge pU+\lambda I_{a_1}(t).
\]
Divide by $p\lambda$ and put $z=U/p>2$ and $d=1+(1-e^{-U})/U$.
In the lower bound for $I_{a_1}(t)$ the denominator satisfies
\[
 0<h_1-UL\le U(1-2/z-dL).
\]
Using this upper bound and $L=\lambda/E_0$ gives
\begin{equation}\label{eq:three}
 5.48\ge\tau\ge\frac U\lambda + z +
  \frac{z\lambda}{E_0(1-2/z)-d\lambda}.
\end{equation}
The denominator is positive by $h_1-UL>0$.

\subsubsection*{Using the displacement of the prefix}
We will show that \eqref{eq:three} is impossible. The term
$E_0=et-g_A(t)$ contains the unknown $g_A(t)$. To remove it
use
\[
 g_A(t)\ge 1-s+\lambda U
          \ge 1-\lambda U(5.48/z-1),
\]
where $s=\tau p\lambda$ and $z=U/p$. Put $M'=e^{1+U}$ and
\[
 d'=d-U\,\frac{(5.48-z)(z-2)}{z^2}.
\]
Then $E_0(1-2/z)-d\lambda\le (M'-1)(1-2/z)-d'\lambda$.
The maximum of $(5.48-z)(z-2)/z^2$ on $[2,5.48]$ is
$(5.48-2)^2/(8\cdot5.48)<0.277$, by completing the square
in $1/z$. Thus
\begin{equation}\label{eq:threeprime}
 5.48\ge \frac{U}{\lambda}+z+
       \frac{z\lambda}{(M'-1)(1-2/z)-d'\lambda},
 \qquad d'\ge 1+\frac{1-e^{-U}}{U}-0.277U.
\end{equation}

For $0.30\le U\le1.28$ take lower bounds $a$ for $U/(M'-1)$
and $b$ for $d'$ as follows,
\[
\begin{array}{c|cc}
 U&a&b\\\hline
 [0.30,0.50]&0.112&1.6\\
 {[0.50,1.28]}&0.14&1.2
\end{array}
\]
To check the first column it suffices to compare $U$ and
$a(e^{1+U}-1)$ at both endpoints, by convexity. For the second
use the decrease of $(1-e^{-U})/U$. Put
\[
 q=\frac{U}{(M'-1)(1-2/z)},\qquad u=\sqrt{(z-2)/a}.
\]
The last fraction of \eqref{eq:threeprime} is
$zq/(U/\lambda-d'q)$ with positive denominator, and
$q\ge az/(z-2)=z/u^2$. Split $U/\lambda$ as
$d'q+(U/\lambda-d'q)$ and apply the arithmetic-geometric mean
inequality to the second term and the fraction. We get
\begin{align*}
 5.48&\ge z+d'q+2\sqrt{zq}\\
 &\ge(2+a u^2)(1+2/u+b/u^2)\\
 &\ge 2+ab+3(4a)^{1/3}+3(2ba^2)^{1/3}.
\end{align*}
In the last line group $au^2+2/u+2/u$ and
$au+au+2b/u^2$. The lower bounds in the two rows exceed
$5.50$ and $5.72$, respectively.

For $0<U\le0.30$ we have $d'\ge1.7$. Drop $U/\lambda$
in \eqref{eq:threeprime} and solve for $\lambda$ to get
\[
 \frac{\lambda}{M'-1}
 \le\frac{(5.48-z)(z-2)}{z(1.7\cdot5.48-0.7z)}<\frac18 .
\]
For the strict inequality cross multiply. The quadratic
$(8-0.7)z^2-(8(5.48+2)-1.7\cdot5.48)z+16\cdot5.48$
has negative discriminant and positive leading coefficient.
As $e^{1.30}<3.68$ we obtain $\lambda<0.34$.

Now $x<\lambda-\lambda\log\lambda$. Indeed for $x>0$ integrate
$g_A'(y)\le\lambda/y$ from $\lambda$ to one and use
$g_A(\lambda)<\lambda$ by \eqref{eq:subdiag}. For $x\le0$
the right side is positive. Thus
\[
 0.86<1/\lambda+\log\lambda-1
      <s/\lambda=p\tau<2.74 U\le0.822,
\]
where the first inequality follows by evaluating the decreasing
function at $0.34$. This proves that $\beta<t$ is impossible.

Thus $t_A=\beta<t_C$. By Lemma~\ref{le:partnerperiod},
$\overline C$ is the shortest positive word of full turns
around the cycle of $\beta$. As $E$ is positive, it is a
repetition of $\overline C$.
\end{proof}

\section{Using both sides of the signed inverse at the partner}\label{sec:both}

We will prove that the meeting at the partner described in
Proposition~\ref{pr:partnerfirst} requires $\log t>0.48$.
We first estimate the lengths of three intervals and the
displacements of the two inverse branches on $[1,t]$. We
use these estimates directly for small $\log t$. In
Section~\ref{sec:end} we combine them by the arithmetic-geometric
mean inequality to exclude the remaining values of $\log t$.

\subsection{Three intervals}

Here $t=t_A=\beta$, and $A=B\overline C^{\,j}$, $j\ge1$.
We estimate the product $p\lambda$ from above. The idea is
to divide the interval $[1,t]$ at $G_C(0)$ and $Z=G_C(-1)$,
as in Figure~\ref{fig:partner}. We use the tangent at $1$
on the first interval and the tangent
at $-1$ on the other two. The same derivative at $-1$ occurs in
the two estimates, which is useful when we add the logarithms
of the three length ratios.

We single out the last copy of $\overline C$ in $A$.
When the terminal point is one this copy starts at $Z$,
so the preceding prefix ends at $Z$. We now use $L$ for
the derivative of this prefix with respect to $\log y$ at
$y=Z$. Put
\[
 B_0=B\overline C^{\,j-1},\quad
 \bar g(y)=G_C(-y^\alpha),\quad
 L=Z P_{B_0}(Z),\quad \bar\lambda=\frac{\bar g'(1)}{Z}.
\]
Both derivatives can be written using $u=\log y$,
\[
 L=\left.\frac{d}{du}g_{B_0}(e^u)\right|_{u=\log Z},
 \qquad \bar\lambda=\left.\frac{d}{du}\log\bar g(e^u)\right|_{u=0}.
\]
Thus $\bar\lambda$ measures the change in the logarithm of
the point joining $B_0$ to $\overline C$ when we vary the
logarithm of the endpoint of $A$. The factor $L$ converts
this change into the displacement of the initial point.
By the chain rule
\[
 g_A(y)=g_{B_0}(\bar g(y)),\qquad \bar g(1)=Z,\qquad
                         \lambda=L\bar\lambda.
\]

\begin{lemma}[The derivative of the prefix]\label{le:prefixder}
For $1\le y\le t$ we have
\begin{equation}\label{eq:prefixder}
 0<1-\delta H_{B_0}(y)<1,\qquad
 L\le tP_B(t)\bar g'(t)^{j-1}<et .
\end{equation}
\end{lemma}
\begin{proof}
For $j=1$ we have $B_0=B$, a positive landing from a strictly
positive point. Lemma~\ref{le:e} gives
$1-\delta H_B(y)\ge w>0$, and $H_B(y)>0$ follows from
(i) at $t$ and \eqref{eq:dec}. We also have
$H_{\overline C}(y)>0$ for $1\le y\le t$. Indeed
$\overline C$ consists at $t$ of one or two turns about
a cycle of period at most $|C|$, so use (i),
\eqref{eq:turns} and \eqref{eq:dec} again.

Suppose now $0<\delta H_V<1$ on $[1,t]$ for a prefix $V$
already obtained. Since $\bar g$ maps $[1,t]$ into itself,
\eqref{eq:split} gives
\[
 0<\delta H_{V\overline C}(y)
   =\delta H_{\overline C}(y)
       +\frac{y\bar g'(y)}{\bar g(y)}\delta H_V(\bar g(y))
   <\delta H_{\overline C}(y)+\frac{y\bar g'(y)}{\bar g(y)} .
\]
The last expression is less than one. Indeed the tangent at
$-y^\alpha$ towards $y^\alpha$ gives
\[
 1-\delta H_{\overline C}(y)
 \ge\frac{2y\bar g'(y)}{\bar g(y)-g_C(y)}
 >\frac{y\bar g'(y)}{\bar g(y)}
\]
since $g_C(y)\ge S>0$. This proves the first assertion by
induction. By \eqref{eq:curv},
\[
 \frac{d}{dy}\big(yP_{B_0}(y)\big)
           =(1-\delta H_{B_0}(y))P_{B_0}(y)>0 .
\]
Thus $L\le tP_{B_0}(t)=tP_B(t)\bar g'(t)^{j-1}$ since
$\bar g(t)=t$. Now $\bar g'(t)<1$ by repulsion and
$P_B(t)<e$ by Lemma~\ref{le:eupper}.
\end{proof}

We use $U=\log t$ and write the three logarithmic derivatives
$1-\delta H$ at the indicated terminal points as $c,c_-,\nu$.
The other constants depend only on $U$ and the order. Put
\[
 \begin{gathered}
 U=\log t,\quad d=\alpha\coth(\alpha U/2),\quad
 R_0=\frac{U}{6\tanh(U/6)},\qquad
 Q=\frac{U(d+\alpha)}2,\\
 c=1-\delta H_C,\qquad c_-=1-\delta H_{\overline C}(1),\qquad
 \nu=1-\delta H_{B_0}(Z).
 \end{gathered}
\]
Thus $Q=\alpha U/(1-e^{-\alpha U})$. Applying
\eqref{eq:split} to $A=B_0\overline C$ gives
\[
 H_A(1)=H_{\overline C}(1)+\bar\lambda H_{B_0}(Z),\qquad
 a_1=c_--(1-\nu)\bar\lambda .
\]
The tangents for $G_C$, $G_{\overline C}$ and $G_A$ give
positive denominators for $I_c(t)$, $I_{c_-}(t)$ and
$I_{a_1}(t)$, respectively.

\begin{lemma}[The three lengths]\label{le:threelogs}
Put $h=(c_-+\alpha-\bar\lambda)/(d+\alpha)$. Then $0<h<1$ and
\begin{equation}\label{eq:widths}
 \frac{2p}{U(c+p+\alpha)}
    +\frac{\bar\lambda}{Qh(1-h)}
 \le\frac{1}{R_0},\qquad
 I_{a_1}(t)=\frac{U}{Q(1-h)-\nu \bar\lambda U/2}.
\end{equation}
In particular,
\begin{equation}\label{eq:widthproduct}
 p\lambda\le \frac{L(c+p+\alpha)UQ}{32 R_0^2}.
\end{equation}
\end{lemma}

\begin{proof}
The two tangents towards zero and the tangent from $-1$
towards $-t^\alpha$ give
\[
 G_C(0)\ge1+\frac{2p}{c+\alpha},\quad
 \frac{G_C(0)}Z\le 1-\frac{2\bar\lambda}{c_-+\alpha},\quad
 \frac tZ\ge1+\frac{2\bar\lambda}{d-c_-}.
\]
For example $G_C'(-1)=-Z\bar\lambda/\alpha$ and
$k_{G_C}(-1)=(\alpha-c_-)/(2\alpha)$. The lower chord
estimate from $-1$ to zero gives
\[
 Z-G_C(0)\ge\frac{Z\bar\lambda/\alpha}{1-k_{G_C}(-1)}
            =\frac{2Z\bar\lambda}{c_-+\alpha}.
\]
For the tangent from $-1$ to $-t^\alpha$ use
$2\alpha/(t^\alpha-1)=d-\alpha$.
Thus $c_-+\alpha>2\bar\lambda$ and $d>c_-$, so $0<h<1$.

The points $1<G_C(0)<Z<t$ divide $[1,t]$ into three intervals.
In the coordinate $\log y$ their lengths add up to $U$. Apply
$\tanh$ to half of each length. On the middle interval, for
example, we get
\[
 \tanh\left(\frac12\log\frac{Z}{G_C(0)}\right)
 =\frac{1-G_C(0)/Z}{1+G_C(0)/Z}
 \ge\frac{\bar\lambda}{c_-+\alpha-\bar\lambda}.
\]
Using the other two bounds in the same way and the concavity
of $\tanh$ on the positive half-line gives
\[
 \frac{p}{c+p+\alpha}+\frac{\bar\lambda}{c_-+\alpha-\bar\lambda}
     +\frac{\bar\lambda}{d-c_-+\bar\lambda}\le 3\tanh(U/6).
\]
The last two denominators are $(d+\alpha)h$ and
$(d+\alpha)(1-h)$. This is the reason for the choice of $h$.
Add the two fractions and divide the inequality by $U/2$,
using $Q=U(d+\alpha)/2$ and $R_0=U/(6\tanh(U/6))$.
For the second equality of \eqref{eq:widths} use
$d-a_1=(d+\alpha)(1-h)-\nu \bar\lambda$ in $I_{a_1}(t)=2/(d-a_1)$.
Finally the product of the two terms on the left of the
first inequality is at most $1/(4R_0^2)$, so
\[
 p\lambda=pL\bar\lambda\le
 \frac{L(c+p+\alpha)UQ}{8R_0^2}\,h(1-h).
\]
Use $h(1-h)\le1/4$ to conclude.
\end{proof}

We will also use $\log(t/Z)\ge \bar\lambda U$. Indeed
$\log(t/Z)\ge 2\bar\lambda/(d-c_-+\bar\lambda)$ by the last tangent in the proof of
Lemma~\ref{le:threelogs} and $\log r\ge2(r-1)/(r+1)$ for $r\ge1$.
To bound the denominator, the tangent from $-1$ to $1$ gives
$Z-1\ge2Z\bar\lambda/c_-$, so $c_->2\bar\lambda$. Also, writing $G=G_C$, we have
\[
 c=\alpha(1+2k_G(1)),\qquad c_-=\alpha(1-2k_G(-1)).
\]
By \eqref{eq:k}, $1+2k_G(1)\ge1/(1-2k_G(-1))$. Thus
$cc_-\ge w$ and $c_-\ge w$ since $0<c\le1$. Consequently
\[
 d-c_-+\bar\lambda\le 2/U+wU/6-w/2\le 2/U
\]
since $U<1.28$. This proves the claim.

\subsection{The two displacements}

Put $z=g_B(t)=g_A(t)$. Recall that $g_C$ decreases from one
and $g_A$ increases from $x$. We will use $E$ for a lower
bound on the first displacement and $F$ for a lower bound
on the second displacement divided by $m_1=p\lambda$. Put
\[
                E=p I_c(t),\qquad F=I_{a_1}(t)/p .
\]
The tangents at one give
\begin{equation}\label{eq:twoareas}
 1-g_C(t)\ge E,\qquad z-x\ge\lambda I_{a_1}(t),
 \qquad \tau\ge F+E/m_1 ,
\end{equation}
where the last inequality follows by addition since
$z\le g_C(t)$ and $s=1-x=m_1\tau$. In particular
\begin{equation}\label{eq:zlast}
 z\ge 1-s+\lambda I_{a_1}(t)\ge1-s+2m_1
\end{equation}
since $I_{a_1}(t)\ge U\ge2p$.

\subsection{A lower bound on the length of the interval}

\begin{lemma}[A lower bound for the length]\label{le:lastsmall}
We have $U>0.48$.
\end{lemma}

\begin{proof}
Suppose $U\le0.48$. We use $G_A(0)<0$ to estimate the part
of the interval occupied by the first branch. We then show
that there is too little room for the second branch.

Write
\[
 C_*=c+p+\alpha,\quad r=\frac{2p}{U C_*},\quad
 K=\frac{\mathcal T Q C_*}2,\quad D_1=1-\frac{5w}{12},
 \quad M'=et .
\]
Here $r$ is the first term of \eqref{eq:widths} and
$0<r<1$ since $R_0\ge1$. Thus $rU$ is a lower bound for
the first logarithmic length. In fact the proof of
Lemma~\ref{le:threelogs}, using $\tanh v\le v$ for $v\ge0$,
gives
\[
 \log G_C(0)\ge rU,\qquad
 \log(t/Z)\ge\frac{\bar\lambda U}{Q(1-h)} .
\]
Since $A=B_0\overline C$, we have $g_{B_0}(Z)=x$ and
$g_{B_0}(G_C(0))=G_A(0)<0$. By \eqref{eq:prefixder} the
derivative of $g_{B_0}(y)$ with respect to $\log y$ increases
up to its value $L$ at $Z$. Hence
\begin{align*}
 x&<x-G_A(0)=\int_{G_C(0)}^Z yP_{B_0}(y)\frac{dy}{y}\\
  &\le L\log\frac Z{G_C(0)}
   \le L\left(U(1-r)-\frac{\bar\lambda U}{Q(1-h)}\right).
\end{align*}
In the last step we subtracted the two preceding lower bounds
from $U$.
On $[Z,t]$ the same increase gives $z-x\ge L\log(t/Z)$.
As $1-x=\tau p L \bar\lambda$, it follows that
\begin{equation}\label{eq:smallroom}
 \frac1L<U(1-r)+f,\qquad
 pU\le E\le 1-z\le Lf,\qquad
 f=\mathcal T p \bar\lambda-\frac{\bar\lambda U}{Q(1-h)} .
\end{equation}
To see the two upper bounds, add $1-x$ to the estimate of $x$
for the first one and subtract $z-x$ from $1-x$ for the
second one. Here $I_c(t)\ge U$ since $c\ge w$ by \eqref{eq:kmin}.
By \eqref{eq:prefixder} and \eqref{eq:landingbound},
$L\le D_1(M'-z)$. Since $M'-z=(M'-1)+(1-z)$ and
$(1-z)/L\le f$, we obtain the first of the following
inequalities. For the second use $1-z\ge pU$ and the
increase of $u/(M'-1+u)$ for $u\ge0$.
\[
 \frac1{D_1}\le\frac{M'-1}{L}+f,\qquad
 f\ge\frac{1-z}{D_1(M'-z)}
 \ge\frac{pU}{D_1(M'-1+pU)}.
\]
On the other hand we can use \eqref{eq:widths} to eliminate $\bar\lambda$,
since $Kr=\mathcal T pQ/U$ and
\[
 f=\frac{\bar\lambda U}{Q(1-h)}\big(Kr(1-h)-1\big)>0,\qquad
 \bar\lambda\le Qh(1-h)(1-r).
\]
Thus $Kr>1$ and
\[
 f\le U(1-r)h\big(Kr(1-h)-1\big)
 \le U(1-r)\phi(Kr),\qquad \phi(v)=\frac{(v-1)^2}{4v},
\]
where the quadratic in $h$ is maximal at
$h=(Kr-1)/(2Kr)$. In particular
\[
 \frac1{D_1}\le \frac{M'-1}{L}+f
       <(M'-1)U(1-r)+M'f
\]
by \eqref{eq:smallroom}. Use the upper bound on $f$ here
and compare it also with $pU/(D_1(M'-1+pU))$. This gives
\begin{align}
 1&<D_1 U(1-r)\big(M'-1+M'\phi(Kr)\big),\label{eq:roomone}\\
 (1-r)(1-1/(Kr))^2
 &\ge \frac{4U}{D_1\mathcal T Q(M'-1+U^2/2)}.\label{eq:roomtwo}
\end{align}
For the second inequality write
$\phi(Kr)=(Kr/4)(1-1/(Kr))^2$, substitute $Kr=\mathcal T pQ/U$
and use $p\le U/2$. In the first inequality we need $r$
small, since $1-r$ occurs on the right. The second prevents
$Kr$ from being too close to one.

We give the elementary estimates needed to compare these two
inequalities. Since $p\le0.24$, we have $H_C\ge(1+\alpha)p$.
Therefore
\[
 K\le K_0:=\frac{\mathcal T}2
 (1+\alpha+0.24w)(1+0.24\alpha+0.0192w),
\]
since $c+p\le1+wp$ and $Q\le1+\alpha U/2+wU^2/12$
by the upper bound on $\coth$. As $Kr>1$, both $\phi(Kr)$
and $(1-1/(Kr))^2$ increase with $K$. Thus replacing $K$ by
$K_0$ preserves \eqref{eq:roomone} and \eqref{eq:roomtwo}.
We claim
\begin{equation}\label{eq:Kbounds}
 \begin{gathered}
 2.1<K_0<4.7,\qquad D_1\mathcal T Q<5.56,\\
 D_1(1-1/K_0)<0.75,\qquad D_1(1-1.6/K_0)<0.57.
 \end{gathered}
\end{equation}
For the lower bound use $\mathcal T>4.5$ if $\alpha\le1/2$
and $\mathcal T>3$ otherwise. For $\alpha\le3/4$ use
\[
 \log(1+\alpha+0.24w)\le2\log(1+\alpha/2)
 \le\alpha-\frac{w}{4+2\alpha}\le\alpha-0.18w .
\]
The middle inequality follows by integrating
$1/(1+u)\le1-u/(1+\alpha/2)$ for $0\le u\le\alpha/2$.
Also $1+0.24\alpha+0.0192w\le e^{0.24\alpha}$ by the first
three terms of the exponential series. Then
\[
 K_0\le 2.74 e^{1.24\alpha-0.854w}<4.7,\qquad
 D_1\mathcal T Q\le 5.48 e^{0.24\alpha-1.09w}<5.56
\]
by completing squares. For $(v,a)=(1,0.75),(1.6,0.57)$,
use $1/D_1\ge1+5w/12$ and $1-u\le e^{-u}$ to get
\[
 K_0(1-a/D_1)
 \le 2.74(1-a)\exp\left(1.24\alpha-
 \left(0.854+\frac{5a}{12(1-a)}\right)w\right)<v
\]
by the same argument. For $\alpha>3/4$, the product of
$1+\alpha+0.24w$ and $e^{1.475-0.28w}$ increases with
$\alpha$ and is at most $2.24 e^{1.195}<7.41$.
Now $D_1\le49/64$, $\mathcal T<3.74$ and
$1+0.24\alpha+0.0192w<1.26$ give \eqref{eq:Kbounds}.

For fixed $U$, the right side of \eqref{eq:roomone} with
$K_0$ in place of $K$ decreases with $r$. Indeed, writing
$v=K_0 r$, its derivative divided by $D_1 U M'$ is
\[
 \frac1{M'}-\frac{2v+K_0/v^2-K_0+2}4<0,
\]
since $2v+K_0/v^2\ge 3K_0^{1/3}>K_0$.
For $U\le0.42$ put $r=1/K_0$ for an upper bound. Then
\eqref{eq:roomone} gives $1<0.42(0.75)(e^{1.42}-1)<1$.

For $0.42\le U\le0.48$ the right side of \eqref{eq:roomtwo}
exceeds $0.093$, since $U/(e^{1+U}-1+U^2/2)$ increases on
this interval and $e^{1.42}<4.14$. Indeed its derivative has
the sign of $(1-U)e^{1+U}-1-U^2/2$, which is positive for
$0.42\le U\le0.48$. If $1\le K_0 r\le1.6$
the left side with $K_0$ increases with $r$, since
$(K_0 r)^2+K_0r<2K_0$. Its value at $r=1.6/K_0$ is
at most $(1-1.6/4.7)(1-1/1.6)^2<0.093$. Thus
$K_0 r>1.6$. Taking $r=1.6/K_0$ for an upper bound in
\eqref{eq:roomone} now gives
\[
 1<0.48(0.57)(3.394+4.394\phi(1.6))<1,
\]
since $e^{1.48}<4.394$. This proves the lemma.
\end{proof}

\section{Excluding the meeting at the partner}\label{sec:end}

We prove that $\log t>0.48$ is also impossible. We eliminate
the derivatives of the two inverse branches from
\eqref{eq:widths} and \eqref{eq:twoareas} to obtain a lower
bound on a product involving the displacement $s$ and
the quotient $\tau$. We compare this bound with
\eqref{eq:disps}.

\subsection{Combining the estimates}

Recall the two displacement bounds $1-g_C(t)\ge E$ and
$g_A(t)-x\ge m_1 F$. Their sum is at most $s=m_1\tau$.
Thus the proportion $X=m_1F/s=F/\tau$ lies in $(0,1)$ and
$E\le s(1-X)$. We want to estimate $s$ and $\tau$ without
knowing $p$ and $\lambda$ separately.

We have two lower bounds for $pQ$. One comes from
$F=I_{a_1}(t)/p$, the other from $m_1=pL\bar\lambda$ and the three
lengths in \eqref{eq:widths}. We use a geometric mean with
exponents $1-r,r$ to keep both bounds. Here $r$ is a free
weight which determines the power of $L$ in the resulting
inequality. The ratio denoted by $r$ in the proof of
Lemma~\ref{le:lastsmall} will no longer be used. We use $\eta$
for a second weight. The exponent in Theorem~\ref{th:first}
plays no role here.

\begin{lemma}[Elimination of the inverse derivatives]\label{le:bothweights}
Let $a_0,b_0,c_0>0$, $\eta\ge0$, $a_0+b_0+c_0=1-\eta$
and $b_0<r\le1/2$. Write $e_0=c_0-r$ and
\[
 X=\frac F\tau,\qquad X_0=\frac{1-r}{1+e_0},\qquad
 L_1=L\left(1+\frac{\nu m_1 F}{2L}\right)^{-(1-r)/r}.
\]
Then $0<X<1$ and
\begin{equation}\label{eq:bothweights}
 \begin{aligned}
 &Q^{2-\eta}(c+p+\alpha)^\eta m_1^{e_0}\tau^{1+e_0}\\
 &\qquad\ge C_0\left(R_0-\frac U2\right)^{a_0}
       R_0^{b_0+r+\eta}\frac{U^{1+e_0-\eta}}{L_1^r}\,e^{2(1+e_0)(X-X_0)^2},
 \end{aligned}
\end{equation}
where
\[
 C_0=
 \frac{2^\eta(1-\eta)^{1-\eta}(1+r)^{1+r}(1+e_0)^{1+e_0}}
 {a_0^{a_0}b_0^{b_0}c_0^{2c_0}r^r(1-r)^{1-r}}
 \frac{(r+\eta)^{r+\eta}}{(b_0+\eta)^{b_0+\eta}(r-b_0)^{r-b_0}} .
\]
\end{lemma}

\begin{proof}
We first use the two terms on the left of \eqref{eq:widths}
to eliminate $p$ and $\bar\lambda$. Write
\[
 J=\frac{U(c+p+\alpha)}{2pR_0}.
\]
The first term equals $1/(R_0J)$, and the second is positive,
so $J>1$. Since $2Q=U(d+\alpha)$ and $d-c=2p/E$,
we have two expressions for $Q/p$,
\[
 \frac Qp=R_0-\frac U2+R_0(J-1)+\frac UE
 =\frac{2QR_0 J}{U(c+p+\alpha)}.
\]
The first expression is a sum of three positive terms since
$U<4/3$. By \eqref{eq:widths} and $\nu>0$,
\[
 F=\frac{U(1+\nu m_1 F/(2L))}{pQ(1-h)},\qquad
 m_1\le\frac{LpQ}{R_0}\frac{J-1}{J}h(1-h).
\]
For the first equality, multiply $pF=I_{a_1}(t)$ by the
denominator $Q(1-h)-\nu \bar\lambda U/2$ in \eqref{eq:widths} and
use $p\bar\lambda=m_1/L$. For the second bound, subtract $1/(R_0J)$
from $1/R_0$ and multiply by $pLQh(1-h)$. Hence $pQ$ is
at least each of the two quantities
\[
 \frac{U}{F(1-h)}\left(1+\frac{\nu m_1 F}{2L}\right),
 \qquad \frac{m_1 R_0}{Lh(1-h)}\frac{J}{J-1}.
\]
Take their geometric mean with weights $1-r,r$ and multiply
by $Q/p$ to remove $p$ on the left. The two factors involving
$L$ give $L^{-r}(1+\nu m_1F/(2L))^{1-r}=L_1^{-r}$.
We obtain
\begin{align*}
 Q^2
 &\ge\frac{(U/F)^{1-r}(m_1 R_0/L_1)^r}{h^r(1-h)}
   \left(\frac{J}{J-1}\right)^r\frac Qp .
\end{align*}
Here and below we use the weighted arithmetic-geometric mean
inequality. It follows by applying the tangent inequality for
$\log$ at the weighted arithmetic mean and adding with the
prescribed weights. Write $Q/p=(Q/p)^{1-\eta}(Q/p)^\eta$.
For the first factor use the sum of three positive terms
above, with weights $a_0,b_0,c_0$ divided by $1-\eta$.
For the second use the expression containing $J$. This gives
\[
 \frac Qp\ge
 \frac{(1-\eta)^{1-\eta}(R_0-U/2)^{a_0}
 (R_0(J-1))^{b_0}(U/E)^{c_0}}{a_0^{a_0}b_0^{b_0}c_0^{c_0}}
 \left(\frac{2QR_0J}{U(c+p+\alpha)}\right)^\eta .
\]
We can now remove $h$ and $J$. Indeed the logarithmic
derivatives of $h^r(1-h)$ and $(J-1)^{r-b_0}/J^{r+\eta}$ are
\[
 \frac{r-(1+r)h}{h(1-h)},\qquad
 \frac{r+\eta-(b_0+\eta)J}{J(J-1)},
\]
respectively. Thus the maxima on $0<h<1$ and $J>1$ occur
at $h=r/(1+r)$ and $J=(r+\eta)/(b_0+\eta)$, respectively.
Substitution gives
\[
 \begin{aligned}
 \frac1{h^r(1-h)}&\ge\frac{(1+r)^{1+r}}{r^r},\\
 \frac{J^{r+\eta}}{(J-1)^{r-b_0}}&\ge
 \frac{(r+\eta)^{r+\eta}}{(b_0+\eta)^{b_0+\eta}(r-b_0)^{r-b_0}} .
 \end{aligned}
\]
We still have to eliminate the two displacements.
Since $E>0$ and $F>0$, \eqref{eq:twoareas} gives
$0<X<1$ and
\[
 F^{1-r}(E/m_1)^{c_0}\le \tau^{1+e_0}X^{1-r}(1-X)^{c_0}.
\]
We retain the loss when $X$ differs from the maximizing
value $X_0$. The logarithm of $X^{1-r}(1-X)^{c_0}$ has
derivative $(1+e_0)(X_0-X)/(X(1-X))$. On either side of
$X_0$ the absolute value of this derivative is at least
$4(1+e_0)|X-X_0|$, with sign pointing towards the maximum.
Integration between $X_0$ and $X$ gives the upper bound
\[
 (1-r)^{1-r}c_0^{c_0}
 \left(\frac{\tau}{1+e_0}\right)^{1+e_0}
 e^{-2(1+e_0)(X-X_0)^2}
\]
for the preceding display. To see the powers in
\eqref{eq:bothweights}, note that
\[
 \frac{F^{1-r} E^{c_0}}{m_1^r}
   =m_1^{e_0}F^{1-r}(E/m_1)^{c_0},\qquad
 1-r+c_0-\eta=1+e_0-\eta .
\]
The powers of $R_0$ are $r$ from the first geometric mean
and $b_0+\eta$ from the estimate on $Q/p$. Substituting the
two maxima and the bound for the displacements gives
\eqref{eq:bothweights}.
\end{proof}

\subsection{The displacement and the change in the derivative}

We use just two choices of the weights. In the first row
$c_0=r$ cancels $m_1$ from the left side. In the second
$\eta=0$ removes $c+p+\alpha$, at the cost of a small power
of $s=m_1\tau$. The last column is a lower bound, computed
from the displayed formula for $C_0$ using \eqref{eq:logseries}.
\begin{equation}\label{eq:weights}
\begin{array}{c|ccccc|cc|c}
 & a_0&b_0&c_0&r&\eta&e_0&X_0&\log C_0\ge\\ \hline
 1&0.11&0.11&0.43&0.43&0.35&0&0.57&2.8968\\
 2&0.19&0.23&0.58&0.38&0&0.20&31/60&2.8676
\end{array}
\end{equation}
Use the first row for $0.48\le U\le0.93$ and the second for
$0.93\le U\le1.28$. When $w>9/16$ only the first row occurs.
Indeed $s\tau\le5.11$ by the proof of \eqref{eq:disps} and
\[
 I(e^{0.89})\ge \frac{0.89}{1-0.89(1-0.89/6)w/2}
                         >\frac{\sqrt{5.11}}2
\]
by the upper bound on $\coth$. Hence $U<0.89$ by
$I(t)\le s/(p+\lambda)\le\sqrt{s\tau}/2$.

We now collect the terms of \eqref{eq:bothweights} that still
depend on the particular orbit. The factor $L_1^{-r}$ gives
a better lower bound if the derivative is small, and the
exponential gives a better one if $X$ is far from $X_0$.
To measure both effects in the same inequality, put $M'=et$
and define the scalar
\begin{equation}\label{eq:gain}
 G=\log\frac{M'}{L_1}+\frac{2(1+e_0)}r(X-X_0)^2
   +\frac1r\left(\log\frac{\mathcal T}{\tau}
                    +e_0(0.17+0.14w-\log s)\right).
\end{equation}
The last term is nonnegative. In the first row use
$\tau\le\mathcal T$, and in the second use \eqref{eq:disps}
with $e_0=1/5$. This is where we use the bound on the product
$m_1^{e_0}\tau^{1+e_0}=s^{e_0}\tau$.

\begin{lemma}[Displacement and change of the derivative]\label{le:logL}
If $w>9/16$, then $G\ge0.46w+1/M'$. If $w\le9/16$, then
\begin{equation}\label{eq:logL}
 \begin{aligned}
 G&\ge\min\{0.384,\,0.61w+P_0\},\\
 P_0&=\frac1{M'}-0.26U\max\{0,1-(1+2.4w)X_0\}-0.012U^2 .
 \end{aligned}
\end{equation}
\end{lemma}

\begin{proof}
Recall that $A=B\overline C^{\,j}$, $j\ge1$, and that
$L_1\le L$ because $\nu>0$. If $j\ge2$, the tangent from
$-t^\alpha$ to $t^\alpha$ gives
$\bar g'(t)\le(t-S)/(2t)<1/2$. By \eqref{eq:prefixder}
and \eqref{eq:landingbound}, $L_1\le (1-5w/12)M'/2$.
Thus $G\ge\log 2-\log(1-5w/12)$, which suffices since
$1/M'\le e^{-1.48}$.
We now take $j=1$, so $B_0=B$. Use $b_*=w$ for $w>9/16$.
For $w\le9/16$ we may assume $P_B(t)\ge1.85$, since otherwise
$G\ge1-\log(1.85)>0.384$. In this range take
$b_*=w+(0.45+0.025w)w(1-w)$ as in \eqref{eq:longa}.
Set $D_1=1-b_*/2+w/12$.

The point is that $z-x$ and $tP_B(t)-L$ are integrals on
the same interval. Indeed $x=g_B(Z)$, $z=g_B(t)$ and
$L=ZP_B(Z)$. By \eqref{eq:curv},
\[
 \begin{aligned}
 tP_B(t)-L
   &=\int_Z^t(1-\delta H_B(y))P_B(y)\,dy\\
   &\ge b_*\int_Z^t P_B(y)\,dy=b_*(z-x).
 \end{aligned}
\]
Here the bound by $b_*$ holds on $[Z,t]$ by Lemma~\ref{le:e}
or \eqref{eq:longa} in units of $t$. Combining \eqref{eq:twoareas}
with \eqref{eq:longdiag} and
$\alpha\coth(\alpha/2)\le2+w/6$ gives
\[
 L+b_*m_1 F\le L+b_*(z-x)\le tP_B(t)\le D_1(M'-z).
\]
Also
$\nu\ge b_*$. Thus $\log u\le u-1$ and
$\log(1+u)\ge u/(1+u)$ for $u>0$ give
\begin{align*}
 \log\frac{D_1 M'}{L_1}
 &\ge\frac{D_1 z+b_* m_1 F}{D_1 M'}
      +\frac{1-r}r\frac{b_* m_1 F}{2L+b_* m_1 F}\\
 &\ge \frac{1-s+\chi s X}{M'},\qquad
 1\le\chi\le1+\frac{1+r}{2r}\frac{b_*}{D_1}.
\end{align*}
To obtain the last line use $2L+b_*m_1F\le2D_1 M'$,
$z\ge1-s+m_1F$ and $m_1F=sX$. This yields the upper endpoint
of the indicated range of $\chi$, and we can decrease $\chi$
since $sX>0$. For $w>9/16$ we have $b_*/D_1\ge36/49$ and
$X=I_{a_1}(t)/(p\tau)\ge U/(p\mathcal T)\ge2/\mathcal T>1/2$.
We may therefore take $\chi=2$, which gives $1-s+\chi sX\ge1$. Now
$-\log(1-5w/12)\ge 5w/12+25w^2/288\ge0.46w$, as required.

Suppose $w\le9/16$. We have
\[
 b_*/D_1\ge1.45w,\qquad -\log D_1\ge0.61w .
\]
Indeed $1-D_1=w(77/120-0.2125w-0.0125w^2)>0.51w$.
The first bound follows by multiplication. For the second,
\[
 \frac{e^{-0.61w}-D_1}{w}
 \ge 0.0315-0.0265w-0.0504w^2>0
\]
by the Taylor polynomial of degree three for the exponential.
We can therefore take $\chi=\min\{1/X_0,1+2.4w\}$ in both
rows, since $1.45(1+r)/(2r)>2.4$. Split $X=X_0+(X-X_0)$.
To remove the remaining dependence on $X$ we use
\[
 \frac{2(1+e_0)}{r}(X-X_0)^2+\frac{\chi s}{M'}(X-X_0)
 \ge-\frac{r}{8(1+e_0)}\left(\frac{\chi s}{M'}\right)^2.
\]
Thus \eqref{eq:gain} gives
\begin{equation}\label{eq:linG}
 \begin{aligned}
 G+\log D_1&\ge \frac1{M'}
 -(1-\chi X_0)\frac{s}{M'}
 -\frac{r\chi^2}{8(1+e_0)}\left(\frac{s}{M'}\right)^2\\
 &\quad +\frac1r\left(\log\frac{\mathcal T}{\tau}
                 + e_0(0.17+0.14w-\log s)\right).
 \end{aligned}
\end{equation}

We claim that in both rows
\begin{equation}\label{eq:uniforms}
                        \frac{s}{M'}\le0.26U .
\end{equation}
By \eqref{eq:widthproduct}, $R_0\ge1$ and $L\le M'D_1$,
\[
          \frac{s}{M'}\le\frac{U}{32}\tau Q(c+p+\alpha)D_1 .
\]
In the first row $p\le U/2\le0.465$. Hence
$c+p\le1+wp$ by \eqref{eq:fullbound}. We obtain
\[
 \tau Q(c+p+\alpha)D_1
 \le 5.48\exp(1.465\alpha-1.32w)<32(0.26).
\]
Indeed $Q\le e^{\alpha U/2}$ since $\sinh u\ge u$,
$\log(1+\alpha+0.465w)\le\alpha-0.035w$ by differentiation,
$\tau\le e^{1.696-0.675w}$ and $D_1\le e^{-0.61w}$.
Complete the square in $\alpha$ for the last inequality.

In the second row, if $\tau\le 2.75$, use $Q\le e^{0.48}<1.62$
and \eqref{eq:hcestimate} to get
\[
 (c+p+\alpha)D_1
 \le (1+\alpha+p/18+wp)e^{-0.61w}
 \le 1+\alpha+p/18<1.8
\]
since $p<4/7$. Thus $2.75(1.62)(1.8)<32(0.26)$ suffices.
If $\tau\ge2.75$, use $s<1$ for $k>0$ and \eqref{eq:sextra}
for $k=0$. In both cases
\[
 s\le\frac{0.931(2.75)}{2.75-7/6}<1.62
       <0.26(0.93)e^{1.93}\le0.26UM'.
\]
This proves \eqref{eq:uniforms}.

Finally $1-\chi X_0=\max\{0,1-(1+2.4w)X_0\}$ and
$r(0.26)^2/(8(1+e_0)X_0^2)<0.012$ in both rows.
Substitute \eqref{eq:uniforms} in \eqref{eq:linG}, use
$\chi\le1/X_0$ and drop the last nonnegative term.
This proves \eqref{eq:logL}.
\end{proof}

\subsection{A scalar inequality}

We isolate the last calculation. It only involves the critical
order through $\alpha$, the length $U$ in logarithmic coordinates
and the two rows of \eqref{eq:weights}. We will then see how the
terms in the calculation arise when we take logarithms in
\eqref{eq:bothweights}.

The terms containing $\log C_0$, $\log(R_0-U/2)$, $\log R_0$,
$\log U$ and $-\log M'$ will be bounded together. Denote the
lower bound on $\log C_0$ in \eqref{eq:weights} by $C_1$ and set
\[
 \begin{aligned}
 B(U)={}& C_1+a_0\log(1-U/2+0.009U^2)
        +0.0089(b_0+r+\eta)U^2\\
        &+(1+e_0-\eta)\log U-r(1+U).
 \end{aligned}
\]
Write $D_0+D_1 w=\log\mathcal T+e_0(0.17+0.14w)$, so
\[
 \begin{array}{c|cc}
     &D_0&D_1\\\hline
 w\le9/16 &1.696+0.17e_0&-0.675+0.14e_0\\
 w>9/16 &1.475&-0.28 .
 \end{array}
\]
Here $D_1$ is the coefficient of $w$ in this affine function.
For the next lemma define
\[
 G_0=
 \begin{cases}
 \min\{0.384,\,0.61w+P_0\},&w\le9/16,\\
 0.46w+e^{-1-U},&w>9/16,
 \end{cases}
\]
where $P_0$ is given by \eqref{eq:logL} with $1/M'=e^{-1-U}$.
Thus $G_0$ depends only on $\alpha$, $U$ and the chosen row.

\begin{lemma}[The final inequality in two variables]\label{le:arith}
Let $0<\alpha<1$, $w=\alpha^2$. If $w\le9/16$, choose the
first row of \eqref{eq:weights} for $0.48\le U\le0.93$ and
the second row for $0.93\le U\le1.28$. At $U=0.93$ either
row can be used. If $w>9/16$, choose the first row and let
$0.48\le U\le0.89$. With $\epsilon=\min\{1/8,(1-U)/2\}$
in the first row and $\epsilon=0$ in the second, we have
\begin{equation}\label{eq:endU}
 B(U)-D_0+rG_0-\big(\eta+(1-\eta/2)U\big)\alpha
       +\big(0.041(2-\eta)U^2+\epsilon\eta-D_1\big)w>0 .
\end{equation}
\end{lemma}

\begin{proof}
We first fix $\alpha$ and minimize over the indicated interval
of $U$. We will then be left with a quadratic polynomial in
$\alpha$ for each endpoint and each choice of the minimum
in $G_0$.

For fixed $\alpha$ the expression is concave in $U$ on each
of the indicated intervals. To check this, replace each
minimum by its separate entries, writing the negative of
the maximum in $P_0$ as a minimum. The pointwise minimum of
concave functions is concave. This also takes care of the
change of formula for $\epsilon$ in the first row.
The term $\log(1-U/2+0.009U^2)$ is concave since, for
$q=1-U/2+0.009U^2$, we have $q''q\le0.018<(q')^2$ on these
intervals. For each choice of entries the second derivative
of the remaining terms is at most
\[
 0.0178+0.164+0.43e^{-1.48}-0.65/1.28^2<0 .
\]
Indeed the coefficient of $e^{-1-U}$ in $G_0$ is at most one,
the remaining terms in $G_0$ have nonpositive second derivative,
and $1+e_0-\eta\ge0.65$. This reduces the comparison to the
endpoints.

Here are lower bounds at the endpoints. For $B(U)$ use
\eqref{eq:logseries}. For the last column compare the
logarithm of the entry with $-1-U$.
\[
 \begin{array}{c|c|c|c}
 \text{row}&U&B(U)&e^{-1-U}\\ \hline
 1&0.48&1.7552&0.2276\\
 1&0.89&1.9512&0.1510\\
 1&0.93&1.9593&0.1451\\
 2&0.93&1.9357&0.1451\\
 2&1.28&2.1198&0.1022
 \end{array}
\]
For $w\le9/16$ write \eqref{eq:endU} as the minimum of three
quadratics in $\alpha$ by using the three entries
\[
 \begin{gathered}
 0.384,\qquad
 0.61w+e^{-1-U}-0.012U^2-0.26U\big(1-(1+2.4w)X_0\big),\\
 0.61w+e^{-1-U}-0.012U^2
 \end{gathered}
\]
for $G_0$. Each pair $(a,b)$ in the corresponding column
below gives a lower bound
\[
                a-\big(\eta+(1-\eta/2)U\big)\alpha+b\alpha^2 .
\]
\[
\begin{array}{cc|ccc}
 \text{row}& U &\text{first}&\text{second}&\text{third}\\\hline
 1&0.48&(0.224,0.734)&(0.132,1.070)&(0.155,0.996)\\
 1&0.93&(0.428,0.745)&(0.276,1.150)&(0.321,1.008)\\
 2&0.93&(0.351,0.717)&(0.212,1.063)&(0.256,0.949)\\
 2&1.28&(0.535,0.781)&(0.360,1.169)&(0.421,1.013)
\end{array}
\]
For instance in the first line with the second choice of $G_0$
the constant and quadratic coefficients are bounded below by
\begin{align*}
 &1.7552-1.696+0.43\big(0.2276-0.012(0.48)^2
                            -0.26(0.48)(0.43)\big)>0.132,\\
 &0.041(1.65)(0.48)^2+0.35/8+0.675\\
 &\hspace{16mm}+0.43\big(0.61+0.26(0.48)(2.4)(0.57)\big)>1.070 .
\end{align*}
In each column $4ab$ exceeds the square of
$\eta+(1-\eta/2)U$, whose values in the four lines are
$0.746,1.11725,0.93,1.28$, respectively. For $w>9/16$
the bound $G_0=0.46w+e^{-1-U}$ gives
$(0.378,0.537)$ and $(0.541,0.550)$ at $U=0.48$ and
$U=0.89$. Again $4ab$ exceeds $0.746^2$ and $1.08425^2$,
respectively. In fact the smallest of the fourteen differences
$4ab-(\eta+(1-\eta/2)U)^2$ using the displayed lower bounds
is $2111/250000$, as can be checked by rational arithmetic. Since $b>0$, completing the square gives a
strictly positive lower bound in every case. This proves
\eqref{eq:endU}.
\end{proof}

\subsection{Exclusion of the meeting at the partner}

\begin{proposition}[Exclusion of the last meeting]\label{pr:remaining}
In the setting of Section~\ref{sec:order} the alternative
$t=t_A=\beta$, $A=B\overline C^{\,j}$ of
Proposition~\ref{pr:partnerfirst} is impossible.
\end{proposition}

\begin{proof}
By Lemmas~\ref{le:lastsmall} and~\ref{le:logspace}, $0.48<U<1.28$.
We use Lemma~\ref{le:arith} to contradict \eqref{eq:bothweights}
after taking logarithms. First we show that
\begin{equation}\label{eq:QR}
 R_0\ge1+0.009U^2,\quad
 \log R_0\ge0.0089U^2,\quad
 \log Q\le\alpha U/2-0.041wU^2.
\end{equation}
For $u>0$ we have $\coth u\ge1/u+u/3-u^3/45$. Indeed,
multiplying the difference by $u\sinh u$, the coefficient of
$u^{2n+1}/(2n+1)!$ for $n\ge0$ is $2n$ times
\[
 1-\frac{2n+1}3+\frac{(2n+1)(2n-1)(2n-2)}{45}
 =\frac{8(n-1)(n-2)(n+2)}{45}\ge0.
\]
At $u=U/6$ this gives
\[
 R_0\ge1+\frac{U^2}{108}-\frac{U^4}{45\cdot6^4}
      \ge1+0.009U^2.
\]
Use $\log(1+s)\ge s-s^2/2$ at $s=0.009U^2$ and $U<1.28$
for the second inequality in \eqref{eq:QR}. For the third
write $v=\alpha U/2\le0.64$. Since $Q=e^v v/\sinh v$,
\[
 \log Q=v-\int_0^v(\coth u-1/u)\,du
 \le v-\frac{v^2}6+\frac{v^4}{180}
 \le \frac{\alpha U}{2}-0.041wU^2 .
\]

In the first row $p\le U/2\le0.465<h_0/(1+\alpha)$.
Thus \eqref{eq:fullbound} gives $H_C\ge(1+\alpha)p$,
so $c+p=1-\delta H_C+p\le1+wp$. We claim that
\begin{equation}\label{eq:logC}
 \log(c+p+\alpha)\le\alpha-\epsilon w,\qquad
 \epsilon=\min\{1/8,(1-U)/2\}.
\end{equation}
Indeed $1+\alpha+wp\le 1+\alpha+(1/2-\epsilon)\alpha^2$.
For $0\le\epsilon\le1/8$ the derivative of
\[
 \alpha-\epsilon\alpha^2-
 \log\big(1+\alpha+(1/2-\epsilon)\alpha^2\big)
\]
has the sign of $1/2-3\epsilon-2\epsilon(1/2-\epsilon)\alpha$,
which is positive on $[0,1]$. The expression is zero at zero.
In the second row take $\epsilon=0$ since $\eta=0$ and no
estimate on $c+p+\alpha$ is needed.

Take the logarithm of the right side of \eqref{eq:bothweights}
minus that of the left. Since $m_1^{e_0}\tau^{1+e_0}=s^{e_0}\tau$
and $\log M'=1+U$, the terms involving $L_1,X,\tau,s$ are
\[
 \begin{aligned}
 &-r\log L_1+2(1+e_0)(X-X_0)^2-\log\tau-e_0\log s\\
 &\quad=-r(1+U)-D_0-D_1w+rG
 \end{aligned}
\]
by \eqref{eq:gain} and the definition of $D_0,D_1$.
By Lemma~\ref{le:logL} we have $G\ge G_0$.
Using \eqref{eq:QR} and \eqref{eq:logC}, we see that the
difference of the logarithms is at least the left side of
\eqref{eq:endU}. Indeed the two terms involving $R_0$ give
\[
 \begin{aligned}
 &a_0\log(R_0-U/2)+(b_0+r+\eta)\log R_0\\
 &\qquad\ge a_0\log(1-U/2+0.009U^2)+0.0089(b_0+r+\eta)U^2 ,
 \end{aligned}
\]
while $-(2-\eta)\log Q-\eta\log(c+p+\alpha)$ gives the
linear term and the first two summands in the coefficient
of $w$ in \eqref{eq:endU}. The ranges of $U$ were checked
after \eqref{eq:weights}. Thus Lemma~\ref{le:arith} gives
a strictly positive difference, contrary to \eqref{eq:bothweights}.
\end{proof}

\subsection{Conclusion of the induction}

\begin{proof}[Proof of Proposition~\ref{pr:cyclestep}]
Assume (i) and (ii) of Section~\ref{sec:induction}. If a
negative cycle of period $m$ violates \eqref{eq:fullbound},
then $m\ge2$. By Propositions~\ref{pr:positive},
\ref{pr:central} and~\ref{pr:single}, its first meeting gives
$R=A C_0$ with $A$ positive and $C_0$ a shorter negative cycle.
Choose a longest sequence \eqref{eq:chain}, allowing $k=0$.
Proposition~\ref{pr:chain} gives $\tau_k\le\mathcal T$.
Taking the last minimum as unit gives the estimates
\eqref{eq:newstart}--\eqref{eq:disps}. Proposition~\ref{pr:AN}
says the inverse of $A$ meets no later than the inverse of
$C_k$ and has a positive last part. By
Proposition~\ref{pr:partnerfirst} its meeting occurs at the
partner of $C_k$ and $A=B\overline{C_k}^{\,j}$ with $j\ge1$.
Proposition~\ref{pr:remaining} excludes precisely this case.
\end{proof}

\begin{proof}[Proof of Theorem~\ref{th:cycle} and Proposition~\ref{pr:witness}]
For $m=1$ assertion (i) holds since $H_{01}=1$, and (ii)
is empty. Assume both assertions at $m$.
Proposition~\ref{pr:cyclestep} gives the cycle bound at
period $m$, which together with (ii) gives (ii) for $m+1$.
We now have the hypotheses of Lemma~\ref{le:signstep}.
It gives (i) for $m+1$. Induction proves both assertions
for every length.
\end{proof}

\begin{proof}[Proof of Theorem~\ref{th:sign}]
Under \eqref{eq:goal} the segment is its own witness.
Proposition~\ref{pr:witness} and \eqref{eq:curv} give
\[
  -\frac{g''(y)}{g'(y)}=\delta K_{0m}
               =\frac{\delta H_{0m}}{y}>0.
\]
Differentiating $T^m\circ g=\mathrm{id}$ twice gives
$(T^m)''(z_0)>0$ as in Section~\ref{sec:calculus}.
\end{proof}

This is the sign used in the first return estimate,
Theorem~\ref{th:first}. Section~\ref{sec:quotient} then gives
positive transversality at a periodic critical point and the
speed estimate when all cycles are repelling. By
Part~\ref{part:applications} these imply
Theorems~\ref{thm:entropy} and~\ref{thm:density}.

\section*{Use of AI and the history of the proof}\label{sec:ai-disclosure}

I formulated the research questions, suggested lines of argument
and asked for counterexamples. When a hypothesis seemed too restrictive,
I asked whether it could be weakened. Often I left the choice of method
open. The model's response then shaped my next question.

The AI systems proposed mathematical ideas, developed the proofs,
searched the literature, wrote and ran programs, drafted the
manuscript and wrote the Lean code.

\subsection*{Models and subscriptions}

The session logs show that I used OpenAI's \mbox{GPT-5.5},
\mbox{GPT-5.6 Sol}, \mbox{GPT-6 Astra}, \mbox{GPT-6.1 Sol} and
\mbox{GPT-6.3 Astra}, as well as Anthropic's \mbox{Claude Fable 5.1}
and \mbox{Claude Fable 5.2}.

I often asked ChatGPT and Claude to look for flaws in each other's
arguments and computations. For example, I asked \mbox{Claude Fable 5.2}
to check the analytic proof produced by \mbox{GPT-6.3 Astra}.

I subscribed to
\href{https://help.openai.com/en/articles/9793128-about-chatgpt-pro-tiers}{ChatGPT~Pro~100}
and \href{https://support.claude.com/en/articles/11049741-what-is-the-max-plan}{Claude~Max}.
At the time, the monthly list price was US\$100 for each subscription,
or US\$200 in total.

\subsection*{The scale of the preliminary work}

The project began in May 2026 with questions about Zygmund regularity
for infinitesimal deformations of several classes of one-dimensional
dynamical systems. I asked the models to write up many of our attempts
in \LaTeX, including partial results, work on related problems,
counterexamples and arguments that still depended on an unproved
estimate. I cannot trace every idea to a single exchange.

On 16 December we counted 3,373 pages in 202 PDF documents
generated by the models, including the consolidated manuscript.
Of these, 195 documents totaling 2,987 pages were dated
before 15 December. We counted one version per document and excluded
reference papers, separate figures and temporary builds.

Some notes overlap or concern related questions. The figures measure
the volume of material we kept. We could revisit a calculation months
later with a different question in mind.

\subsection*{Elapsed times on 15 and 16 December}

In the final days I worked mainly with \mbox{GPT-6.3 Astra} in Codex.
On 15 December I used Persistent mode to obtain our first proof of
monotonicity for $\ell=3/2$. It relied heavily on interval arithmetic.

That evening I ran two Codex sessions in parallel in Persistent mode.
Each yielded a proof that entropy is monotone for every real $\ell>1$.
One proof was analytic and the other used interval arithmetic.
On 16 December I used Max mode for the general proof of density
of hyperbolicity and Persistent mode for the Lean formalization.

The times come from session and verification logs and are local to
S\~ao Carlos, Brazil. Each row covers the interval from my request to
the indicated milestone, including pauses. The two overnight sessions
overlapped.

\begin{center}
\footnotesize
\setlength{\tabcolsep}{2pt}
\renewcommand{\arraystretch}{1.2}
\begin{tabular*}{\linewidth}{@{\extracolsep{\fill}}lrrr@{}}
\hline
\textbf{Milestone} & \textbf{Start} & \textbf{Finish} & \textbf{Elapsed}\\
\hline
First monotonicity proof, $\ell=3/2$
  & 15 Dec 11:52 & 15 Dec 17:40 & 5 h 48 min\\
First full interval verification, $\ell>1$
  & 15 Dec 19:24 & 16 Dec 03:03 & 7 h 39 min\\
First draft of the analytic sign proof, $\ell>1$
  & 15 Dec 20:44 & 16 Dec 01:53 & 5 h 09 min\\
Extension of the density proof to all $\ell>1$
  & 16 Dec 05:54 & 16 Dec 06:08 & 14 min\\
First joint Lean check of the four theorems
  & 16 Dec 10:52 & 16 Dec 13:43 & 2 h 51 min\\
\hline
\end{tabular*}
\end{center}

I estimate that over those two days my Codex sessions in Persistent
mode used about 80\% of the weekly allowance shared by ChatGPT and Codex.

\subsection*{How earlier work contributed to the proof}

\textit{September and October.}
On 18 September, while studying the twisted cohomological equation,
I pointed out a similarity with Tsujii's argument for tent maps.
On 11 October I asked whether a calculation for the constant
perturbation $v=1$, obtained by varying $c$, could lead to a proof
of monotonicity of entropy. We needed to show that whenever $0$ has
least period $n$, the parameter derivative $\partial_c f_c^n(0)$
and the spatial derivative $(f_c^{n-1})'(c)$ have the same sign
(see~\eqref{eq:transversal}).

In one approach we tried to control the spectrum of a finite-dimensional
operator. On 14 October I asked whether we could use the orbit relations
to exploit cancellations within blocks of the critical itinerary.
We did not obtain the desired spectral bound for all periods.
The decomposition into blocks proved useful when we began to estimate
the sums of inverse derivatives directly.

\medskip
\noindent\textit{14 and 15 December.}
I first asked for a proof that these sums are positive.
The next day I asked Codex to prove monotonicity for $\ell=3/2$.
Earlier computations for this exponent had reached period~28.
I now wanted a proof for all periods. My request was a single line,
but Codex had access to the work of the preceding months.

The log for 15 December shows that Codex retrieved passages from at
least 48 earlier project files. The first partial proof that day drew
explicitly on three earlier calculations. One grouped terms between
successive visits to the negative half-line. Another removed a factor
arising from the scaling of the family. The third extended an inverse
branch beyond both ends of the interval on which we were estimating
its derivative.

I believe that both the unsuccessful attempts and the results on
related problems played an important part in the discovery of the
proof. I cannot say how much of that work was indispensable.

For $\ell=3/2$ we reduced monotonicity to the case of Theorem~\ref{th:sign}
in which the critical point is periodic. This reduction was analytic.
The first proof of $K_{ij}>0$ relied heavily on interval arithmetic.
To verify the inequalities needed to close the induction for all
periods, a program tested $145\,335$ boxes, including those it
subdivided.

\medskip
\noindent\textit{15 and 16 December.}
At 19:24 I asked Codex to generalize this proof. It began extending
the interval estimates. Given the scale of the computation for
$\ell=3/2$, I opened a second session at 20:03 to ask whether we
could prove $K_{ij}>0$ by hand. I suggested looking
at cross-ratios and transfer operators. At 20:44 I asked for an
analytic proof for every real $\ell>1$. The cross-ratio estimate in
Section~\ref{sec:repeated} allowed us to control all repetitions
of the same prefix at once.

By 22:02 we also had a proof of density of hyperbolicity for $\ell=3/2$.
By 22:33 we had analytic proofs of both results for $1<\ell<50/49$.

The two proofs of monotonicity for $\ell>1$ differed in how we
established $K_{ij}>0$ when the critical point was periodic.
At 01:53 on 16 December Codex reported that the first draft of the
analytic proof was complete. After correcting two estimates, it
compiled the first complete PDF at 02:07 and continued to simplify
the proof until 03:45.

In the other session, the first full verification by interval
arithmetic ended at 03:03. The programs tested $1\,007\,960\,574$
outer boxes, including those they subdivided. Of these, $71\,454\,418$
were for $1<\ell\le5/2$ and $936\,506\,156$ for $\ell\ge5/2$.
A second run ended at 05:14 with the same counts. The revised
manuscript was ready at 05:18.

At 05:54 I asked whether the density argument for $\ell=3/2$ extended
to every real $\ell>1$. We needed to establish the sign of $K_{ij}$
under the repulsion hypothesis of Theorem~\ref{th:sign}. At 05:59
Codex proposed a joint estimate for the derivatives of the numerator
and denominator of the quotient in Section~\ref{sec:quotient}.
By 06:01 this approach had yielded the exponent
$\eta=\frac12\min\{\alpha,\delta\}$ in Theorem~\ref{thm:speed}.
At 06:08 Codex delivered a thirteen-page proof. The Git commits
at 05:38 and 06:20 record the two proofs of monotonicity and the
general density proof, respectively.

\subsection*{From the analytic proof to Lean}

For monotonicity we follow a preimage of the critical point until
it meets the critical value. We need to know the direction of the
crossing. For density we also need to know how fast the distance
decreases \emph{before} the crossing. The bound must be independent
of the number of iterates. Estimates at successive minima of the
orbit gave us such a bound, which we could then use in both proofs.

On 16 December I asked Codex to combine the two arguments in a single
manuscript. With a Lean formalization in mind, I asked it to state
the main intermediate results separately.

I then asked Codex to formalize the manuscript in Lean~4 using Mathlib.
Several Codex agents worked in parallel on entropy, expansion and the
final inequalities. They wrote definitions, statements, proof scripts
and comments. Codex integrated their work, used feedback from Lean to
revise the code and prepared the proof index and verification scripts.
The formal proofs follow the analytic argument. They do not rely on
the exploratory programs or the interval arithmetic checks.

About three hours after my request, Lean had checked all four main
theorems together. Codex had combined the remaining proofs in one
file that imported the previously compiled modules. Work on the
individual modules, the full audit and the documentation continued.

\subsection*{What the reader can check}

When I asked whether the four main statements depended on the proof
files, Codex put them in a separate file, \texttt{Statements.lean}.
It imports only Mathlib and specifies the set on which we compute
entropy and how we treat parameters for which the critical orbit escapes.
\texttt{StatementProofs.lean} contains the four proofs.
\texttt{ProofIndex.md} links each of the 70 numbered results in the
paper to the corresponding Lean declarations.

Readers can follow the instructions in \texttt{README.md} to build
the library and run \texttt{Audit.lean} to inspect its axiom dependencies.
Lean checks each proof against the definitions and hypotheses in the
code. To see whether the formal statements express the intended claims,
readers can compare the four propositions in \texttt{Statements.lean}
with Theorems~\ref{thm:entropy}--\ref{thm:speed}.

\end{document}